\let\SIAMkernelrefstepcounter\refstepcounter
\AddToHook{package/hyperref/before}{%
  \let\refstepcounter\SIAMkernelrefstepcounter}
\documentclass[onefignum,onetabnum,dvipsnames]{siamart220329}

\usepackage{algorithm}
\usepackage{algpseudocode}
\usepackage{algorithmicx}
\usepackage{amsfonts, amsmath, amsopn, amssymb}
\usepackage[american]{babel}
\usepackage[nameinlink,capitalize]{cleveref}
\usepackage{csquotes}
\usepackage{enumitem}
\usepackage{epstopdf}
\usepackage{graphicx}
\ifpdf
  \DeclareGraphicsExtensions{.eps,.pdf,.png,.jpg}
\else
  \DeclareGraphicsExtensions{.eps}
\fi
\usepackage{tikz}

\usepackage[normalem]{ulem}
\usepackage[backgroundcolor=orange,textcolor=white,linecolor=gray,textsize=footnotesize]{todonotes}
\makeatletter%
\@mparswitchfalse%
\makeatother%
\normalmarginpar%
\newsiamremark{remark}{Remark}
\newsiamremark{hypothesis}{Hypothesis}
\crefname{hypothesis}{Hypothesis}{Hypotheses}
\newsiamthm{claim}{Claim}

\crefname{subsection}{section}{sections}
\Crefname{subsection}{Section}{Sections}
\crefname{subsubsection}{section}{sections}
\Crefname{subsubsection}{Section}{Sections}

\usepackage{verbatim}

\newcommand{\thetitle}{Computing the action of matrix functions}
\newcommand{\fundinginformation}{%
  This work was supported by
  the German Research Foundation [grant numbers 529315380, 566049107, SFB1294],
  the Engineering and Physical Sciences Council [grant number UKRI2774],
  and Charles University [grant number UNCE/24/SCI/005].}
\newcommand{\theshorttitle}{Computing the action of matrix functions}
\newcommand{\theshortauthor}{K.~Bergermann, M.~Fasi, S.~Gaudreault, et al.}

\newcommand{\thededication}{This work is dedicated to the memory of Nicholas J.~Higham {\normalfont (}1961--2024{\normalfont )}}

\newcommand{\theabstract}{%
We provide a comprehensive survey of methods for computing the action of a matrix function times a vector, $\fAb$.  The survey spans decades of research and hundreds of publications.  We provide an overview of key applications of $\fAb$ and catalog the zoo of algorithms in terms of whether approximations are computed a priori or through Krylov subspace methods.  We make a distinction between polynomial and rational Krylov methods and collect the various enhancements, pole choices, and error estimates available to both approaches. In particular, rational methods are clustered by optimization technique instead of function class. We treat bilinear forms $\vc^H\!f(A)\vb$ and their deep connection to Gauss quadrature. We further informally expand the University of Manchester software catalog [N.~J. Higham and E.~Hopkins, \textit{MIMS EPrint}, 2020.7 (2020), pp. 1--24] for matrix function methods and lay out future directions for the field.
}

\newcommand{\thekeywords}{matrix function times a vector, matrix functions, numerical linear algebra, iterative methods, Krylov subspace method, polynomial approximation, rational approximation}

\newcommand{\themsc}{%
  15A16, 
  15-11, 
  65F60, 
  65Y20, 
  65-11  
}

\usepackage{tcolorbox}
\newcommand{\MF}{Max}
\tcbuselibrary{skins}
\tcbuselibrary{breakable}
\tcbset{shield externalize}
\newenvironment{mf}{%
	\list{}{\leftmargin0.2cm\rightmargin\leftmargin}\item\relax%
	\begin{tcolorbox}[breakable, %
		colback=Red!10!white, sharp corners, boxrule=0pt,frame hidden, %
		enhanced, borderline west={1mm}{-2mm}{Green}]%
		\small\sffamily{\color{Green}\textbf{\MF:}}}
	{\end{tcolorbox}\endlist}

\newcommand{\KL}{Kathryn}
\newenvironment{kl}{%
	\list{}{\leftmargin0.2cm\rightmargin\leftmargin}\item\relax%
	\begin{tcolorbox}[breakable, %
		colback=Violet!10!white, sharp corners, boxrule=0pt,frame hidden, %
		enhanced, borderline west={1mm}{-2mm}{Violet}]%
		\small\sffamily{\color{Violet}\textbf{\KL:}}}
	{\end{tcolorbox}\endlist}

\def\showcomments{1}
\ifx\showcomments\undefinded
\usepackage{environ}
\NewEnviron{killcontents}{}

\fi

\newenvironment{sloppypar*}
 {\sloppy\ignorespaces}
 {\par}

\usepackage{amsopn, bm}
\usepackage[mathscr]{euscript}

\DeclareMathOperator{\trace}{trace}
\newcommand{\tr}[1]{\trace\left(#1\right)}  
\DeclareMathOperator{\diag}{diag}
\DeclareMathOperator{\spn}{span}    
\DeclareMathOperator{\spec}{spec}   
\DeclareMathOperator{\sign}{sign}   
\DeclareMathOperator{\nnz}{nnz}
\DeclareMathOperator{\err}{err}

\DeclareMathOperator*{\argmax}{arg\,max}

\newcommand{\spC}{\mathbb{C}}       
\newcommand{\spN}{\mathbb{N}}       
\newcommand{\spR}{\mathbb{R}}       
\newcommand{\spK}{\mathcal{K}}      
\newcommand{\spE}{\mathcal{E}}    
\newcommand{\spQ}{\mathcal{Q}}      

\def\Lambda{\varLambda}

\newcommand{\vb}{\bm{b}}
\newcommand{\vB}{\bm{B}}
\newcommand{\vc}{\bm{c}}
\newcommand{\ve}{\bm{e}}
\newcommand{\vf}{\bm{f}}
\newcommand{\vg}{\bm{g}}
\newcommand{\vp}{\bm{p}}
\newcommand{\vq}{\bm{q}}
\newcommand{\vr}{\bm{r}}
\newcommand{\vu}{\bm{u}}
\newcommand{\vs}{\bm{s}}
\newcommand{\vv}{\bm{v}}
\newcommand{\vw}{\bm{w}}
\newcommand{\vx}{\bm{x}}
\newcommand{\vy}{\bm{y}}
\newcommand{\vz}{\bm{z}}
\newcommand{\vone}{\boldsymbol{1}}
\newcommand{\vnull}{\boldsymbol{0}}

\newcommand{\vepsilon}{\boldsymbol{\varepsilon}}
\newcommand{\vtheta}{\boldsymbol{\theta}}

\newcommand{\Acal}{\mathcal{A}}   
\newcommand{\Dcal}{\mathcal{D}}   
\newcommand{\GPcal}{\mathcal{GP}} 
\newcommand{\Lcal}{\mathcal{L}}   
\newcommand{\Ncal}{\mathcal{N}}   
\newcommand{\Ocal}{\mathcal{O}}   
\newcommand{\Scal}{\mathcal{S}}   
\newcommand{\Tcal}{\mathcal{T}}   
\newcommand{\Ucal}{\mathcal{U}}   
\newcommand{\Vcal}{\mathcal{V}}   
\newcommand{\Wcal}{\mathcal{W}}   

\newcommand{\bVcal}{\mathcal{\bm{V}}}  
\newcommand{\bWcal}{\mathcal{\bm{W}}}  

\newcommand{\Ebb}{\mathbb{E}}

\newcommand{\Ftil}{\widetilde{F}}    
\newcommand{\Htil}{\widetilde{H}}    
\newcommand{\Jtil}{\widetilde{J}}    
\newcommand{\Ltil}{\widetilde{L}}    
\newcommand{\Vtil}{\widetilde{V}}    
\newcommand{\htil}{\widetilde{h}}    
\newcommand{\ptil}{\widetilde{p}}    
\newcommand{\qtil}{\widetilde{q}}    
\newcommand{\vftil}{\widetilde{\vf}} 
\newcommand{\vutil}{\widetilde{\vu}} 

\newcommand{\Hhat}{\widehat{H}}    
\newcommand{\Vhat}{\widehat{V}}    
\newcommand{\vfhat}{\widehat{\vf}} 

\newcommand{\umat}[1]{\underline{#1}}  

\newcommand{\lmin}{\lambda_{\min}}
\newcommand{\lmax}{\lambda_{\max}}

\newcommand{\fAb}{f(A)\vb}

\newcommand{\norm}[1]{\left\lVert#1\right\rVert}
\newcommand{\abs}[1]{\left|#1\right|}
\newcommand{\ip}[2]{\langle #1,#2 \rangle}

\renewcommand{\d}{\,\mathrm{d}}
\newcommand{\inv}{{-1}}
\newcommand{\half}{{1/2}}
\newcommand{\ihalf}{{-1/2}}
\usepackage{pgfplots}
\usepgfplotslibrary{groupplots}
\usetikzlibrary{external}

\pgfkeys{/pgf/images/include external/.code={\includegraphics{#1}}}

\usetikzlibrary{decorations.markings}
\makeatletter
\tikzset{
  nomorepostactions/.code={\let\tikz@postactions=\pgfutil@empty},
  mymark/.style 2 args={decoration={markings,
    mark= between positions 0 and 1 step (1/9)*\pgfdecoratedpathlength with{%
        \tikzset{#2,every mark}\tikz@options
        \pgfuseplotmark{#1}%
      },
    },
    postaction={decorate},
    /pgfplots/legend image post style={
        mark=#1,mark options={#2},every path/.append style={nomorepostactions}
    },
  },
}
\makeatother

\pgfplotscreateplotcyclelist{list_bounds}{%
Cerulean,line width=1.25pt, mark=*, solid, mark repeat=10\\
BurntOrange,line width=1.25pt, mark=diamond, dashed, mark repeat=10, mark options={solid}\\
OliveGreen,line width=1.25pt, mark=x, dashdotted, mark repeat=10, mark options={solid}\\
Orchid,line width=1.25pt, mark=square, dashdotted, mark repeat=10, mark options={solid}\\
BrickRed,line width=1.25pt, mark=o, dashdotted, mark repeat=10, mark options={solid}\\
LimeGreen,line width=1.25pt, mark=triangle, dashdotted, mark repeat=10, mark options={solid}\\
Goldenrod,line width=1.25pt, mark=pentagon, densely dotted, mark repeat=10, mark options={solid}\\
}

\pgfplotscreateplotcyclelist{list_convergence}{%
Black,line width=1.25pt, solid\\
BurntOrange,line width=1.25pt, dashed\\
OliveGreen,line width=1.25pt, dashdotted\\
Orchid,line width=1.25pt, densely dotted\\
BrickRed,line width=1.25pt, densely dashed\\
Blue, line width=1.25pt, densely dashed\\
Cyan, line width=1.25pt, densely dashdotted\\
}

\pgfplotsset{compat=1.17}

\pgfplotsset{
  every axis/.append style={
    unbounded coords=jump,
    filter discard warning=false,
  },
  every axis legend/.append style={
    cells={anchor=west}
  }
}

\ifpdf
\hypersetup{
    pdftitle={Computing the Action of Matrix Functions},
    pdfauthor={Kai Bergermann, Massimiliano Fasi, Stéphane Gaudreault, Xiaobo
      Liu, Kathryn Lund, Stefano Pozza, and Marcel Schweitzer}
  }
\fi

\headers{\theshorttitle}{\theshortauthor}

\title{\thetitle\thanks{Version of \today. \funding{\fundinginformation}}}

\begin{document}

\author{
  Kai Bergermann%
  \thanks{Centro di Ricerca Matematica Ennio De Giorgi, Scuola Normale Superiore, Piazza dei Cavalieri~3, 56126 Pisa, Italy
    (\email{kai.bergermann@sns.it})}%
  \and
  Massimiliano Fasi%
  \thanks{School of Computer Science, University of Leeds, Woodhouse Lane, Leeds, West Yorkshire, LS2 9JT, United Kingdom
    (\email{m.fasi@leeds.ac.uk})}%
  \and
  Stéphane Gaudreault%
  \thanks{Recherche en prévision numérique atmosphérique, Environnement et Changement climatique Canada, 2121 Route Transcanadienne, Dorval, H9P 1J3, QC, Canada
    (\email{stephane.gaudreault@ec.gc.ca})}%
  \and
  Xiaobo Liu%
  \thanks{Max Planck Institute for Dynamics of Complex Technical Systems, Sandtorstra{\ss}e 1, 39106 Magdeburg, Germany
    (\email{xliu@mpi-magdeburg.mpg.de})}%
  \and
  Kathryn Lund%
  \thanks{Computational Mathematics Theme, Scientific Computing Department, STFC Rutherford Appleton Laboratory, Harwell Oxford, Didcot, Oxfordshire, OX11 0QX, United Kingdom (\email{kathryn.lund@stfc.ac.uk})}%
  \and
  Stefano Pozza%
  \thanks{Department of Numerical Mathematics, Faculty of Mathematics and Physics, Charles University, Sokolovsk\'a 83, 186 75 Praha 8, Czechia
    (\email{pozza@karlin.mff.cuni.cz})}%
  \and
  Marcel Schweitzer%
  \thanks{School of Mathematics and Natural Sciences, University of Wuppertal, Gau{\ss}stra{\ss}e 20, 42119 Wuppertal, Germany
    (\email{marcel@uni-wuppertal.de})} }

\maketitle

\begin{center}
    \itshape \thededication
\end{center}

\smallskip

\begin{abstract}
    \theabstract
\end{abstract}



\section{Introduction} \label{sec:intro}

Extending a scalar function $f$ so that it can be evaluated at a matrix argument $A$ poses interesting mathematical and computational challenges. Matrix theory shows that such an extension can be defined in a natural and consistent manner, and the resulting matrix functions feature in a wide range of scientific computing applications. Higham's elegant treatment in the monograph \emph{Functions of Matrices}~\cite{high08} marked an important milestone in the development of the subject, providing a foundation for much of the subsequent research on matrix functions.

Nearly two decades later, we review the progress made since Higham's seminal work, focusing on the computation of the \emph{action} of $f(A)$ on a vector $\vb$. The original version of the well-known ``Nineteen Dubious Ways to Compute the Exponential of a Matrix''~\cite{mova78} does not consider this problem, while the 2003 revision~\cite{mova03} mentions it but without clear guidance for practical applications. Higham's monograph devotes a single chapter \cite[Chap.~13]{high08} to the computation of $\fAb$, and a survey chapter~\cite{frsi08} published in the same year touches upon it. More recent accounts include a short survey of limited-memory methods~\cite{gkl20} and a monograph on Lanczos methods for matrix functions~\cite{chen24}. To our knowledge, no comprehensive treatment of the computation of $\fAb$ currently exists.

The computation of $\fAb$ deserves a separate treatment because it presents mathematical and computational challenges that are quite different from those associated with computing $f(A)$. One could, in principle, compute $\fAb$ by forming $f(A)$ and then performing a matrix--vector product, but this approach is impractical.

For large-scale problems, the most immediate obstacle is memory. In many applications, the matrix $A$ is large and sparse, whereas $f(A)$ is typically dense and potentially too large to store in memory for the problem sizes that arise in modern scientific computing. A second difficulty is the computational cost, as forming $f(A)$ typically requires $\Ocal(n^3)$ operations. Algorithms designed to compute $\fAb$ directly do not form $f(A)$ and can often take advantage of the structure of $A$ to achieve substantial savings in both memory and computation. Many of these algorithms can also be implemented in a \emph{matrix-free} manner, requiring access to $A$ only through matrix--vector products.

Beyond memory and cost, the two problems also differ in their current state of development. The computation of $f(A)$ is a relatively mature area, supported by authoritative textbooks~\cite{high08},~\cite[Chap.~6]{hojo91},~\cite[Chap.~9]{gova13}, surveys~\cite{hial10}, comprehensive software catalogs~\cite{hiho20}, and robust implementations that can be used with minimal configuration, such as the built-in MATLAB functions \texttt{expm}, \texttt{sqrtm}, and \texttt{logm}. The computation of $\fAb$ is less uniformly developed: the available algorithms are more diverse, and the implementations are often research prototypes that require user expertise to tune parameters. One goal of this survey is to provide a comprehensive and up-to-date picture of the state of the art, making it accessible to scientists and engineers who need guidance on computing $\fAb$ in a specific setting.
\subsection{Our contributions}

To the best of our knowledge, this survey is the first treatment of $\fAb$ that spans the whole field rather than a single method class, function, or application area. In doing so, we have organized a large and fragmented body of algorithms into a taxonomy---a priori versus Krylov, polynomial versus rational---that we have found useful for reasoning about modular software design. In our treatment of rational Krylov subspace methods, we group pole selection strategies by the underlying optimization technique (\cref{sec:fA_rational_krylov_poles}), instead of by function class, which we believe clarifies how the various strategies relate to one another. We also treat bilinear forms $\vc^H\!f(A)\vb$ as a problem in their own right, clearly delineated from $\fAb$, and highlight their connection to Gauss quadrature (\cref{sec:bilinear_form}). Finally, we informally update the University of Manchester software catalog~\cite{hiho20}, last revised in 2020, and close with an outlook on open problems and future directions.

\subsection{Outline}

This survey is restricted to methods for computing $f(A)\vb$ and bilinear forms $\vc^H\!f(A) \vb$; we do not examine generalized matrix functions defined in terms of the singular value decomposition of $A$ \cite{abf16}. We summarize essential definitions and results from analysis and linear algebra in \cref{sec:foundations}, which experienced readers can comfortably skip. In \cref{sec:applications}, we discuss a wide range of applications where $\fAb$ arises. We then provide a high-level overview of different classes of methods for computing $\fAb$. \Cref{sec:fA_fixed_apriori} focuses on methods that rely on pre-computed polynomial and rational approximations. After that, we cover iterative Krylov subspace methods (KSMs) that build such an approximation on the fly, with \cref{sec:fA_polynomial_krylov} focusing on polynomial and \cref{sec:fA_rational_krylov} on rational KSMs.  Bilinear forms $\vc^H\!f(A)\vb$ are discussed in \cref{sec:bilinear_form}.  In \cref{sec:structured}, we give an overview of methods for different kinds of structured matrices.  Special considerations for high-performance computing are addressed in \cref{sec:hpc}, and an updated catalog of software is provided in \cref{sec:software}. We summarize our conclusions and outlook for future research directions in \cref{sec:conclusions}.

\section{Technical foundations} \label{sec:foundations}
Throughout the manuscript, we denote matrices as plain Roman uppercase letters, e.g., $A$ or $V$, and vectors as bold Roman lowercase, e.g., $\vb$ or $\vx$. Greek uppercase letters are used to denote contours for integration or subsets of $\spC$, while Greek lowercase letters denote special quantities.  Exceptions include the space of degree-$m$ polynomials, which is denoted as $\Pi_m$, some special vectors in bold Greek lowercase, and the Euler gamma function denoted as $\Gamma$.

We use $\spec(A)$ to denote the set of eigenvalues of $A$.  The maximum and minimum eigenvalues of a Hermitian matrix are denoted as $\lmax$ and $\lmin$, respectively.  We denote the \emph{field of values} (or \emph{numerical range}) of $A$ by $\Wcal(A)$.  The superscripts $^T$ and $^H$ denote the transpose and conjugate transpose of a matrix, respectively.  Unless otherwise stated, $\norm{\vx}$ denotes the Euclidean norm of a vector and $\norm{A}$ the induced spectral norm of a matrix.  The condition number $\kappa(A)$ is the ratio between the largest and smallest singular values.

\subsection{Definitions of matrix functions} \label{sec:definitions}

There are several ways to define functions of matrices, and we review the most important ones in the following. Under natural conditions, these definitions are equivalent, but they offer complementary theoretical perspectives, which, in turn, lead to different numerical approaches. Here, we mostly follow the presentation in~\cite[Chap.~1]{high08}; see also~\cite[Chap.~9]{gova13} and~\cite[Chap.~6]{hojo91} for an alternative treatment of matrix functions.

\subsubsection{The Jordan canonical form} \label{sec:def_jordan}
Every matrix $A \in \spC^{n\times n}$ admits a Jordan canonical form
\begin{equation} \label{eq:jordan_canonical_form}
    A = W J W^\inv,\qquad J = \diag\bigl(J_1(\lambda_{i_1}), \dots, J_\ell(\lambda_{i_\ell})\bigr),
\end{equation}
with Jordan blocks
\begin{equation*}
    J_k(\lambda_{i_k}) = \lambda_{i_k} I + N_k, \qquad [N_k]_{j,j+1} = 1, \quad [N_k]_{i,j} = 0\ \text{otherwise},
\end{equation*}
where $J_k \in \spC^{m_k \times m_k}$ and $\sum_{k=1}^\ell m_k = n$. Let $\{\lambda_1, \dots, \lambda_s\}$ denote the distinct eigenvalues of $A$, and denote by $n_i$ the size of the largest Jordan block associated with $\lambda_i$. A function $f$ is said to be \emph{defined on the spectrum of $A$} if all values
\begin{equation} \label{eq:values_on_spectrum}
    f^{(j)}(\lambda_i), \qquad j = 0, \dots, n_i-1, \quad i = 1, \dots, s,
\end{equation}
exist. This leads to the following definition~\cite[Def.~1.2]{high08}.

\begin{definition} \label{def:matrix_function_jordan}
    Let $A \in \spC^{n\times n}$ have the Jordan form~\eqref{eq:jordan_canonical_form} and let $f$ be defined on its spectrum. Then
    \begin{equation} \label{eq:matrix_function_jordan}
        f(A)
        := W f(J) W^\inv
        := W \diag \left(f(J_1(\lambda_{i_1})), \dots, f(J_\ell(\lambda_{i_\ell})) \right) W^\inv,
    \end{equation}
    where
    \begin{equation} \label{eq:matrix_function_jordanblock}
        f(J_k(\lambda_{i_k}))
        := \sum_{j = 0}^{m_k-1} \frac{f^{(j)}(\lambda_{i_k})}{j!} N_k^j.
    \end{equation}
\end{definition}
The definition is independent of the choice of Jordan form~\cite[Problem~1.1]{high08}. If $A$ is diagonalizable, $A = W \Lambda W^\inv$, implying $f(A) = W f(\Lambda) W^\inv$, and only the values of $f$ at the eigenvalues are required.

\subsubsection{Polynomial interpolation} \label{sec:def_interpolation}
Every matrix function $f(A)$ can also be represented as a polynomial in $A$ of degree at most $n-1$~\cite[Def.~1.4]{high08}.
\begin{definition} \label{def:matrix_function_interpolation}
    Let $A \in \spC^{n\times n}$, let $f$ be defined on its spectrum as in~\eqref{eq:values_on_spectrum}, and let $\psi_A$ be the minimal polynomial of $A$. Then $f(A) := p(A)$, where $p$ is the unique polynomial of degree less than $\deg\psi_A$ satisfying the Hermite interpolation conditions
    \begin{equation*}
        p^{(j)}(\lambda_i) = f^{(j)}(\lambda_i),\qquad j = 0,\dots,n_i-1,\quad i = 1,\dots,s.
    \end{equation*}
\end{definition}
Note that the interpolating polynomial depends on $A$; the equivalence to~\cref{def:matrix_function_jordan} is established in~\cite[Thm.~1.12]{high08}.

\subsubsection{The Taylor series} \label{sec:def_taylor}
If $f$ is analytic in  $\abs{z-z_0} < r$, it admits the expansion
\begin{equation} \label{eq:taylor_series}
    f(z) = \sum_{k=0}^\infty\frac{f^{(k)}(z_0)}{k!}(z-z_0)^k.
\end{equation}
\begin{definition} \label{def:matrix_function_taylor}
    Let $A \in \spC^{n\times n}$ and suppose $f$ has the Taylor expansion~\eqref{eq:taylor_series}, with $\abs{\lambda-z_0} < r$ for all $\lambda \in \spec(A)$. Then
    \begin{equation} \label{eq:matrix_function_taylor}
        f(A) := \sum_{k=0}^\infty\frac{f^{(k)}(z_0)}{k!}(A-z_0 I)^k.
    \end{equation}
\end{definition}
In contrast to the previous definitions, analyticity is required. The series agrees with the Jordan and interpolation definitions~\cite[Thm.~4.7]{high08}. Although the series in~\eqref{eq:matrix_function_taylor} may contain infinitely many nonzero terms, it can always be expressed as a polynomial in $A$ of degree at most $n-1$; this can alternatively be obtained as a consequence of the Cayley--Hamilton theorem.

\subsubsection{The Cauchy integral formula} \label{sec:def_cauchy}
For analytic functions, an alternative definition is given by the Cauchy integral formula.
\begin{definition} \label{def:matrix_function_cauchy}
    Let $A \in \spC^{n\times n}$ and let $f$ be analytic on and inside a closed contour $\Gamma$ encircling $\spec(A)$ once in the counterclockwise direction. Then
    \begin{equation} \label{eq:matrix_function_cauchy}
        f(A) := \frac{1}{2\pi i}\int_\Gamma f(\zeta)(\zeta I-A)^\inv\d\zeta.
    \end{equation}
\end{definition}
This definition is equivalent to the preceding ones when $f$ is analytic~\cite[Thm.~6.2.28]{hojo91} and extends to bounded linear operators on infinite-dimensional spaces.

Other integral representations of $f$ can also be used to define $f(A)$, in particular those covered in \cref{sec:function_classes} below.

\subsection{Important function classes} \label{sec:function_classes}
The development and analysis of methods for $f(A)$ often rely on properties shared by specific classes of functions. We briefly introduce several important classes, many of which admit integral representations in terms of inverses or exponentials.

\subsubsection{Function classes related to complete monotonicity} \label{sec:complete_monotonicity}
A function \mbox{$f:\spR^+\to \spR$} is called \emph{completely monotonic} if it is infinitely many times differentiable and satisfies $(-1)^kf^{(k)}(z)\geq0$ for all $k \in \spN_0$ and $z > 0$~\cite{berg08,ssv12}. Several important function classes are closely related to this property.

\begin{definition} \label{def:stieltjes_function}
    Let $\mu$ be nondecreasing on $\spR_0^+$ with $\int_0^\infty(1+t)^\inv\d\mu(t) < \infty$, and let $a\geq0$. The function
    \begin{equation} \label{eq:stieltjes_function}
        f(z) := a+\int_0^\infty\frac{1}{z+t}\d\mu(t),\qquad z \in \spC\setminus\spR_0^-,
    \end{equation}
    is called a \emph{(Cauchy--)Stieltjes (or Markov) function} corresponding to $\mu$.
\end{definition}
For $k\geq1$, differentiation yields
\begin{equation*}
    f^{(k)}(z) = (-1)^k k!\int_0^\infty\frac{1}{(z+t)^{k+1}}\d\mu(t),
\end{equation*}
so every Stieltjes function is completely monotonic on $\spR^+$~\cite[sect.~3]{berg08}. Examples include $z^\inv$ (corresponding to a point mass at $t = 0$), inverse fractional powers
\begin{equation*} \label{eq:z_alpha_stieltjes}
    z^{-\alpha} = \frac{\sin(\alpha\pi)}{\pi}\int_0^\infty\frac{t^{-\alpha}}{z+t}\d t,\qquad 0 < \alpha < 1,
\end{equation*}
and $\log(1+z)/z$, which admits the representation
\begin{equation*} \label{eq:stieltjes_log}
    \frac{\log(1+z)}{z} = \int_1^\infty\frac{1}{t(z+t)}\d t.
\end{equation*}

\begin{definition} \label{def:laplacestieltjes_function}
    Let $\sigma$ be nondecreasing on $\spR_0^+$. A function of the form
    \begin{equation*}
        f(z) := a+\int_0^\infty e^{-tz}\d\sigma(t),\qquad a \geq 0,
    \end{equation*}
    where the integral converges, is called a \emph{Laplace--Stieltjes function} or \emph{Laplace transform} of the measure $\d\sigma$.
\end{definition}
Every completely monotonic function admits such a representation, and conversely, Laplace--Stieltjes functions are completely monotonic on their positive domain~\cite[Thm.~1.4]{ssv12}. In particular, every Cauchy--Stieltjes function is also a Laplace--Stieltjes function.

Nonnegative functions with completely monotonic \emph{derivative} are called \emph{Bernstein functions}.
\begin{definition} \label{def:bernstein_function}
    An infinitely differentiable function $f:\spR^+\to \spR$ is called a \emph{Bernstein function} if $f(z)\geq0$ and $(-1)^{k-1}f^{(k)}(z)\geq0$ for all $k\geq1$ and $z > 0$.
\end{definition}
Every Bernstein function has a \emph{L\'evy--Khintchine representation}
\begin{equation*}
    f(z) = a+bz+\int_0^\infty(1-e^{-tz})\d\lambda(t),
\end{equation*}
where $a,b\geq0$ and $\lambda$ is a positive measure satisfying $\int_0^\infty\min\{t,1\}\d\lambda(t) < \infty$~\cite{berg08,ssv12}. Examples include $1-e^{-tz}$ for $t > 0$ (with a point mass at $t$), fractional powers $z^\alpha$ for $0 < \alpha < 1$, with $\d\lambda(t) = \alpha t^{-\alpha-1}\d t/\Gamma(1-\alpha)$, and $\log(1+z)$, with $\d\lambda(t) = e^{-t}\d t/t$.

\subsubsection{Mittag-Leffler functions} \label{sec:mittag_leffler}
Mittag-Leffler functions are a family of two-parameter special functions.
\begin{definition} \label{def:mittag_leffler}
    For $\alpha,\beta \in \spC$ with $\operatorname{Re}(\alpha) > 0$, the \emph{Mittag-Leffler function} is defined by
\begin{equation} \label{eq:mittag_leffler}
        E_{\alpha,\beta}(z) := \sum_{k=0}^\infty\frac{z^k}{\Gamma(\alpha k+\beta)},
\end{equation}
    where $\Gamma$ is the Euler gamma function.
\end{definition}
The series defines an entire function for $\operatorname{Re}(\alpha) > 0$. Important special cases are $E_{1,1}(z) = e^z$ and $E_{2,1}(z) = \cosh(\sqrt z)$, and the $\varphi$-functions $E_{1,j+1}(z) = \varphi_j(z)$ for $j \in \spN_0$ (cf.~\eqref{eq:phi_functions}). Formally allowing $\alpha = 0$ also gives $E_{0,1}(z) = (1-z)^\inv$ for $\abs{z} < 1$.

\section{Applications} \label{sec:applications}

In this section, we discuss important real-world applications that require computing the action of matrix functions.

\subsection{Exponential integrators} \label{sec:exponential_integrators}

Exponential integrators~\cite{bbbc26,hoos10} solve systems of ordinary differential equations
\begin{equation*}
    \frac{\d\vy}{\d t} = F(\vy),\qquad \vy(0) = \vy_0,
\end{equation*}
where $\vy : [0,T] \rightarrow \spR^n$ is the state vector defined over the time interval $[0,T]$. Such systems often arise from the spatial discretization of partial differential equations and can be stiff (i.e., involve dynamics on widely differing time scales), leading to severe stability restrictions for explicit methods~\cite{loto13}. Exponential integrators treat a linear part of the dynamics analytically, with the main computational task being the evaluation of matrix-function actions.

Exponential integrators commonly use either a fixed splitting $F(\vy) = L\vy+\Ncal(\vy)$, with a constant linear operator $L$~\cite{bkv98,coma02}, or a local linearization using the Jacobian $J_j = \partial F/\partial \vy$ evaluated at $\vy_j$~\cite{hos09,tokm06}. In both cases, variation of constants gives an integral representation in which the linear part is treated exactly and the nonlinear contribution is approximated to obtain a numerical scheme~\cite{dato25,hoos10}. The following examples use the Jacobian-based approach, with $\vy_j$ approximating $\vy(t_j)$, $t_j = j\Delta t$, and $\vf_j = F(\vy_j)$, where $j$ denotes the time-step index.

A simple example is the second-order exponential propagation iterative scheme EPI2~\cite{tokm06}, also known as the exponential Rosenbrock--Euler or exponentially fitted Euler method
\begin{equation*}
    \vy_{j+1} = \vy_j+\varphi_1(\Delta t J_j)\,\Delta t \vf_j,
\end{equation*}
where $\varphi_1(z) = (e^z-1)/z$ for $z\ne0$ and $\varphi_1(0) = 1$. For autonomous linear systems, this method reproduces the exact solution when $\varphi_1$ is evaluated in exact arithmetic, and is therefore A-stable. Nonlinear stability requires further analysis. Replacing $J_j$ by a simpler operator representing the stiff processes can reduce the cost of the matrix-function evaluation, but generally loses exactness for linear systems and may introduce a time-step restriction.

Higher-order exponential integrators approximate the nonlinear remainder using previous time steps in multistep methods or intermediate stages in Runge--Kutta-type methods~\cite{hoos10}. Both method types can be expressed using the $\varphi$-functions, which arise from integrating polynomial approximations of the nonlinear contribution,
\begin{equation} \label{eq:phi_functions}
    \begin{split}
    \varphi_0(z) &= e^{z}, \\
    \varphi_k(z) &= \int_0^1 \frac{e^{(1-\theta)z}\,\theta^{k-1}}{(k-1)!}\, \d\theta,
    \quad \forall\, k \in \spN^{>0}.
    \end{split}
\end{equation}
These functions are entire and admit the Taylor series
\begin{equation*}
    \varphi_k(z) = \sum_{i=0}^\infty \frac{z^i}{(i+k)!}, \quad \forall\, k \in \spN^{\ge 0}.
\end{equation*}

Exponential integrators require linear combinations of matrix-function actions of the form
\begin{equation}
    \varphi_0(A) \vb_0 + \varphi_1(A) \vb_1 + \cdots + \varphi_p(A) \vb_p \label{eq:ansatz}
\end{equation}
for some set of vectors $\vb_k \in \spC^n$, $k = 0, 1, \ldots, p$. Rather than evaluating the terms separately, one can recover the combination~\eqref{eq:ansatz} by solving the non-autonomous linear initial value problem~\cite{skwr09}
\begin{equation*}
    \vu'(\tau) = A\,\vu(\tau) + \vb_1 + \tau\,\vb_2 + \cdots + \frac{\tau^{p-1}}{(p-1)!}\,\vb_p, \qquad \vu(0) = \vb_0,
\end{equation*}
whose exact solution is
\begin{equation}
    \vu(\tau) = \varphi_0(\tau A)\,\vb_0 + \tau\,\varphi_1(\tau A)\,\vb_1 + \cdots + \tau^p\,\varphi_p(\tau A)\,\vb_p. \label{eq:phipm_sol}
\end{equation}
Setting $\tau = 1$ in eq.~\eqref{eq:phipm_sol} recovers precisely the expression~\eqref{eq:ansatz}. An alternative approach~\cite{alhi11} is to compute~\eqref{eq:ansatz} via a single application of a slightly larger matrix exponential, again evaluated at $\tau = 1$:
\begin{equation} \label{eq:exponential_phi_trick}
    \begin{bmatrix} I_n & 0 \end{bmatrix} \exp \left( \tau \begin{bmatrix}  A & W \\ 0 & Y \end{bmatrix} \right) \begin{bmatrix} \vb_0 \\ \ve_p \end{bmatrix},
\end{equation}
where
\begin{equation*}
    W = (\vb_p, \vb_{p-1}, \dots, \vb_1) \in \spC^{n \times p} \,,\qquad Y = \begin{bmatrix} 0 & I_{p-1} \\ 0 & 0 \end{bmatrix} \in \spC^{p \times p},
\end{equation*}
$\ve_p$ represents the $p$-th column of the identity matrix $I_p$, and the symbol $0$ denotes a zero matrix of the appropriate dimensions.

The three-stage, fourth-order scheme EPIRK4s3 illustrates how the time integrator and the matrix-function solver can be used together to group the required actions efficiently~\cite{ratok17}:
\begin{align*}
    \vy_{j,2} &= \vy_j + \frac{1}{8}\varphi_1\!\left(\frac{1}{8}\Delta t J_j\right)\Delta t \vf_j, \qquad
    \vy_{j,3} = \vy_j + \frac{1}{9}\varphi_1\!\left(\frac{1}{9}\Delta t J_j\right)\Delta t \vf_j, \\
    \vy_{j+1} &= \vy_j + \varphi_1(\Delta t J_j)\Delta t \vf_j + \left(1892\varphi_3(\Delta t J_j)-42336\varphi_4(\Delta t J_j)\right)\Delta t R(\vy_{j,2}) \\
    &\quad\quad\ + \left(1458\varphi_3(\Delta t J_j)-34992\varphi_4(\Delta t J_j)\right)
    \Delta t\left(R(\vy_{j,3})-2R(\vy_{j,2})\right),
\end{align*}
where $R(\vy) = F(\vy)-F(\vy_j)-J_j(\vy-\vy_j)$ is the nonlinear remainder.

Evaluating each stage separately requires three solver calls, but the two internal stages can share one call because they use the same vector $\vf_j$. Setting $A = \Delta t J_j$, $\vb_1 = \Delta t \vf_j$, and all other $\vb_i = 0$ in~\eqref{eq:phipm_sol} gives $\vu(\tau) = \tau\varphi_1(\tau A) \vb_1$. A single adaptive solve over $[0,1/8]$, with output at $\tau = 1/9$ and $\tau = 1/8$, therefore gives both stage increments. Once $R(\vy_{j,2})$ and $R(\vy_{j,3})$ are available, the final update is a linear combination~\eqref{eq:ansatz} with $p = 4$ and can be evaluated in a second call at $\tau = 1$.

This example illustrates two tasks that a matrix-function solver must perform: (1) evaluating several terms of the form $\varphi_k(\tau A) \vb_k$, a single function $\varphi_k$ applied to a single vector $\vb_k$, at several values of $\tau$, and (2) evaluating the linear combination~\eqref{eq:ansatz}.

\subsection{Fractional differential equations} \label{sec:fractional_differential_equations}

Differential equations involving derivatives of fractional order have recently gained considerable attention, as they can model, e.g., anomalous diffusion~\cite{mgn94} or viscoelastic materials~\cite{diet10}; see~\cite{szbc18} for an overview. In the following, we separately discuss \emph{fractional-in-time} and \emph{fractional-in-space} differential equations, both of which prominently feature matrix functions.

\subsubsection{Time-fractional equations} \label{sec:fractional_in_time}
The fractional (Caputo) derivative of non-integer order $\alpha > 0$ with respect to the origin $t_0$ is defined as
\begin{equation*}
    D_{t_0}^\alpha u(t) = \frac{1}{\Gamma(m-\alpha)} \int_{t_0}^t \frac{u^{(m)}(x)}{(t-x)^{\alpha+1-m}} \d x,
\end{equation*}
where $m = \lceil\alpha\rceil$ and $\Gamma$ denotes the Euler gamma function. As a prototypical model problem, consider a linear system of fractional-in-time differential equations,
\begin{equation*}
    D_{t_0}^\alpha \vu(t) = A\vu(t) + \vb, \qquad \vu(t_0) = \vu_0,
\end{equation*}
with $0 < \alpha < 1$ for simplicity, which might arise, e.g., from semi-discretization of a time-fractional PDE. Its solution can be expressed in terms of a Mittag-Leffler function (cf.~\cref{sec:mittag_leffler}),
\begin{equation*}
    \vu(t) = \vu_0 + (t-t_0)^\alpha E_{\alpha,\alpha+1}((t-t_0)^\alpha A)(A\vu_0+\vb);
\end{equation*}
see~\cite{podl98}. This representation allows one to evaluate the solution directly at any time $t > t_0$. In contrast, standard time-stepping approaches must account for the persistent memory of the fractional derivative, often resulting in substantial memory requirements and computational cost~\cite{diet10,garr18}. Consequently, considerable attention has been devoted to approximating the action of Mittag-Leffler functions, including general methods~\cite{gapo11,gapo18}, (rational) KSMs~\cite{mono11,mopo12}, and applications to the time-fractional Schr\"odinger equation~\cite{gmp17}. Recently, a global method applicable also to non-autonomous time-fractional differential equations was proposed in~\cite{dgp26}, combining low-rank approximation with Krylov subspace reduction over the $\star$-algebra~\cite{gipo20,rbg25} to reduce memory requirements.

\subsubsection{Space-fractional elliptic equations} \label{sec:fractional_in_space}
Let $\Acal$ be an elliptic operator (typically of second order, e.g., $\Acal = -\Delta$), $0 < \alpha < 1$, and $g$ a given function. A space-fractional elliptic equation then takes the form
\begin{equation*}
    \Acal^\alpha u = g.
\end{equation*}
Discretizing $\Acal$ yields a matrix $A$ and the linear system $A^\alpha\vu = \vg$, whose solution is $\vu = A^{-\alpha} \vg$. Thus, solving space-fractional equations requires approximating negative fractional powers of matrices, which are typically Hermitian positive definite (HPD). Numerous approaches have been proposed; see~\cite{hlm20} for an overview. Important classes include best uniform rational approximation~\cite{hlmm20,hlmm19}, KSMs~\cite{ita08}, and numerical quadrature~\cite{anlo22a}.

\subsection{Analysis of complex networks} \label{sec:complex_networks}

Matrix functions play an important role in network analysis; see the surveys~\cite{bebo20,eshi10} for further details. Here we consider an undirected and unweighted graph $G = (V,E)$ with nodes $V = \{1,\dots,n\}$ and edges $E$. Its adjacency matrix $A_G$ has entries $[A_G]_{ij} = 1$ if $(i,j) \in E$ and zero otherwise. The graph Laplacian $L_G = D_G-A_G$, with $D_G$ containing the node degrees, is symmetric positive semidefinite and has zero row sums. Its normalized counterpart is $N_G = D_G^\ihalf L_GD_G^\ihalf$.

\subsubsection{Centrality and communicability measures} \label{sec:centrality}

An important task in network analysis is to identify influential nodes and quantify the communicability of a network. The relation between matrix functions and centrality measures follows from the fact that $[A_G^k]_{ij}$ counts walks of length $k$ connecting nodes $i$ and $j$. Thus, $[\exp(A_G)]_{ij}$ is a weighted sum of the number of walks of all lengths, with the contribution of a walk of length $k$ discounted by $1/k!$. This motivates the \emph{subgraph centrality} $[\exp(A_G)]_{ii}$ of node $i$~\cite{bek13,esro05} and the \emph{Estrada index} $\tr{\exp(A_G)}$, which aggregates the subgraph centralities~\cite{estr12,esha08}. For large networks, the trace or diagonal of $\exp(A_G)$ can be approximated using stochastic estimators that require products $\exp(A_G) \vb$ or quadratic forms $\vb^T\!\exp(A_G) \vb$; see also \cref{sec:fA_kernel}. Replacing the exponential by the resolvent $(I-\alpha A_G)^\inv$, with $0 < \alpha < 1/\rho(A_G)$, where $\rho(A_G)$ is the spectral radius of $A_G$, gives related walk-based measures; in particular, $(I-\alpha A_G)^\inv \vone$, with $\vone$ being a vector of all ones, yields \emph{Katz centrality}~\cite{katz53}.

Alternatively, the \emph{total communicability} of node $i$ is $[\exp(A_G) \vone]_i$, while that of the network is $\vone^T\!\exp(A_G) \vone$~\cite{bekl13,cmr19}. Unlike subgraph centrality, this measure includes walks between any pairs of nodes, and all node values are obtained from a single matrix--vector product. An \emph{inverse temperature}
$\beta > 0$ can be introduced by replacing $\exp(A_G)$ with $\exp(\beta A_G)$~\cite{bekl15}. Related centrality measures based on two-parameter Mittag-Leffler functions are proposed in~\cite{ardu21} and the sensitivity of centrality measures to changes in the graph is discussed in~\cite{schw23}.

Many real-world systems are better represented by multiplex or multilayer networks, where several types of edges coexist, or temporal networks, whose edges change over time. The above measures can be generalized to these settings~\cite{berg25,best22,fehi17,gphe11}, at increased computational cost. For example, the supra-adjacency matrix of a multiplex network with $n$ nodes and $L$ layers has dimension $nL$, while temporal networks involve a sequence of adjacency matrices.

\subsubsection{Non-local network dynamics} \label{sec:nonlocal_network_dynamics}
Fractional powers of graph Laplacians are used to model non-local effects, including anomalous diffusion and long-range interactions (L\'evy flights)~\cite{bbds20,bedu22,rima14}. For $0 < \alpha < 1$, the fractional graph Laplacian $L_G^\alpha$ is generally dense, allowing interactions between nonadjacent nodes whose strength typically decreases with distance~\cite{bbds20,schw22}. The corresponding diffusion process satisfies
\begin{equation*}
    \frac{\d\vu}{\d t} = -L_G^\alpha\vu,\qquad \vu(0) = \vu_0,
\end{equation*}
with solution $\vu(t) = \exp(-tL_G^\alpha) \vu_0$. Its numerical evaluation is challenging because $L_G$ is singular and $z\mapsto\exp(-tz^\alpha)$ is not analytic at the origin, potentially slowing down Krylov convergence. Desingularization techniques for avoiding this issue are investigated in~\cite{besi21}.

\subsubsection{The graph Allen--Cahn equation}
The graph Allen--Cahn equation is used for classifying network nodes into communities. Originating from models of phase separation, its graph formulation reads
\begin{equation*}
    \frac{\d\vu}{\d t} = -\epsilon L_G\vu-\frac{1}{\epsilon}P'(\vu),
\end{equation*}
where $P$ is a double-well potential with minima at $\pm1$, $P'$ acts component-wise, and $\epsilon > 0$ controls the interface width~\cite{befl12}. The two phases correspond to communities. Connections to modularity maximization have been established in~\cite{best25,hlpb13}. For semi-supervised classification, a fidelity term $-\omega(\vu-\vf)$ incorporates available node labels in $\vf$, where $\omega$ is diagonal and nonzero only at labeled nodes~\cite{bsv21,befl12}. Generalizations to $k > 2$ communities use $U \in[0,1]^{n\times k}$ with $U\vone = \vone$, so that its rows describe node-membership probabilities~\cite{gmbf14}.

Node classifications are obtained by approximating stationary solutions, typically starting from random initial conditions. Besides implicit--explicit (IMEX) schemes~\cite{bsv21,befl12}, a popular approach is the graph Merriman--Bence--Osher method~\cite{mkb13}, which alternates between solving the linear diffusion equation and applying a thresholding step that approximates the nonlinear phase separation. The diffusion step requires the action of $\exp(-tL_G)$ on a vector or block of vectors.

\subsubsection{Further occurrences of matrix functions in network analysis} \label{sec:other_network_stuff}
The \emph{graph energy} $E(G) = \tr{\abs{A_G}}$, originating from molecular chemistry~\cite{dewa52}, can be interpreted in terms of walks of even length~\cite{esbe17}. Another graph invariant is the \emph{von Neumann entropy} $\tr{-\Ltil_G \log \Ltil_G}$, where $\Ltil_G = L_G/\tr{L_G}$ is scaled to have unit trace. It can be used to characterize and compare structural properties of networks~\cite{hehw12}. Both require estimating traces of matrix functions, as for the Estrada index, but the nonanalyticity of the respective scalar functions at zero generally complicates approximation; see~\cite{brs23} for numerical methods for the entropy.

\subsection{Lattice Quantum Chromodynamics} \label{sec:qcd}
The strong interaction between quarks and gluons is described by the Dirac equation $(\Dcal+m)\psi(x) = \eta(x)$, where $m$ is a scalar parameter, $\psi(x),\eta(x) \in \spC^{12}$ are quark fields, and $\Dcal$ is the \emph{Dirac operator}
\begin{equation*}
    \Dcal = \sum_{i=0}^3\gamma_i\otimes\left(\frac{\partial}{\partial x_i}+A_i\right),
\end{equation*}
with $A_i(x) \in \spC^{3\times3}$ elements of the Lie algebra $\mathfrak{su}(3)$ and $\gamma_i \in \spC^{4\times4}$ generators of the Clifford algebra $C\ell_4(\spC)$~\cite{dira58}.

In lattice quantum chromodynamics (QCD), the Dirac equation is discretized on a four-dimensional $N_t\times N_s^3$ space-time lattice with spacing $a$, where $N_t$ and $N_s$ denote the numbers of grid points in the temporal and spatial dimensions, respectively. Stabilized centered finite differences with periodic boundary conditions yield the \emph{Wilson--Dirac operator} $D_W$, which is $\Gamma_5$-symmetric, i.e., $(\Gamma_5 D_W)^H = \Gamma_5 D_W$, with $\Gamma_5 = I_{N_tN_s^3}\otimes\gamma_0\gamma_1\gamma_2\gamma_3\otimes I_3$; see~\cite{fkkl14}. For certain observables, the discretized operator must additionally satisfy the Ginsparg--Wilson relation $\Gamma_5 D+ D \Gamma_5 = a D \Gamma_5 D$, which is not fulfilled by $D_W$~\cite{giwi82}. Instead, one then uses the \emph{Neuberger overlap operator}
\begin{equation} \label{eq:overlap_operator}
    D_N = \rho I + \Gamma_5 \sign(\Gamma_5 D_W), \qquad \rho > 1,
\end{equation}
which involves the matrix sign function~\cite{neub98}.

In simulations, sequences of linear systems with $D_N$ are typically solved by preconditioned KSMs~\cite{bfkl15,efls02}. Each iteration requires a matrix--vector product with $D_N$, which in turn requires approximating the action of the sign function on a vector.

Due to the $\Gamma_5$-symmetry of $D_W$, the sign function in~\eqref{eq:overlap_operator} is evaluated at a Hermitian matrix. The presence of a nonzero \emph{chemical potential} $\nu$, however, modifies the temporal links in $D_W$, resulting in an operator $D_W^\nu$ that is no longer $\Gamma_5$-symmetric and the overlap operator then involves the sign function of a non-Hermitian matrix~\cite{blwe06}.

\subsection{Sampling from Gaussian-Markov random fields} \label{sec:gmrf}

The inverse square root plays an important role in computational statistics, in particular when sampling from \emph{Gaussian Markov random fields (GMRFs)}~\cite{its09,simp08}. A GMRF is a vector $\vx \in \spR^n$ of Gaussian random variables $x_i, i = 1,\dots,n$ attached to $n$ points \mbox{$\vs_i \in \spR^d$}, in $d$-dimensional Euclidean space. The precision matrix $A \in \spR^{n \times n}$ of the points $\vs_i$ (with respect to two hyperparameters $\delta,\phi$) is given element-wise by
\begin{equation*}
    a_{ij} =
    \begin{cases}
    1 + \phi\sum_{k = 1, k \neq i}^n \chi^\delta_{ik} & \text{ if } i = j, \\
    -\phi \chi^\delta_{ij} & \text{ otherwise,}
    \end{cases}
\end{equation*}
where $\chi^\delta_{ij} = 1$ if $\norm{\vs_i-\vs_j} < \delta$ and otherwise $\chi^\delta_{ij} = 0$. Clearly, $A$ is HPD and diagonally dominant.

A sample from the GMRF $\vx$ can be obtained by computing $A^\ihalf \vb$, where $\vb$ is a vector of independently and identically distributed standard normal random variables~\cite{itp04,stp08}. Consequently, each drawn sample requires approximating the action of the inverse square root of an HPD matrix on a vector.

\subsection{Gaussian process regression} \label{sec:gp_regression}

An important application in data science and machine learning in which matrix functions arise is \emph{Gaussian process regression}; see, e.g.,~\cite{ase12,denb17,kps25,pjed20}. Let $n$ data points $\vx_1,\dots,\vx_n \in \spR^d$ be given together with noisy evaluations $\vy_i \approx g(\vx_i)$ of an unknown function $g$ (where the variance of the noise is $\varepsilon^2$). Assume that $g(\vx) \sim \GPcal(0,\kappa(\vx,\vx^\prime))$, i.e., $g$ is sampled from a Gaussian process with mean zero and covariance $\kappa: \spR^d \times \spR^d \rightarrow \spR$.

To make predictions about $g$, one can estimate the covariance function of the Gaussian process by imposing a prior depending on two parameters $\vtheta = [\theta_1, \theta_2]$,
\begin{equation*}
    \kappa^{\vtheta}(\vx_i,\vx_j) = \theta_1^2 \cdot \exp\left(\frac{-\norm{\vx_i-\vx_j}^2}{2\theta_2^2}\right),
\end{equation*}
and then minimizing the negative \emph{log marginal likelihood}
\begin{equation} \label{eq:loglikelihood}
    \Lcal(\vtheta \mid \vy) = \frac{1}{2} \left( \vy^T\!(K^{\vtheta} + \varepsilon^2I)^\inv \vy + \log(\det(K^{\vtheta} + \varepsilon^2 I)) + n\log(2\pi) \right),
\end{equation}
via, e.g., a gradient descent scheme. Evaluating~\eqref{eq:loglikelihood} crucially requires the computation of the log-determinant $\log(\det(K^{\vtheta}+\varepsilon^2I))$. While feasible for small-scale kernel matrices via a Cholesky decomposition, this is infeasible in the large-scale setting, where one exploits the relation
\begin{equation}\label{eq:logdet}
    \log(\det(A)) = \tr{\log(A)},
\end{equation}
which transforms the problem of computing the log determinant into the computation of the trace of the matrix logarithm. Methods for (randomized) approximation of the trace of a matrix function typically rely on the computation of a sequence of matrix--vector products or quadratic forms with $\log(A)$; cf.~\cref{sec:fA_kernel} below.

\subsection{Spectral projectors and eigenvalue counting}
Given a Hermitian matrix $A \in \spC^{n \times n}$ with eigenvalues $\lambda_1,\dots,\lambda_n$ and corresponding (orthonormal) eigenvectors $\vv_1,\dots,\vv_n$, the spectral projector onto the eigenspace corresponding to the eigenvalues in an interval $[a,b]$ is given by
\begin{equation*}
    P_{[a,b]} = \sum_{\lambda_i \in [a,b]} \vv_i\vv_i^H.
\end{equation*}
Alternatively, using the indicator function
\begin{equation*}
    \chi_{[a,b]}(z) = \begin{cases} 1 & \text{if } z \in [a,b], \\ 0 & \text{otherwise,} \end{cases}
\end{equation*}
the spectral projector can be interpreted as a matrix function, \mbox{$P_{[a,b]} = \chi_{[a,b]}(A)$}.

Thus, projecting a given vector $\vb$ onto the eigenspace corresponds to computing a matrix--vector product $\chi_{[a,b]}(A) \vb$. This matrix-function point of view is especially useful for \emph{eigenvalue counting}; see, e.g.,~\cite{ctu21,dps16}: clearly, the number of eigenvalues of $A$ in the interval $[a,b]$ is given by $\tr{P_{[a,b]}} = \tr{\chi_{[a,b]}(A)}$. Thus, the number of eigenvalues inside a given interval can be estimated (without explicitly computing any eigenvalues) by approximating the trace of a matrix function; cf.~\cref{sec:fA_kernel}.

Closely related are the problems of computing approximate spectral distributions (i.e., the distribution of all eigenvalues of $A$ along the real line)~\cite{bkm22} or of identifying gaps in the spectrum of $A$~\cite{brs26}, both of which can also be phrased in terms of trace estimation for matrix functions.

\subsection{Sparse approximations and trace or diagonal estimation} \label{sec:fA_kernel}
In some applications, the action $\fAb$ or quadratic forms $\vb^H\!f(A) \vb$ are only used as kernels for approximating the entire matrix function $f(A)$ or related quantities such as its diagonal, trace, or determinant.

A prominent example is the classical Girard--Hutchinson estimator, which approximates $\tr{f(A)}$ without explicitly forming $f(A)$~\cite{hutc89}. It exploits the identity $\Ebb[\vz^T\!B\vz] = \tr{B}$ for random vectors $\vz$ with i.i.d.\ zero-mean, unit-variance entries (e.g., Rademacher or Gaussian), yielding the unbiased estimator
\begin{equation*}
    \tr{f(A)} \approx \frac{1}{m} \sum_{i=1}^m \vz_i^T\!f(A) \vz_i,
\end{equation*}
whose variance decreases as $\Ocal(1/m)$. The required quadratic forms can be computed using the methods discussed in \cref{sec:bilinear_form} below. Similarly, the diagonal of $f(A)$ can be approximated by
\begin{equation*}
    \diag(f(A)) \approx \left(\sum_{i=1}^m \vz_i \circ \big(f(A) \vz_i\big)\right) \oslash \left(\sum_{i=1}^m \vz_i \circ \vz_i\right),
\end{equation*}
where $\circ$ and $\oslash$ denote entry-wise multiplication and division, respectively. More efficient variants of these estimators include Hutch++~\cite{mmmw21,pck22}, XTrace~\cite{etw24}, and Diag++~\cite{bana22}. All these methods rely on matrix--vector products or quadratic forms involving $f(A)$. In~\cite{chha23}, trace estimators are specifically adapted to approximate matrix--vector products computed by (block) KSMs.

Another task is constructing a sparse approximation to $f(A)$ itself. The approach in~\cite{fss21} builds upon the \emph{probing} methodology originally developed for diagonal estimation in~\cite{tasa11}. Given a distance threshold $d$, one computes a distance-$2d$ coloring of the graph of $A$, inducing a partition $V_1\cup\cdots\cup V_m = \{1,\dots,n\}$, where all nodes in the same set $V_\ell$ have at least distance $2d$ from each other. Defining the \emph{probing vectors} $\vv_\ell := \sum_{i \in V_\ell} \ve_i, \ell = 1,\dots,m$, a sparse approximation to $f(A)$ is obtained as
\begin{equation} \label{eq:probing_sparse_approximation}
    \Ftil_{ij} :=
    \begin{cases}
        [f(A) \vv_\ell]_i, & \text{if } j\in V_\ell \text{ and } \mathrm{dist}(i,j)\leq d,\\
        0, & \text{if } \mathrm{dist}(i,j)>d.
    \end{cases}
\end{equation}
Thus, constructing $\Ftil$ requires $m$ matrix--vector products with $f(A)$. Probing methods can also be used for trace estimation~\cite{frs24,fss21,hms25}.

Further generalizations use ideas from compressed sensing to reconstruct implicitly given matrices $B$, such as matrix functions $B = f(A)$, from products $B\vx$~\cite{ackh26,pana26}. Instead of a sparse approximation, the approach in~\cite{pcm26} employs a randomized SVD with a block KSM to obtain a low-rank approximation of $f(A)$.

\subsection{Other applications}
We conclude this section by providing references to other uses of matrix functions in interesting applications.

The tensor t-function~\cite{lund20} extends the notion of a matrix function to third-order tensors within the t-product framework. Computing the t-function is equivalent to computing a function of a block circulant matrix times a block vector.
In data assimilation, covariance-localized ensemble square-root Kalman filters require evaluating matrix functions involving inverses and square roots of large covariance matrices~\cite{srda18}.
Another application arises in the regularization of ill-posed inverse problems. In~\cite{cdd21}, a smooth approximation of the Heaviside function is used to construct a spectral filter that suppresses noise-dominated components while approximately inverting the remaining ones.
Further applications arise in the simulation of electrical networks, where the transient behavior of power grids and nonlinear circuits is modeled by large systems of differential(-algebraic) equations. Their numerical solution involves actions of the matrix exponential and related $\varphi$-functions, e.g., for efficient time integration with adaptive step sizes~\cite{wzc17,zwc13}.
Similarly, in mathematical finance, the discretization of evolution equations for European option pricing leads to matrix-function evaluations~\cite{ragn13}.

\section{A priori polynomial and rational approximations} \label{sec:fA_fixed_apriori}

For the large, sparse or otherwise structured matrices arising in many applications, the main operations that can be performed efficiently are matrix--vector products and, possibly, linear system solves. These therefore form the basis of most algorithms for approximating $\fAb$, naturally leading to a priori polynomial and rational approximations, in which the approximant $q \approx f$ is fixed in advance from coarse spectral information about $A$---an interval, a region, or the field of values enclosing its spectrum---rather than adapted to $\vb$ during the computation, as in the KSMs of \cref{sec:fA_polynomial_krylov,sec:fA_rational_krylov}. The label is convenient but not precise, since Leja interpolation (\cref{sec:leja_interp}) and least-squares fitting still make adaptive choices.

The behavior of these methods can be understood in terms of approximation problems over a suitable region of the complex plane.
Consider the general problem of minimizing the error
$\norm{\fAb - q(A)\vb}$, where $q$ is a polynomial or a rational function of a fixed degree.
When $A$ is Hermitian, its eigendecomposition $A = Q\diag(\lambda_1,\dots,\lambda_n)Q^H$ allows us to rewrite the error norm as
\begin{align*}\label{eq:prescr:error}
\norm{\fAb - q(A)\vb} &= \norm{\diag(f(\lambda_1) - q(\lambda_1),\dots,f(\lambda_n)-q(\lambda_n))\,Q^H\!\vb} \\
&\leq \max_{i=1,\dots,n} \abs{f(\lambda_i) - q(\lambda_i)} \, \norm{\vb}.
\end{align*}
Hence, a good approximation method is one that identifies $q$ such that $\abs{f(z)- q(z)}$ is small over a region containing the spectrum of $A$.
In the non-Hermitian case, the approximation problem is substantially different.
A non-Hermitian matrix admits a Jordan decomposition $A = Z J Z^{-1}$, which gives
\begin{equation*}
 \norm{\fAb - q(A)\vb} = \norm{Z \, (f(J) - q(J)) \, Z^{-1} \vb} \leq \norm{Z} \, \norm{Z^{-1}} \, \norm{f(J) - q(J)} \, \norm{\vb}.
\end{equation*}
Here $f(J)-q(J)$ is block diagonal, and each Jordan block of size greater than one involves derivatives of $f-q$ at the corresponding eigenvalue~(cf.~\cref{sec:def_jordan}).
For simplicity, assume that $A$ is diagonalizable, so that $J = \diag(\lambda_1,\dots,\lambda_n)$. Then
\begin{align*}
 \norm{\fAb - q(A)\vb} &\leq \norm{Z} \, \norm{Z^{-1}} \, \max_{i=1,\dots,n} \abs{f(\lambda_i) - q(\lambda_i)} \, \norm{\vb}.
 \end{align*}
Two new elements now enter the approximation problem.
First, the eigenvalues are complex, so the approximant must be accurate over a region of the complex plane.
Second, the eigenvectors can have a large influence through the eigenbasis condition number $\kappa(Z) = \norm{Z} \, \norm{Z^{-1}}$.
If $A$ is normal, $Z$ can be chosen unitary, so the eigenvector contribution disappears from the bound.
However, when $\kappa(Z)$ is necessarily large (as for highly nonnormal $A$), the eigenvalues alone may be a poor guide to the behavior of $\fAb - q(A)\vb$.
In this case, an effective approximant must take into account richer spectral information, such as the field of values or the pseudospectrum.

\subsection{Polynomial approximations} \label{sec:fixed_polynomial_approximation}
We begin with polynomial approximations, which only require matrix--vector products with $A$. Such methods are often easy to implement and parallelize efficiently, as they do not require inner products involving global synchronization; see also~\cref{sec:hpc}.

\subsubsection{Methods based on a truncated Taylor series} \label{sec:taylor}
A simple polynomial approximation is obtained by truncating the Taylor series~\eqref{eq:matrix_function_taylor} of $f(A)$ at degree $m$,
\begin{equation} \label{eq:truncated_taylor}
    \fAb \approx P_m^{z_0}(A) \vb := \sum_{j=0}^m c_j(A-z_0 I)^j\vb, \qquad c_j = \frac{f^{(j)}(z_0)}{j!}.
\end{equation}
Evaluating~\eqref{eq:truncated_taylor} requires $m$ matrix--vector products, but typically yields accurate approximations only when $A$ is sufficiently close to $z_0 I$. Consequently, Taylor-based methods are mainly used for the matrix exponential, where the argument can be scaled to reduce its norm. Indeed, for any integer $s\geq1$,
\begin{equation*}
    \exp(A) = \left(\exp\left(\tfrac{1}{s}A\right)\right)^s,
\end{equation*}
which allows approximating
\begin{equation*}
    \exp(A) \vb \approx \left(P_m^0\left(\tfrac{1}{s}A\right)\right)^s\vb
\end{equation*}
using $sm$ matrix--vector products. This relation also underlies scaling-and-squaring algorithms for the full matrix exponential; see, e.g.,~\cite{alhi09}.

The algorithm in~\cite{alhi11}, implemented in MATLAB as \texttt{expmv}, chooses $s$ and $m$ to minimize computational cost while satisfying a prescribed backward error tolerance. The selection is based on bounds involving $\norm{A^k}_1^{1/k}$, and a preliminary shift \mbox{$A \mapsto A - \mu I$} with $\mu = \tr{A}/n$ is used to further reduce the matrix norm. The method also allows for evaluating $\exp(t_i A) \vb$ at equidistant time points by repeated application.

Alternative parameter selection strategies are proposed in~\cite{iaad22}, while~\cite{ckz18} provides a detailed backward error analysis for the approach outlined above. In~\cite{almo25a}, Taylor-based methods are extended to linear combinations of $\varphi$-functions,
\begin{equation*}
    \sum_{j=0}^p \alpha_{j} \varphi_j(t A) b_j,
\end{equation*}
using adaptive truncation and a shift chosen from a power-based objective function, making the method applicable also in matrix-free settings. A block variant allows the simultaneous evaluation at several time points. Related algorithms for trigonometric and hyperbolic matrix functions are developed in~\cite{hika17}.

\subsubsection{Chebyshev approximation} \label{sec:chebyshev}
Another approach uses \emph{Chebyshev polynomials}, whose approximation properties are treated extensively in~\cite{tref13}. Their use for matrix functions was introduced for the time-dependent Schr\"odinger equation in~\cite{tako84}, extended to hyperbolic and parabolic PDEs in~\cite{tale86,tale89}, and subsequently to general matrix functions in~\cite{drkn89}.

Unlike Taylor approximation, Chebyshev methods require an estimate of the spectral region of $A$. They are thus particularly suitable for Hermitian matrices with $\Wcal(A) = [\lmin,\lmax]$, where spectral bounds are often available or easy to estimate.

For sufficiently regular $g$ on $[-1,1]$, the Chebyshev expansion is
\begin{equation*}
    g(z) = \sum_{j=0}^\infty c_j T_j(z),
\end{equation*}
where $T_j$ are the Chebyshev polynomials of the first kind, which satisfy
\begin{equation} \label{eq:chebyshev_polynomials_3term}
    T_0(z) \equiv 1, \qquad T_1(z) = z, \qquad T_j(z) = 2 z T_{j-1}(z) - T_{j-2}(z),\quad j\geq2,
\end{equation}
and the coefficients are given by
\begin{equation*}
    c_0 = \frac{1}{\pi}\int_\inv^1\frac{g(z)}{\sqrt{1-z^2}}\d z,\qquad c_j = \frac{2}{\pi}\int_\inv^1\frac{g(z)T_j(z)}{\sqrt{1-z^2}}\d z,\quad j\geq1.
\end{equation*}
These coefficients are known analytically for many important functions, including the exponential, and can otherwise be approximated by scalar quadrature.

Letting $t$ denote the affine transformation from $[\lmin,\lmax]$ to $[-1,1]$, one can truncate the Chebyshev expansion of $g = f\circ t^\inv$ to obtain
\begin{equation} \label{eq:chebyshev_fAb}
    \fAb \approx \sum_{j=0}^m c_j T_j(t(A)) \vb.
\end{equation}
For Hermitian $A$, the truncation error is bounded by $\norm{\vb} \sum_{j>m} \abs{c_j}$. If $g = f \circ t^\inv$ is analytic and bounded by $M_\rho$ in a Bernstein ellipse with parameter $\rho > 1$, this yields
\begin{equation*}
    \norm{\fAb-\sum_{j=0}^m c_j T_j(t(A)) \vb} \leq \frac{2 M_\rho}{\rho-1}\rho^{-m} \norm{\vb},
\end{equation*}
allowing the degree $m$ to be chosen a priori for a prescribed accuracy. In practice, one can alternatively monitor the decay of the Chebyshev coefficients, although this only provides a heuristic estimate of the truncation error.

Using the three-term recurrence~\eqref{eq:chebyshev_polynomials_3term}, evaluating~\eqref{eq:chebyshev_fAb} requires only $m$ matrix--vector products. Two standard implementations are Forsythe's algorithm~\cite{fors57} and Clenshaw's algorithm~\cite{clen55}, whose numerical stability is compared in~\cite{barr02}.

For further details and comparisons with other polynomial methods, see~\cite{bcr98,bevi00,gkl20,efls02}. Error estimates for nonanalytic functions are investigated in~\cite{shsh18}, while~\cite{mbgv22} applies Chebyshev approximation to multiscale diffusion processes on graphs. Extensions to non-Hermitian matrices are possible by considering complex spectral regions, but are more naturally treated using Faber polynomials, which we cover in \cref{sec:faber} below.

\subsubsection{Approximation by Faber polynomials} \label{sec:faber}

Faber polynomial approximations generalize the Chebyshev approach from real intervals to more general compact regions in the complex plane, making them particularly attractive for non-Hermitian matrices. Let $\Sigma \subset \spC$ be such that its complement in the extended complex plane is simply connected, let $\phi$ be the conformal mapping from $\bar{\spC}\setminus\Sigma$ onto the exterior of the unit disk, normalized by $\phi(\infty) = \infty$ and $\phi'(\infty) > 0$. The degree-$m$ \emph{Faber polynomial} is defined as the polynomial part of the Laurent expansion of $\phi(z)^m$ at infinity,
\begin{equation} \label{eq:faber_polynomials}
    F_m(z) := [\phi(z)^m]_+.
\end{equation}
For intervals and ellipses, these polynomials reduce, up to scaling, to shifted Chebyshev polynomials. If $f$ is analytic in a neighborhood of $\Sigma$, it admits a Faber series
\begin{equation} \label{eq:faber_series}
    f(z) = \sum_{j=0}^\infty\alpha_j F_j(z),\qquad \alpha_j = \frac{1}{2\pi i}\int_{\abs{w}=R}\frac{f(\psi(w))}{w^{j+1}}\d w,
\end{equation}
where $\psi = \phi^\inv$ and $R > 1$ is chosen within the region of analyticity of $f\circ\psi$. The coefficients can be computed analytically in certain cases or approximated by scalar quadrature. Truncating the series~\eqref{eq:faber_series} yields the approximation
\begin{equation} \label{eq:faber_approx}
    \fAb \approx \vy_m := \sum_{j=0}^m\alpha_j F_j(A) \vb.
\end{equation}
The degree $m$ in~\eqref{eq:faber_approx} can be chosen based on bounds for the truncation error of the Faber series. If $\Sigma$ is compact and convex with $\Wcal(A) \subseteq \Sigma$, then $\norm{F_j(A)} \leq 2$~\cite[Th\'eor\`eme~1.1]{beck05}. This yields
\begin{equation*}
    \norm{\fAb-\vy_m} \leq 2 \norm{\vb} \sum_{j>m} \abs{\alpha_j}.
\end{equation*}
The coefficient tail can be bounded using the analyticity of $f$ inside a larger level curve of the conformal mapping, giving geometric error estimates that allow selecting $m$ a priori~\cite{bere09}. Alternatively, the decay of the Faber coefficients can be monitored; however, this only provides a heuristic estimate, similarly to the Chebyshev case.

Another crucial practical issue is choosing $\Sigma$ such that it contains the spectrum, or preferably the field of values, of $A$. If suitable bounds are not known a priori, approximate eigenvalues from, e.g., the Arnoldi method can guide this choice; see, e.g.,~\cite[sect.~6]{mono01}. Crude estimates may suffice for entire functions, while singularities and poorly known spectral regions can limit the applicability of the method.

Using~\eqref{eq:faber_approx} in matrix function computations was first proposed in~\cite{mono01}, together with error estimates for several functions, including the exponential and trigonometric functions. Faber polynomials satisfy recurrence relations, which, unlike the Chebyshev three-term recurrence, generally involve an increasing number of terms; see~\cite{mono01} for their use in evaluating~\eqref{eq:faber_approx}. Applications of Faber approximation, in particular in the context of exponential integrators, are discussed in~\cite{bcv02,kls21,rps24}; see also~\cite{bere09} for a detailed analysis of approximation errors.

\subsubsection{Least squares polynomial approximation}
A different approach to polynomial approximation for Hermitian $A$ is proposed in~\cite{cas11}. Instead of truncating a series representation of $f$, it computes a least squares approximation of $f$ in a polynomial subspace. Given a basis $p_0(z),\dots,p_m(z)$ of polynomials, orthonormal with respect to an inner product $\ip{\cdot}{\cdot}$, we can write
\begin{equation*}
    \fAb \approx \sum_{j=0}^m \gamma_jp_j(A) \vb, \qquad \gamma_j = \ip{f(z)}{p_j(z)}.
\end{equation*}
The choice of inner product and polynomial basis influences both approximation quality and computational cost.

Orthonormal polynomials satisfy a three-term recurrence and can be generated by the Stieltjes procedure
\begin{equation*}
    p_0(z) \equiv c, \qquad \beta_jp_j(z) = (z - \alpha_{j-1}) p_{j-1}(z) - \beta_{j-1} p_{j-2}(z),\quad j = 1,2,\dots,
\end{equation*}
where $p_\inv(z) \equiv 0$; $c$ is chosen such that $\norm{p_0} = 1$; $\alpha_{j-1} = \ip{zp_{j-1}}{p_{j-1}}$; and $\beta_j$ ensures $\norm{p_j} = 1$~\cite{gaut04}. Setting $\vv_j := p_j(A) \vb$, we obtain
\begin{equation*}
    \fAb \approx \sum_{j=0}^m \gamma_j \vv_j,
\end{equation*}
where the vectors $\vv_j$ satisfy
\begin{equation*}
    \beta_j \vv_j = A \vv_{j-1} - \alpha_{j-1} \vv_{j-1} - \beta_{j-1} \vv_{j-2}.
\end{equation*}
To avoid numerical quadrature for computing the coefficients $\alpha_j,\beta_j,\gamma_j$,~\cite{cas11} proposes replacing $f$ by a cubic spline $s$ interpolating $f$ at knots $z_0 < \dots < z_k$, with $[\lmin,\lmax] \subseteq[z_0,z_k]$. Exploiting the piecewise polynomial structure of $s$ and a connection to Gauss--Chebyshev quadrature, all coefficients required for approximating $s(A) \vb$ can then be computed analytically~\cite[sect.~3]{cas11}.

The overall error depends on both the polynomial approximation degree $m$ and the quality of the spline approximation, making the choice of knots particularly important for functions with singularities or branch cuts. For example, to better resolve \mbox{$f(z) = z^\ihalf$} near the origin,~\cite[sect.~5.2]{cas11} proposes the graded mesh
\begin{equation*}
    z_0 = \frac{\lmin}{1 + a},\qquad z_\ell = (1 + a)^\ell z_0,\quad \ell = 1,\dots,k,
\end{equation*}
for a small parameter $a > 0$.

Like Chebyshev approximation (cf.~\cref{sec:chebyshev}), this approach requires an estimate of the spectral interval of $A$. The experiments in~\cite{cas11} suggest convergence rates comparable to restarted KSMs (cf.~\cref{sec:restarting}), but with lower run times due to the absence of inner products.

\subsubsection{Leja interpolation} \label{sec:leja_interp}

The Leja interpolation method approximates $\fAb$ by $p(A)\vb$, where the polynomial $p$ interpolates $f$ at a sequence of points near the spectrum of $A$. Like the Chebyshev approach in \cref{sec:chebyshev}, it relies on an a priori estimate of the spectral region of $A$, and it is routinely applied to non-Hermitian and nonnormal matrices, with the interpolation points placed on a segment, or more generally a compact set, adapted to an enclosure of $\Wcal(A)$. Its distinguishing feature is that Leja points form a nested sequence: raising the degree adds a single point without changing the previous ones, so the degree can be increased one point at a time until a stopping criterion is met, whereas the Chebyshev nodes of degree $m$ all change with $m$. Unlike in KSMs, the polynomial depends on $A$ only through the choice of the interpolation points. During the evaluation, $A$ enters through matrix--vector products alone.

This method has been used primarily for exponential integrators~\cite{ckor16,ckz18,deei22,det23,kor14} and for computing the matrix logarithm of positive definite matrices~\cite{mtk26}. Its application to other matrix functions has not yet been systematically explored.

The interpolant is conveniently written in Newton form. Given interpolation points $\xi_0, \xi_1, \ldots, \xi_m$ and the divided differences $f[\xi_0]$, $f[\xi_0, \xi_1]$, $\ldots$, $f[\xi_0, \ldots, \xi_m]$, the interpolating polynomial of degree $m$ is
\begin{equation} \label{eq:newton_interpolation}
    p_m(z) = \sum_{j=0}^{m} f[\xi_0, \ldots, \xi_j] \prod_{i=0}^{j-1}(z - \xi_i).
\end{equation}
Replacing $z$ by $A$ and applying to $\vb$ gives the approximation \mbox{$p_m(A) \vb \approx \fAb$}. It is computed by the two-term recurrence
\begin{equation} \label{eq:leja_recurrence}
    \vr_0 = \vb, \qquad \vr_j = (A - \xi_{j-1} I) \vr_{j-1}, \qquad \vp_j = \vp_{j-1} + f[\xi_0,\ldots,\xi_j]\,\vr_j,
\end{equation}
with $\vp_0 = f[\xi_0]\vb$. Each step requires one matrix--vector product and no inner products. Only a constant number of vectors is stored. The divided differences depend only on $f$ and the interpolation points, not on $A$ or $\vb$. They can therefore be precomputed once and reused for different vectors $\vb$.

As increasing the degree in~\eqref{eq:newton_interpolation} simply appends one term, the recurrence~\eqref{eq:leja_recurrence} exploits the nestedness of Leja points directly. These points are chosen from a compact set $K \subset \spC$, such that the first point $\xi_0 \in K$ satisfies $\abs{\xi_0} = \max_{z \in K} \abs{z}$. The subsequent points are defined by the greedy rule
\begin{equation} \label{eq:leja_points}
    \xi_m \in \argmax_{z \in K} \prod_{j=0}^{m-1} \abs{z - \xi_j}, \qquad m \geq 1.
\end{equation}
Each new point thus maximizes the product of its distances to all previous points. In practice, the maximization in~\eqref{eq:leja_points} is performed over a dense discrete grid on $K$. The fast Leja points of~\cite{bcr98} approximate this greedy construction and require only $\Ocal(m^2)$ scalar operations for $m$ points.

The set $K$ need not enclose $\spec(A)$. It suffices that $\spec(A)$, or preferably its field of values, lies in a suitable region around $K$ because Leja interpolants converge not only on $K$ itself but also inside every confocal ellipse whose foci are the endpoints of $K$, provided that $f$ is analytic in a larger such ellipse. Taking $K$ as a segment of the real line containing $\spec(A)$  leads to geometric convergence, at the same rate as for the Chebyshev approach in \cref{sec:chebyshev}, and superlinear convergence for entire functions such as the exponential. When more detailed spectral information is available (for example, when the eigenvalues are known to lie in multiple disjoint intervals), $K$ can instead be taken directly as that compact set in~\eqref{eq:leja_points}, allowing the interpolant to exploit spectral gaps.

Since the recurrence~\eqref{eq:leja_recurrence} produces one approximation per step, the iteration can be stopped once an a posteriori error estimate reaches the prescribed tolerance. The standard estimate is the norm of the last Newton update,
\begin{equation} \label{eq:leja_update_error}
    e_m = \abs{f[\xi_0, \ldots, \xi_m]} \cdot \norm{\vr_m},
\end{equation}
which equals $\norm{p_m(A) \vb - p_{m-1}(A) \vb}$ and yields an estimate of $\norm{p_{m-1}(A) \vb - \fAb}$. Round-off in the divided differences can cause \emph{fictitious convergence}, where $e_m$ keeps decreasing although the forward error has stagnated; the Newton divided-difference recurrence is itself prone to cancellation when interpolation points lie close together~\cite[sect.~10.4.1]{high08}. To guard against it, one monitors the mean of several consecutive updates rather than the last one alone~\cite{ckor16}. More generally, difference-based stopping estimates of this kind must be used with care: the last-update norm approximates the error of the \emph{previous} iterate rather than the current one, and in floating-point arithmetic there is no guarantee it will reach a prescribed tolerance~\cite[sect.~4.9.2]{high08}.

The degree is often selected in two stages. Before the iteration, an a priori analysis fixes a maximal degree $m_{\max}$. During the iteration, the estimate~\eqref{eq:leja_update_error} stops the computation once the tolerance appears to be reached. For the exponential, the backward error analysis in~\cite[sect.~3.1]{ckor16} provides, for each degree $m$, a threshold $\theta_m$ that depends on the tolerance and the interpolation interval. One then chooses $m_{\max}$ and the number of substeps $s$ in $\exp(A)\vb = \bigl(e^{\mu/s}\exp((A - \mu I)/s)\bigr)^s\vb$ such that $\norm{A - \mu I}/s \leq \theta_{m_{\max}}$ at minimal cost $s\,m_{\max}$, as for the Taylor series in \cref{sec:taylor}. The Leja method is then applied $s$ times with $(A - \mu I)/s$. A matrix-free implementation for exponential integrators is presented in~\cite{det23,dme25}.

\subsubsection{Comparison of a priori polynomial approximation methods}\label{sec:comparison_polynomial}
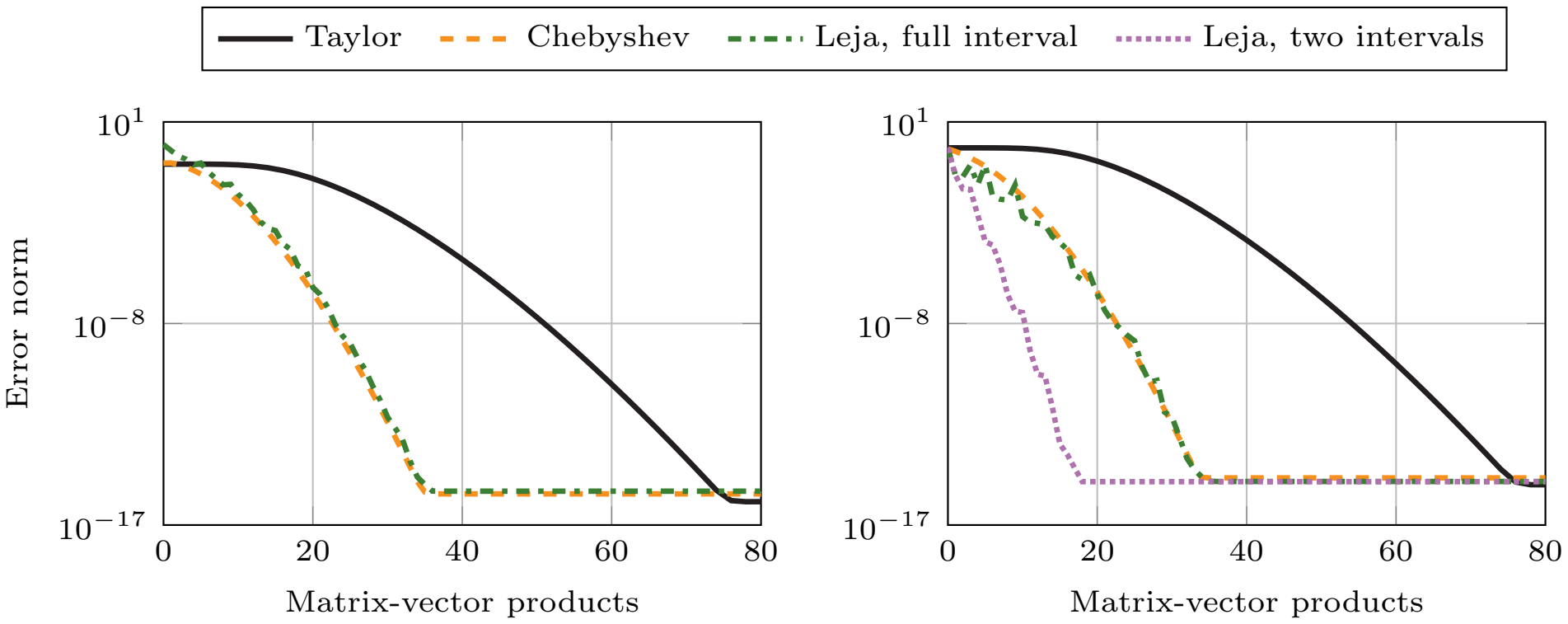
\begin{figure}
    \centering
    \pgfplotsset{height=0.37\linewidth,width=0.49\linewidth,compat=1.10,every axis/.append style={legend style={/tikz/every even column/.append style={column sep=6pt}}}}
\pgfplotsset{every tick label/.append style={font=\scriptsize}}

\noindent%
\begin{tikzpicture}[scale=1]%
\begin{groupplot}[group style={group size=2 by 1, horizontal sep=1.5cm}]

\nextgroupplot[cycle list name=list_convergence, grid=major, xlabel={\scriptsize Matrix-vector products}, ylabel={\scriptsize Error norm}, xmin = 0, xmax = 80, ymin = 1e-17, ymax = 1e1, ymode = log,unbounded coords=discard]

\addplot table[x=matvecs,y=taylor] {fig/dat/comparison_a_priori_polynomial_methods_problem1.dat};
\addplot table[x=matvecs,y=chebyshev] {fig/dat/comparison_a_priori_polynomial_methods_problem1.dat};
\addplot table[x=matvecs,y=leja] {fig/dat/comparison_a_priori_polynomial_methods_problem1.dat};

\nextgroupplot[cycle list name=list_convergence, grid=major,
xlabel={\scriptsize Matrix-vector products},
xmin = 0, xmax = 80, ymin = 1e-17, ymax = 1e1, ymode = log, legend to name=legend-figure-1,legend columns=4,unbounded coords=discard]

\addplot table[x=matvecs,y=taylor] {fig/dat/comparison_a_priori_polynomial_methods_problem2.dat};\addlegendentry{\scriptsize Taylor}
\addplot table[x=matvecs,y=chebyshev] {fig/dat/comparison_a_priori_polynomial_methods_problem2.dat};\addlegendentry{\scriptsize Chebyshev}
\addplot table[x=matvecs,y=leja] {fig/dat/comparison_a_priori_polynomial_methods_problem2.dat};\addlegendentry{\scriptsize Leja, full interval}
\addplot table[x=matvecs,y=leja_two_intervals] {fig/dat/comparison_a_priori_polynomial_methods_problem2.dat};\addlegendentry{\scriptsize Leja, two intervals}

\end{groupplot}

\node[anchor=south, inner sep=0pt, yshift=4mm]
    at ($(group c1r1.north west)!0.5!(group c2r1.north east)$)
    {\pgfplotslegendfromname{legend-figure-1}};

\end{tikzpicture}
    \caption{Convergence history of different polynomial approximation methods for $\exp(-tA) \vb$, $t=0.3$. The diagonal matrix $A \in \spR^{1000\times1000}$ has equispaced eigenvalues in $[10^{-2}, 10^2]$ (left) or 500 equispaced eigenvalues in $[10^{-2}, 10^{-1}]$ and 500 equispaced eigenvalues in $[90,100]$ (right), and $\vb$ is the normalized vector of ones.}\label{fig:comparison_polynomial}
\end{figure}

In \cref{fig:comparison_polynomial}, we compare different polynomial approximation methods for $\exp(-tA)\vb$ in a small numerical experiment.\footnote{Code to reproduce all numerical experiments in this survey is available at \url{https://doi.org/10.5281/zenodo.24593830}.} We choose $t = 0.3$, $A \in \spR^{1000 \times 1000}$ is a diagonal matrix with eigenvalues in the interval $[10^{-2}, 10^2]$ and $\vb$ is the vector of all ones, normalized to have unit Euclidean norm. In the left panel, the eigenvalues of $A$ are equidistantly spaced in the interval, and in the right panel, we modify $A$ such that it has 500 equispaced eigenvalues in each $[10^{-2}, 10^{-1}]$ and $[90,100]$.

We compare Taylor approximation (with a midpoint shift and two scaling stages), Chebyshev approximation, and Leja interpolation (both constructed using the enclosing interval $[10^{-2}, 10^2]$). For the second example, we additionally use Leja interpolation constructed on the two-interval set $K = [10^{-2}, 10^{-1}] \cup [90, 100]$ in~\eqref{eq:leja_points}. We observe that for the first example, Chebyshev approximation and Leja interpolation converge very similarly and substantially faster than the Taylor method. For the second example, these three methods behave essentially the same, while constructing the Leja points on the two-interval set improves the convergence speed substantially.

\subsection{Rational approximations} \label{sec:rational_approximation}

Depending on the properties of $f, A,$ and $\vb$, it might be necessary to use a polynomial $p$ of very high degree in the methods discussed in \cref{sec:fixed_polynomial_approximation} to achieve $p(A) \vb \approx \fAb$ with the desired accuracy. This is in particular the case if $f$ has singularities or branch cuts that lie inside (or close to) the spectral region of $A$. In such cases, it is often preferable to use an approximation $r(A) \vb \approx \fAb$ instead, where $r(z) = p(z)/q(z)$ with $p \in \Pi_m, q \in \Pi_\ell$ is a rational function of type $(m,\ell)$. Rational functions often approximate more efficiently than polynomials and thus typically require much lower degrees to obtain the same accuracy.

The price one pays for this in the context of matrix function approximation is that evaluating $r(A) \vb = p(A)(q(A))^\inv \vb = (q(A))^\inv p(A) \vb$ requires not only matrix--vector products, but also the solution of shifted linear systems.

Inverting a general denominator polynomial $q(A)$ is a nontrivial computational problem by itself, particularly if one wants to avoid forming the matrix $q(A)$ explicitly, which is necessary to obtain a stable and scalable algorithm for $\fAb$. For this reason, most rational approximation approaches for $\fAb$ rely on rational functions in \emph{partial fraction form}. For example, if $r$ has only simple poles, one can write
\begin{equation} \label{eq:partial_fraction_decomposition}
    r(z) = \ptil(z) + \sum_{i=0}^\ell \frac{\omega_i}{z-\xi_i},
\end{equation}
where $\ptil(z)$ is a polynomial and $\{\xi_i\}_{i=1}^\ell$ are the poles of $r$. When using~\eqref{eq:partial_fraction_decomposition} for approximating $\fAb$, the polynomial part $\ptil(A) \vb$ can be evaluated easily, and evaluating $r(A) \vb$ essentially reduces to solving a family of shifted linear systems,
\begin{equation} \label{eq:shifted_linear_systems}
    (A-\xi_i I) \vx^{(i)} = \vb,
\end{equation}
after which one can assemble
\begin{equation} \label{eq:rAb_pfe}
    r(A) \vb = \ptil(A) \vb + \sum_{i=0}^\ell \omega_i \vx^{(i)}.
\end{equation}

Efficiently solving shifted linear systems~\eqref{eq:shifted_linear_systems} is an active research area in its own right, and we refer the reader to the closely related surveys on subspace recycling~\cite{ssk20} and preconditioning for shifted linear systems~\cite{berg20}, as well as~\cite[sect.~14]{sisz06}.  We also highlight~\cite{bpd18} for a discussion specific to the systems arising from partial fraction expansions for $\fAb$. Note that when using a (sparse) direct solver for the shifted systems, the resulting algorithm is technically embarrassingly parallel, as all systems~\eqref{eq:shifted_linear_systems} can be solved independently, and one only needs to assemble the result~\eqref{eq:rAb_pfe} once in the end.  The efficiency of such an approach depends heavily on the choice of direct solver and how it is implemented; see also \cref{sec:hpc}.  When the systems~\eqref{eq:shifted_linear_systems} cannot efficiently be solved by a direct method, it can be attractive to use a KSM, which allows for solving all systems at once at only a marginally higher cost than for a single system; see \cref{sec:multishift} below for details.

\begin{remark} \label{rem:shifted_linear_systems}
    The same shifted linear systems~\eqref{eq:shifted_linear_systems} recur throughout this survey. In the partial fraction methods above, the shifts are known a priori, but the same systems arise with adaptively generated shifts in rational KSMs, where their solution is the dominant per-iteration cost. We treat the special case of a single repeated shift in \cref{sec:fA_rational_krylov_SI,sec:fA_rational_krylov_ext} and a general solution of these systems in \cref{sec:fA_rational_krylov_inner_outer} as part of inner-outer solvers. Beyond their role as a computational kernel, shifted systems also serve as a tool for error estimation, since the Krylov approximation error can be expressed through the errors of shifted systems in the same subspace (\cref{sec:errest_integration_quadrature}).  Despite their crucial role in $\fAb$ (and other) computations, a complete survey and performance analysis for different, often hotly debated approaches, remains open.
\end{remark}

An alternative to partial fraction expansions is available when a rational approximant is given in \emph{continued fraction form}. In this case, $r(A) \vb$ can be obtained from a single augmented linear system with a block tridiagonal coefficient matrix constructed from the continued fraction~\cite{fkt21,tsol23}.

In the following, we highlight how these rational approximations have been used in matrix function computations, and how suitable ones can be obtained.

\subsubsection{Explicit and best rational approximations}\label{sec:rational_approximation_explicit}

Certain functions admit particularly effective rational approximations based on classical minimax approximation theory, which minimizes the maximum (worst-case) approximation error over a prescribed domain.

Pad\'e approximants to $e^{z}$ are a classical family of rational functions with explicit coefficients, obtained by matching the Taylor expansion of $e^z$ at the origin. They are central to scaling-and-squaring algorithms for the exponential~\cite[sect.~10.3]{high08},~\cite{alhi09,guna16}, although the required matrix squaring is less convenient when only $e^A\vb$ is sought. For matrices with eigenvalues on or near the negative real axis, best uniform rational approximations (BURAs) of the exponential are particularly attractive. The existence of geometrically convergent rational approximations on the entire negative real half-axis is established in~\cite{cmv69}, and numerical constructions are investigated in~\cite{crv84}. Writing $E_\ell$ for the best uniform approximation error of type $(\ell,\ell)$ on $(-\infty,0]$,
\begin{equation*}
    \lim_{\ell \to \infty} E_\ell^{1/\ell} = \frac{1}{9.2890254919208189\ldots};
\end{equation*}
see~\cite{gora89}. The resulting Chebyshev rational approximation method (CRAM) has been successfully applied to matrix exponentials arising in stiff nuclear depletion problems~\cite{pusa16}. The rational approximants have complex conjugate pole-residue pairs and can be evaluated through partial fraction expansions; coefficients for degrees up to 48 are tabulated in~\cite{pusa16}. Related approximations with prescribed real poles have been investigated in~\cite{ande81,borw83}, including recent constructions with shared poles for approximating $e^{-tA} \vb$ over an entire time interval~\cite{gush26a}.

Another prominent example is the matrix sign function, for which Zolotarev's solution of the rational approximation problem on two disjoint real intervals yields explicit formulas involving elliptic functions~\cite{efls02,zolo77}. For a Hermitian matrix $A$ with spectrum contained in $[-b,-a]\cup[a,b]$, $0 < a < b$, the corresponding odd rational approximant can be written as
\begin{equation*}
    r_\ell(z) = z \sum_{i=1}^{\ell} \frac{\omega_i}{z^2 + t_i},
\end{equation*}
where $t_i,\omega_i > 0$. The approximation error decreases geometrically with $\ell$, with a convergence exponent that depends logarithmically on $b/a$. The partial fraction representation allows $r_\ell(A) \vb$ to be evaluated using shifted linear systems with coefficient matrices $A^2+t_i I$. Applications to the matrix sign function, including error bounds, deflation techniques, and extensions to non-Hermitian matrices and multiple right-hand sides, are discussed in~\cite{birk15,bbfh10,scha08,efls02}. Closely related Zolotarev approximants have also been used to build rational minimax iterations for the matrix square root~\cite{gawl19}.

For fractional powers, another approach relies on BURAs---the fractional-power analogue of the best uniform approximations of the exponential discussed above. Let $r_{\alpha,\ell}$ denote the best rational approximant of type $(\ell,\ell)$ to $z^\alpha$, $0 < \alpha < 1$, on $[0,1]$. For an HPD matrix $A$ with $\lambda_{\min} \geq a > 0$,
\begin{equation*}
    A^{-\alpha} \vb \approx a^{-\alpha}r_{\alpha,\ell}(aA^\inv) \vb.
\end{equation*}
The rational function on the right can be rewritten in partial fraction form involving shifted systems with $A$. The minimax approximation error asymptotically scales like $\Ocal(4^{1+\alpha}\sin(\pi\alpha)\exp(-2\pi\sqrt{\alpha\ell}))$, yielding root-exponential convergence independent of the upper spectral bound~\cite{stahl03}. BURA-based methods for fractional powers of sparse positive definite matrices have been developed and analyzed in~\cite{hlmm20,hlmm19,hlmv18,koma24}, including variants with different scaling and approximation strategies. Unlike the Zolotarev constructions, the coefficients of these general minimax approximants are not available in closed form and must be computed numerically.

\subsubsection{Rational approximations arising from quadrature rules} \label{sec:rational_approximation_quadrature}

A conceptually different approach for constructing rational approximations is to apply a quadrature rule to an integral representation of $f$. For example, an $\ell$-point rule with nodes $t_i$ and weights $\omega_i$ applied to the Stieltjes representation~\eqref{eq:stieltjes_function} yields
\begin{equation*}
    f(z) \approx a + \sum_{i=1}^{\ell} \frac{\omega_i}{z+t_i},
\end{equation*}
a rational approximation in partial fraction form with poles $-t_i$. Similarly, quadrature applied to the Cauchy integral representation~\eqref{eq:matrix_function_cauchy} produces rational approximations whose poles are determined by the quadrature nodes on the contour. The convergence behavior depends strongly on the choice of integral representation, variable transformation, and quadrature rule.

Some of the approaches below were originally proposed for approximating the dense matrix function $f(A)$, but all of them generalize directly to the case of $\fAb$ by simply replacing explicit computation of matrix inverses with the solution of linear systems.

Early contour-quadrature methods for matrix functions arose in the numerical solution of parabolic evolution equations~\cite{sst00,sst03}. Related methods for the matrix exponential build on numerical inverse Laplace transformation, notably Talbot's method~\cite{talbot79}. Trapezoidal quadrature along parabolic, hyperbolic, and Talbot-type contours yields rational approximations to the exponential with geometric convergence~\cite{tws06,wetr07}; the connection to rational approximation on the negative real axis is examined in detail in~\cite{tws06}. Such contour methods were also developed for the $\varphi$-functions occurring in exponential integrators~\cite{sctr07}.

For functions with branch cuts or singularities, such as fractional powers and the logarithm, an influential conformal-mapping approach is introduced in~\cite{hht08}. For matrices with real positive eigenvalues in $[\lmin,\lmax]$, a conformal mapping based on Jacobi elliptic functions transforms the Cauchy integral into a form amenable to the periodic trapezoidal rule. The resulting approximations converge geometrically with error of order $\Ocal\left(\exp(-\pi^2\ell/(\log(\lmax/\lmin)+3))\right)$, so that the convergence rate deteriorates only logarithmically when the spectral interval grows. For the square root,~\cite[sect.~4]{hht08} proposes a modification which doubles the convergence exponent. The connection to rational approximations is discussed explicitly in~\cite[sect.~5]{hht08}.

Much subsequent work addresses (inverse) fractional powers of positive operators. For $0 < \alpha < 1$, the Stieltjes representation of $z^{-\alpha}$ becomes, after setting $t = e^s$,
\begin{equation*}
    z^{-\alpha}
    = \frac{\sin(\pi \alpha)}{\pi} \int_0^\infty \frac{t^{-\alpha}}{z + t}\, \d t
    = \frac{\sin(\pi\alpha)}{\pi} \int_{-\infty}^\infty \frac{e^{(1 - \alpha)s}}{z + e^s}\d s.
\end{equation*}
Applying the trapezoidal rule with step size $h > 0$ and truncating the sum gives the so-called sinc-quadrature approximation
\begin{equation} \label{eq:fractional_power_sinc_rule}
    r_{h,k,\ell}(z) = \frac{h \sin(\pi \alpha)}{\pi} \sum_{i=-k}^{\ell} \frac{e^{(1 - \alpha)ih}}{z + e^{ih}}.
\end{equation}
The poles are real, negative, and geometrically spaced. The transformed integrand is analytic in a horizontal strip containing the real axis and decays exponentially as $s \to \pm\infty$; by balancing discretization and truncation errors, one obtains root-exponential convergence of order $\Ocal(\exp(-c\sqrt{\ell}))$ for a suitable choice of $h$, $k$, and $\ell$, with estimates also available for unbounded operators~\cite{blp19,bp17}.

Another approach maps the Stieltjes integral to the interval $[-1,1]$ via the variable transformation $t = \tau(1-s)/(1+s)$ and applies Gauss--Jacobi quadrature with weight $(1-s)^{-\alpha}(1+s)^{\alpha-1}$; see~\cite{acno17,acno19}. The resulting rational approximants are related to Pad\'e approximants of $z^{-\alpha}$ with expansion point $\tau$. Convergence is geometric on fixed bounded positive spectral intervals, while degree-dependent choices of $\tau$ lead to algebraic estimates uniform on unbounded spectra~\cite{acno19}. Further constructions employ Gauss--Laguerre quadrature after splitting the integral into two exponentially weighted integrals~\cite{acno22lag}, or Gauss--Legendre quadrature for $z^\ihalf$ after transforming it into two integrals with analytic integrands on the interval $[0,1]$; see~\cite{deno23}. The latter yields a more favorable condition-number dependence than the Gauss--Jacobi construction for the inverse square root. Double-exponential transformations combined with the trapezoidal rule have been studied for the matrix logarithm~\cite{tasmz20} and fractional powers~\cite{acno22,tasmkz21}, with particular attention to truncation errors.

No quadrature construction is uniformly preferable. Conformal-mapping methods are attractive when both ends of a bounded positive spectral interval are known, whereas sinc and Gauss--Laguerre quadrature can be used without an upper spectral bound. Gauss--Jacobi quadrature gives a simple real-pole construction, while the Gauss--Legendre approach is particularly competitive for inverse square roots.

Quadrature-based rational approximations also exist for the weighted geometric mean $A \#_t B = A (A^\inv B)^t$, where $0 \le t \le 1$ and $A$ and $B$ are HPD~\cite{biia24}.
The quadrature formulas have the form
\begin{equation} \label{eq:weighted-geomean}
    (A \#_t B) \vb \approx \sum_{i=0}^N w_i A(r_i A + s_i B)^\inv B \vb,
\end{equation}
and using the identity $(A \#_t B)^\inv = B^\inv (B \#_t A) A^\inv$, one can similarly approximate $(A \#_t B)^\inv \vb$ using a quadrature formula.
Fasi and Iannazzo~\cite{faia18} propose two Gauss--Jacobi formulas for approximating the actions of the weighted geometric mean \(A\#_tB\) and its inverse on a vector.
Both formulas yield positive definite shifted linear systems in~\eqref{eq:weighted-geomean}, and they only differ in the integral representation of $z^\alpha$ from which they are derived: one uses a Stieltjes-type representation, whose integrand is analytic on $[-1, 1]$ for all $\alpha \in [0,1]$, while the other uses a different change of variable that yields weaker analyticity properties for all but a few special values of $\alpha$.
The convergence speed of these formulas is governed by the spectrum of the HPD matrix $A^\half B^\inv A^\half$.
They also adapt the conformal-map quadrature of Hale--Higham--Trefethen for fractional powers, which can converge very rapidly but may require non-Hermitian or non-positive definite shifted systems for $\alpha \neq 1/2$.

\begin{figure}
    \centering
    \pgfplotsset{height=0.37\linewidth,width=0.49\linewidth,compat=1.10,every axis/.append style={legend style={/tikz/every even column/.append style={column sep=6pt}}}}
\pgfplotsset{every tick label/.append style={font=\scriptsize}}

\begin{tikzpicture}[scale=1]%
\begin{groupplot}[group style={group size=2 by 1, horizontal sep=1.5cm}]

\nextgroupplot[cycle list name=list_convergence, grid=major, xlabel={\scriptsize Shifted solves}, ylabel={\scriptsize Error norm}, xmin = 0, xmax = 100, ymin = 1e-17, ymax = 1e1, ymode = log,unbounded coords=discard]

\addplot table[x=solves,y=gauss_jacobi] {fig/dat/comparison_a_priori_rational_methods_problem1.dat};
\addplot table[x=solves,y=sinc] {fig/dat/comparison_a_priori_rational_methods_problem1.dat};
\addplot table[x=solves,y=zolotarev] {fig/dat/comparison_a_priori_rational_methods_problem1.dat};
\addplot table[x=solves,y=bura] {fig/dat/comparison_a_priori_rational_methods_problem1.dat};

 \nextgroupplot[cycle list name=list_convergence, grid=major,
 xlabel={\scriptsize Shifted solves},
 xmin = 0, xmax = 100, ymin = 1e-17, ymax = 1e1, ymode = log, legend to name=legend-figure-2, legend columns=4, unbounded coords=discard]

\addplot table[x=solves,y=gauss_jacobi] {fig/dat/comparison_a_priori_rational_methods_problem2.dat};\addlegendentry{\scriptsize Gauss--Jacobi quad.}
\addplot table[x=solves,y=sinc] {fig/dat/comparison_a_priori_rational_methods_problem2.dat};\addlegendentry{\scriptsize Sinc quad.}
\addplot table[x=solves,y=zolotarev] {fig/dat/comparison_a_priori_rational_methods_problem2.dat};      \addlegendentry{\scriptsize Zolotarev approx.}
\addplot table[x=solves,y=bura] {fig/dat/comparison_a_priori_rational_methods_problem2.dat};      \addlegendentry{\scriptsize BURA}

\end{groupplot}
\node[anchor=south, inner sep=0pt, yshift=4mm]
    at ($(group c1r1.north west)!0.5!(group c2r1.north east)$)
    {\pgfplotslegendfromname{legend-figure-2}};
\end{tikzpicture}
\caption{Convergence history of different rational approximation methods for $A^{-1/2}\vb$. The diagonal matrix $A \in \spR^{1000\times1000}$ has equispaced eigenvalues in $[10^\inv,10]$ (left) or $[10^{-2},10^2]$ (right), and $\vb$ is the normalized vector of ones.}
\label{fig:comparison_rational}
\end{figure}
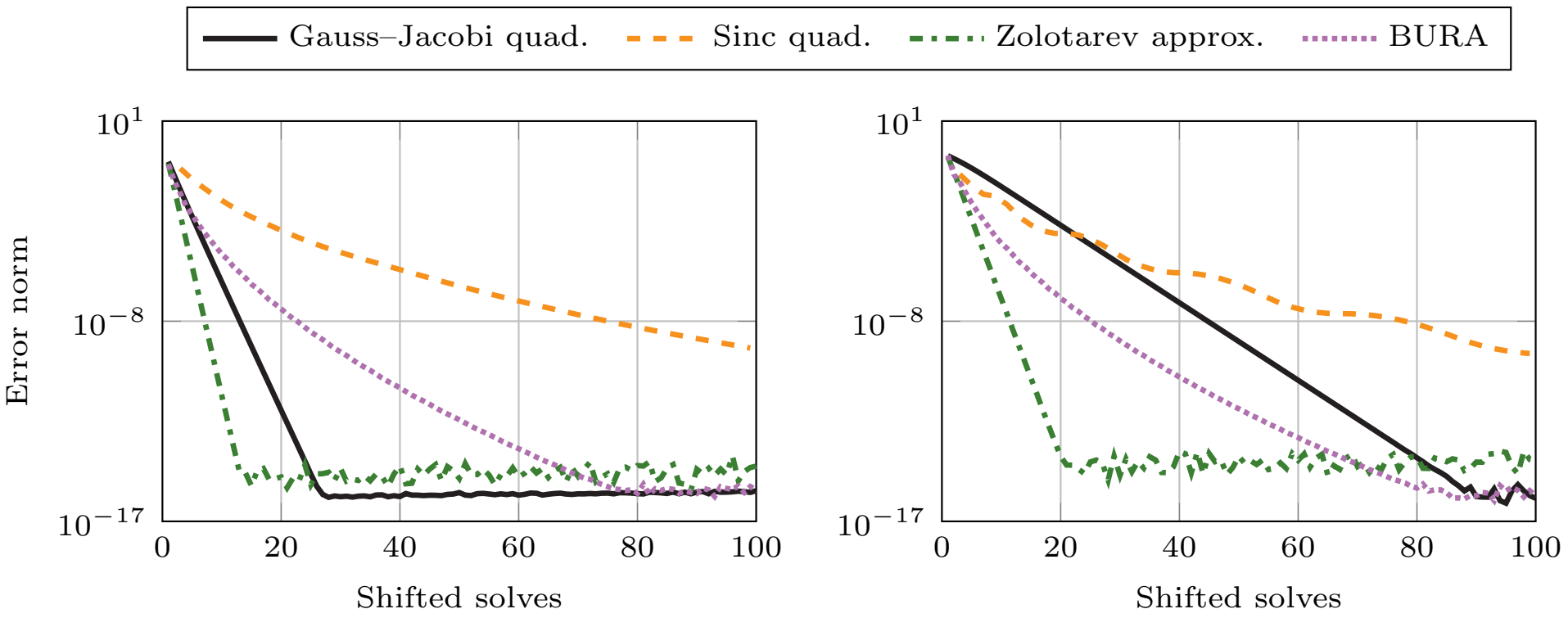

\subsubsection{Comparison of a priori rational approximation methods}\label{sec:comparison_rational}

\Cref{fig:comparison_rational} compares different rational approximation methods for $A^{-1/2}\vb$ in a small numerical experiment. $A \in \spR^{1000 \times 1000}$ is a diagonal matrix with equidistantly spaced eigenvalues in the interval $[10^{-1}, 10^1]$ or $[10^{-2}, 10^2]$. We compare rational approximations from Gauss--Jacobi quadrature and from sinc-quadrature~\eqref{eq:fractional_power_sinc_rule} with $k = \ell$ and step size $h = \frac{2\pi}{\sqrt{k}}$, the optimal Zolotarev approximation, and a BURA. As expected, the Zolotarev approximation requires the lowest degree of the four tested methods to reach a given accuracy. The methods differ markedly, however, in their sensitivity to the conditioning. Gauss--Jacobi quadrature is competitive with Zolotarev on the better conditioned problem, but its required degree grows substantially on the worse conditioned one. The BURA and sinc-quadrature methods behave in the opposite way: both converge more slowly, with sinc-quadrature being the slowest of all, yet their accuracy is almost unaffected by the conditioning.  On the ill-conditioned problem BURA overtakes Gauss--Jacobi quadrature.

\section{Polynomial Krylov subspace methods} \label{sec:fA_polynomial_krylov}

KSMs are among the most popular approaches for computing $\fAb$ efficiently and accurately. While they have been used since the 1950s for solving linear systems and finding eigenvalues~\cite{arno51,hest52,lanc50}, their first applications to matrix function actions date back to the late 1980s and early 1990s~\cite{drkn89,eric90,kniz91,saad92}.

\subsection{Arnoldi and Lanczos approximations for \texorpdfstring{$\fAb$}{f(A)b}}

The $m$th Krylov subspace corresponding to a matrix $A$ and a vector $\vb$ is defined as
\begin{equation} \label{eq:krylov_subspace}
    \spK_m(A,\vb) = \spn\{\vb,A\vb,A^2\vb,\dots,A^{m-1} \vb\} = \{p_{m-1}(A) \vb: p_{m-1} \in \Pi_{m-1}\}.
\end{equation}
A generic approximation to $\fAb$ from~\eqref{eq:krylov_subspace} can be obtained by a Rayleigh--Ritz procedure. Denoting by $W_m = [\vw_1,\dots,\vw_m] \in \spC^{n\times m}$ a basis of~\eqref{eq:krylov_subspace}, it is given by
\begin{equation} \label{eq:rayleigh_ritz_approximation}
    \vf_m := W_m f(W_m^\dagger A W_m)W_m^\dagger \vb.
\end{equation}
For stability and numerical efficiency, one typically uses an orthonormal basis, which can be computed by Arnoldi's method~\cite{arno51} using modified Gram--Schmidt orthogonalization. The resulting vectors $\vv_1,\dots,\vv_i$ form nested bases of $\spK_i(A,\vb)$, $i = 1,\dots,m$. Collecting them in $V_m = [\vv_1,\dots,\vv_m]$ and the orthogonalization coefficients in the upper Hessenberg matrix $H_m \in \spC^{m\times m}$ yields the \emph{Arnoldi relation}
\begin{equation} \label{eq:arnoldi_relation}
    AV_m = V_m H_m + h_{m+1,m} \vv_{m+1} \ve_m^H.
\end{equation}
As $V_m^H\!AV_m = H_m$ and $V_m^H\!\vb = \ve_1\norm{\vb}$, the approximation~\eqref{eq:rayleigh_ritz_approximation} becomes
\begin{equation} \label{eq:arnoldi_approximation}
    \vf_m := V_m f(V_m^H\!AV_m)V_m^H\!\vb = V_m f(H_m) \ve_1\norm{\vb},
\end{equation}
the so-called \emph{Arnoldi approximation}, where the compressed matrix $H_m$ is obtained directly from the Arnoldi process. For Hermitian $A$, the basis vectors satisfy a three-term recurrence and Arnoldi reduces to the short-recurrence \emph{Lanczos process}~\cite{lanc50}. Then $H_m$ is tridiagonal and~\eqref{eq:arnoldi_approximation} is called the \emph{Lanczos approximation}.

For further reading on Krylov subspaces, see, e.g., \cite{saad00}.  Moreover, note that in finite precision arithmetic (FPA), the Arnoldi and Lanczos algorithms are not equivalent for Hermitian matrices, since the short recurrence used by Lanczos is more sensitive to rounding errors, which leads to a greater loss of orthogonality; see, e.g.,~\cite{list13}.

Since Krylov subspace approximations are polynomial approximations, the considerations of \cref{sec:fA_fixed_apriori} about the difference between Hermitian and non-Hermitian matrices apply here as well, and lead to different convergence behavior of the algorithms. In addition, the Faber--Manteuffel theorem~\cite{fama84} shows that, for non-Hermitian matrices, there is in general no Arnoldi-like algorithm that produces an orthonormal basis $V_m$ with a recurrence of fixed length per iteration (a short recurrence). Consequently, memory-efficient Krylov subspace approximations are more difficult to obtain in the non-Hermitian case.

\subsubsection{Convergence rate of the Arnoldi and Lanczos approximation} \label{sec:convergence_polynomial}
An important feature of~\eqref{eq:arnoldi_approximation} is its \emph{exactness} for polynomials of degree at most $m-1$, i.e., $\vf_m = \fAb$ in this case~\cite[Lem.~3.1]{saad92}. This is the basis for many convergence results and the following characterization.

\begin{theorem}[{\cite[Thm.~4.3]{eric90}, \cite[Thm.~3.3]{saad92}}] \label{thm:arnoldi_interpolation_characterization}
    Let $A \in \spC^{n\times n}$, $\vb \in \spC^n$ and let $f$ be defined on the spectrum of $H_m$ from~\eqref{eq:arnoldi_relation}. Then
    \begin{equation*}
        \vf_m = \ptil_{m-1}(A) \vb,
    \end{equation*}
    where $\ptil_{m-1}$ is the unique polynomial of degree at most $m-1$ interpolating $f$ on the spectrum of $H_m$ in the Hermite sense.
\end{theorem}

Thus, similarly to $\fAb$ itself (cf.~\cref{def:matrix_function_interpolation}), the Arnoldi approximation is characterized by polynomial interpolation, but at different and fewer points. Moreover, once $\spK_m(A,\vb)$ becomes invariant under $A$, the approximation is exact. Hence, Arnoldi terminates after at most $n$ iterations in exact arithmetic.

Another important result, given in~\cite[Prop.~3.1]{bere09} and based on the Crouzeix--Palencia theorem~\cite{crpa17} and the recently proven Crouzeix conjecture~\cite{jin26,losc26}, relates the Arnoldi error to polynomial approximation of $f$ on $\Wcal(A)$. This is known as \emph{quasi-optimality}; the original bound in~\cite{bere09} had a larger constant, based on~\cite{crou07}.

\begin{theorem} \label{thm:quasioptimality}
    Let $A \in \spC^{n\times n}$, $\vb \in \spC^n$, and let $f$ be analytic on $\Wcal(A)$. Then
\begin{equation} \label{eq:quasioptimality}
        \norm{\fAb-\vf_m} \leq 2K\norm{\vb}\min_{p \in \Pi_{m-1}}\max_{z \in \Wcal(A)} \abs{f(z)-p(z)},
\end{equation}
    where $K = 1$ if $A$ is normal and $K = 2$ otherwise.
\end{theorem}
Earlier connections between Arnoldi convergence and polynomial approximation were established in~\cite{drkn89,drkn95,tale89}. Since~\cref{thm:quasioptimality} depends on $f$ and the shape and location of $\Wcal(A)$, numerous function-specific convergence results exist. We highlight two important examples.

For the matrix exponential, bounds are given in~\cite{holu97} for various shapes of $\Wcal(A)$, including intervals on the real or imaginary axis, disks, and drop-shaped regions. We recall the result for Hermitian positive semidefinite $A$ here.

\begin{theorem}[{{\cite[Thm.~2]{holu97}}}]\label{thm:convergence_exp_holu}
    Let $A$ be Hermitian positive semidefinite with $\Wcal(A) \subseteq[0,4\rho]$, let $\norm{\vb} = 1$, and let $\vf_m$ be the Lanczos approximation~\eqref{eq:arnoldi_approximation} for $f(z) = e^{-tz}$. Then
    \begin{equation} \label{eq:convergence_exp_holu}
        \norm{\exp(-tA) \vb-\vf_m} \leq
        \begin{cases}
            10e^{-\frac{m^2}{5\rho t}}, & \text{if }\sqrt{4\rho t} \leq m\leq2\rho t,\\
            \frac{10e^{-\rho t}}{\rho t}\left(\frac{e\rho t}{m}\right)^m, & \text{if }m\geq2\rho t.
        \end{cases}
    \end{equation}
\end{theorem}

While the original proof uses contour integration,~\cite[sect.~4]{bere09} obtains an essentially equivalent result from polynomial approximation, using \cref{thm:quasioptimality}. In particular,~\cref{thm:convergence_exp_holu} guarantees superlinear convergence independently of the eigenvalue distribution. Such behavior is characteristic of the exponential and, more generally, entire functions of order one~\cite[Thm.~4.2]{eier06}; in other cases, superlinear convergence is often tied to eigenvalue clusters or outliers. Related refinements for approximating $\exp(-tA) \vb$ via a rational function followed by a KSM are discussed in~\cite{losi06,wuwe10}. An analysis for methods employing the ``augmentation trick''~\eqref{eq:exponential_phi_trick} which takes into account how this affects the field of values is given in~\cite{lisc26}.

For Stieltjes functions (cf.~\cref{sec:complete_monotonicity}), the following bound instead predicts linear convergence.

\begin{theorem}[{adapted from~\cite[Cor.~4.4]{fgs14a}}]\label{thm:convergence_stieltjes}
    Let $A$ be HPD with $\Wcal(A) \subseteq[\lmin,\lmax]$, let $\norm{\vb} = 1$, let $\vf_m$ be the Lanczos approximation~\eqref{eq:arnoldi_approximation} for a Stieltjes function $f$ and let $t_0$ be the left endpoint of the support of the its measure $\mu$. Then
\begin{equation} \label{eq:convergence_stieltjes}
        \norm{\fAb-\vf_m} \leq \sqrt{\lmax}f(\sqrt{\lmin\lmax})\left(\frac{\sqrt{\frac{\lmax+t_0}{\lmin+t_0}}-1}{\sqrt{\frac{\lmax+t_0}{\lmin+t_0}}+1}\right)^m.
\end{equation}
\end{theorem}

For $t_0 = 0$, as for inverse fractional powers, the convergence factor reduces to $(\sqrt\kappa-1)/(\sqrt\kappa+1)$, agreeing with the classical textbook conjugate gradient (CG) bound for linear systems~\cite[eq.~(6.107)]{saad00}.

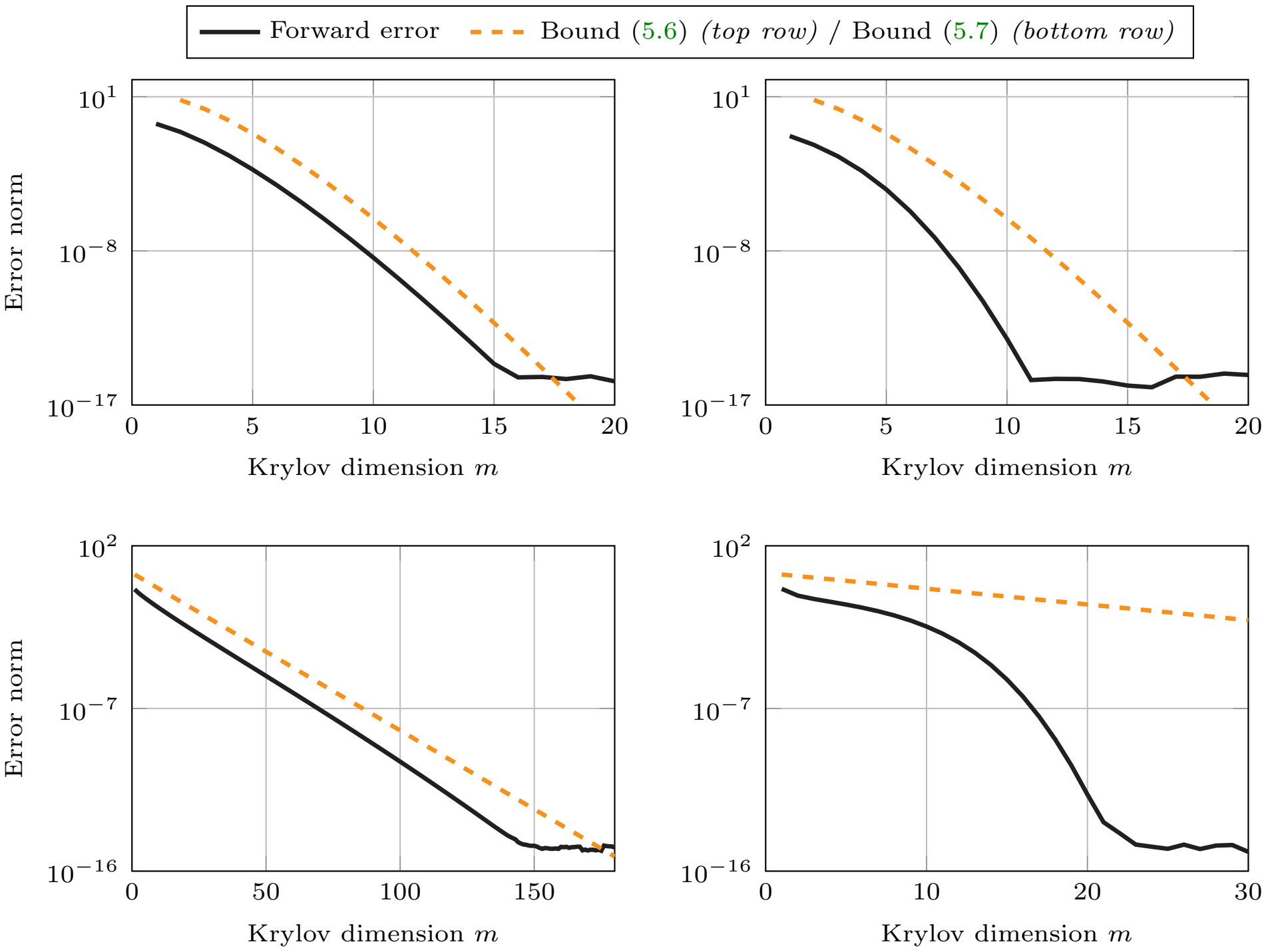
\begin{figure}
    \centering
    \pgfplotsset{height=0.37\linewidth,width=0.49\linewidth,compat=1.10,every axis/.append style={legend style={/tikz/every even column/.append style={column sep=6pt}}}}
\pgfplotsset{every tick label/.append style={font=\scriptsize}}

\begin{tikzpicture}[scale=1]%
\begin{groupplot}[group style={group size=2 by 2, vertical sep=1.4cm, horizontal sep=1.5cm}]

\nextgroupplot[legend columns=2, legend to name=legend-figure-3, cycle list
name=list_convergence, grid=major,
xlabel={\scriptsize Krylov dimension $m$},
ylabel={\scriptsize Error norm},
xmin = 0, xmax = 20, ymin = 1e-17, ymax = 1e2, ymode = log]

\addplot+ table [x ={iter},y ={error}] {fig/dat/krylov_a_priori_bounds_exponential1.dat};\addlegendentry{\scriptsize Forward error}
\addplot+ table [x ={iter},y ={bound}] {fig/dat/krylov_a_priori_bounds_exponential1.dat};\addlegendentry{\scriptsize Bound~\eqref{eq:convergence_exp_holu} \emph{(top row)} / Bound~\eqref{eq:convergence_stieltjes} \emph{(bottom row)}}

\nextgroupplot[cycle list name=list_convergence, grid=major,
xlabel={\scriptsize Krylov dimension $m$},
xmin = 0, xmax = 20, ymin = 1e-17, ymax = 1e2, ymode = log]

\addplot+ table [x ={iter},y ={error}] {fig/dat/krylov_a_priori_bounds_exponential2.dat};
\addplot+ table [x ={iter},y ={bound}] {fig/dat/krylov_a_priori_bounds_exponential2.dat};

\nextgroupplot[legend columns=2, cycle list name=list_convergence, grid=major,
xlabel={\scriptsize Krylov dimension $m$},
ylabel={\scriptsize Error norm},
xmin = 0, xmax = 180, ymin = 1e-16, ymax = 1e2, ymode = log]

\addplot+ table [x ={iter},y ={error}] {fig/dat/krylov_a_priori_bounds_invsqrt1.dat};
\addplot+ table [x ={iter},y ={bound}] {fig/dat/krylov_a_priori_bounds_invsqrt1.dat};

\nextgroupplot[cycle list name=list_convergence, grid=major,
xlabel={\scriptsize Krylov dimension $m$},
xmin = 0, xmax = 30, ymin = 1e-16, ymax = 1e2, ymode = log]

\addplot+ table [x ={iter},y ={error}] {fig/dat/krylov_a_priori_bounds_invsqrt2.dat};
\addplot+ table [x ={iter},y ={bound}] {fig/dat/krylov_a_priori_bounds_invsqrt2.dat};

\end{groupplot}

\node[anchor=south, inner sep=0pt, yshift=2mm]
    at ($(group c1r1.north west)!0.5!(group c2r1.north east)$)
    {\pgfplotslegendfromname{legend-figure-3}};

\end{tikzpicture}
    \vskip -6pt
    \caption{Forward error norm and a priori bounds from \cref{thm:convergence_exp_holu,thm:convergence_stieltjes} for Lanczos approximations to $\exp(-tA) \vb$, $t=0.3$ (top), and $A^\ihalf \vb$ (bottom). The diagonal matrix $A \in \spR^{1000\times1000}$ has spectral interval $[10^\inv,10]$, with either equispaced eigenvalues (left) or eigenvalues clustered around $0.1$ and a few outliers (right). The vector $\vb$ is the normalized vector of ones.}
    \label{fig:convergence_lanczos}
\end{figure}

In \cref{fig:convergence_lanczos}, we illustrate the bounds from \cref{thm:convergence_exp_holu,thm:convergence_stieltjes} in a series of small numerical experiments. We choose $A \in \spR^{1000 \times 1000}$ to be a diagonal matrix with spectral interval $[10^\inv, 10]$. The first matrix has equispaced eigenvalues, while the second is a Strako\v{s} matrix \cite{stra91} (with parameter $\rho = 0.65$), meaning it has a cluster of eigenvalues close to $0.1$ and only a few larger, outlying eigenvalues in the remaining part of the spectrum. The vector $\vb$ is the vector of all ones, normalized to have unit Euclidean norm. We present results for both the exponential, $\exp(-tA) \vb$ with $t = 0.3$, and the inverse square root (to which \cref{thm:convergence_stieltjes} applies).

The upper bounds in \cref{thm:convergence_exp_holu,thm:convergence_stieltjes} remain the same for both matrices, since the spectral intervals are equal. The convergence, however, changes depending on the precise spectral distribution. While the upper bounds are more descriptive in the case of equispaced eigenvalues, convergence accelerates for the Strako\v{s} matrix. The upper bound in \cref{thm:convergence_exp_holu} still captures the superexponential convergence for the exponential, even if it is less tight. In contrast, the bound in \cref{thm:convergence_stieltjes} is no longer descriptive for $A^\ihalf \vb$. Such effects are explained in~\cite{begu12}, although the resulting bounds are typically difficult to evaluate in practice.

\subsubsection{Monotone convergence and near-optimality of the Lanczos approximation} \label{sec:further_convergence}

For a large class of functions and HPD $A$, the Lanczos approximation~\eqref{eq:arnoldi_approximation} converges \emph{strictly monotonically}:
\begin{equation} \label{eq:monotone_convergence_lanczos}
    \norm{\fAb-\vf_{m+1}} < \norm{\fAb-\vf_m}\quad\text{and}\quad\norm{\vf_{m+1}} > \norm{\vf_m}.
\end{equation}
This has been established for the exponential in~\cite{drus08} and for Cauchy--Stieltjes functions in~\cite{from09}, with an extension to Laplace--Stieltjes functions noted in~\cite[Rem.~1]{drus08}.

Another question is how close $\vf_m$ is to the \emph{best} approximation to $\fAb$ in $\spK_m(A,\vb)$. For HPD $A$ and $f(z) = 1/z$, Lanczos coincides with CG and is optimal in the $A$-norm:
\begin{equation} \label{eq:optimality_cg}
    \norm{A^\inv \vb-\vf_m}_A = \min_{\vx \in \spK_m(A,\vb)} \norm{A^\inv \vb-\vx}_A.
\end{equation}
This does not generally hold for other functions. By norm equivalence, however,~\eqref{eq:optimality_cg} implies $\norm{A^\inv \vb-\vf_m} \leq \sqrt\kappa\min_{\vx \in \spK_m(A,\vb)} \norm{A^\inv \vb-\vx}$. Such bounds are called \emph{near instance optimality} guarantees in~\cite{acgm24}, in contrast to the \emph{near field of values optimality} of~\cref{thm:quasioptimality}.

For HPD $A$ and $f$ either a Stieltjes function or of the form $f(z) = zg(z)$ with $g$ Stieltjes, the recent result~\cite[Thm.~1]{chpe26} states that, for every $\alpha \in \spR$ and $E = \max\{\alpha,1-\alpha\}$,
\begin{equation} \label{eq:opt:quasiopt}
    \norm{\fAb-\vf_m}_{A^\alpha} \leq \frac{1}{2}\left(\kappa^{E/2}+\kappa^{-E/2}\right)\min_{\vx \in \spK_m(A,\vb)} \norm{\fAb-\vx}_{A^\alpha}.
\end{equation}
The constant is optimal~\cite[Thm.~2]{chpe26}. In particular, $\alpha = 0$ gives a Euclidean-norm bound with $E = 1$, improving the factor $1+\kappa^2$ in~\cite[Thm.~3.1]{schw25}. Earlier, related guarantees for the exponential~\cite{dgk98} and rational functions~\cite{acgm24} compare the $m$th Lanczos approximation with the best approximation from an earlier space $\spK_k(A,\vb)$, $k < m$, and thus do not establish near instance optimality in the strict sense.

An important consequence of~\eqref{eq:opt:quasiopt} is that convergence can be studied through polynomial approximation on the \emph{discrete spectrum} of $A$, rather than the full spectral interval. Indeed,
\begin{equation} \label{eq:near_spectrum_optimality}
    \norm{\fAb-\vf_m} \leq \frac{1}{2}\left(\sqrt\kappa+\frac{1}{\sqrt\kappa}\right) \norm{\vb}\min_{p \in \Pi_{m-1}}\max_{\lambda \in \spec(A)} \abs{f(\lambda)-p(\lambda)}.
\end{equation}
This is consistent with numerical evidence that the precise eigenvalue distribution, rather than only the spectral interval, governs Lanczos convergence. Near-optimality of the full orthogonalization method for non-Hermitian linear systems is investigated in~\cite{chme24}, where similar results for Arnoldi approximations to $\fAb$ are conjectured.

\subsubsection{Computational cost and memory requirements} \label{sec:krylov_cost_memory}

Despite its favorable theoretical properties, the Arnoldi approximation can have prohibitive cost and memory requirements for large problems. For sparse $A$ with $\nnz(A)$ nonzeros, $m$ Arnoldi steps require $\Ocal(\nnz(A)m)$ operations for matrix--vector products and $\Ocal(m^2n)$ for modified Gram--Schmidt orthogonalization. For Hermitian $A$, short recurrences reduce the latter to $\Ocal(mn)$. Since $\nnz(A) = \Ocal(n)$ in many applications, e.g., when $A$ represents a discretized differential operator or when $A$ is the adjacency matrix of a graph with bounded maximum degree, orthogonalization can dominate the cost, particularly in parallel environments where inner products require global communication.

Evaluating $f(H_m)$ typically costs $\Ocal(m^3)$ operations, which can be significant if many Krylov steps or intermediate approximants are needed, for example for stopping criteria (see~\cref{sec:stopping_criteria}). Moreover, forming~\eqref{eq:arnoldi_approximation} requires storing the entire basis $V_m$, even when $A$ is Hermitian\footnote{Contrast with linear systems, where the Lanczos three-term recurrence yields short-recurrence CG iterates~\cite{hest52}, so that the full basis need not be stored.}. For example, with $n = 10^7$ in double precision, each basis vector occupies 80~MiB, so that on a system with 32~GiB RAM, at most 400 such vectors can be kept in memory.

These difficulties can be addressed either by using approximation spaces with better approximation properties, such as rational Krylov subspaces, or by reducing orthogonalization cost and memory through truncated orthogonalization, restarts, or randomization. We discuss the latter techniques and other enhancements of polynomial KSMs in \cref{sec:restarting,sec:enhancements} below;~\cref{sec:fA_rational_krylov} covers rational KSMs. Separately, the communication cost of orthogonalization can be reduced through low-synchronization variants of Gram--Schmidt (cf.~\cref{sec:hpc}).

\subsubsection{Behavior of the Lanczos method in finite precision arithmetic} \label{sec:lanczos_finite_precision}

As noted, e.g., in~\cite{cgmm22}, the Lanczos approximation $\vf_m$ may behave drastically differently in FPA. The approximation can display a \emph{convergence delay}, i.e., more iterations are needed to reach a given accuracy than in exact arithmetic, and a \emph{reduced maximal attainable accuracy}. Consequently, upper bounds derived in exact arithmetic cannot in general be trusted without first being analyzed in FPA. The behavior of the Lanczos method in FPA is understood through the \emph{loss of orthogonality}, i.e., the columns of the computed Krylov basis $V_m$ may no longer be orthogonal. Paige's works~\cite{paig71,paig76,paig80} give the first analysis of   phenomenon, describing the accumulation of rounding errors and proving that the Lanczos method is reliable in FPA for approximating eigenvalues; see also the more recent works~\cite{cpt21,paig19}.

The effects of rounding errors on $\vf_m$ have been analyzed for some matrix functions in~\cite{dgk98} (see also~\cite{drkn95}). More recently, in~\cite{mms18}, the error of $\vf_m$ is bounded in FPA, up to a factor of order $m$ and a small additive term, by the error of the best degree-$(m-1)$ polynomial approximation of $f$ in the uniform norm on a perturbed interval containing the spectrum of $A$. A more refined analysis, valid for functions analytic in a neighborhood of the eigenvalues of $A$ and of the tridiagonal matrix $H_m$ computed by the Lanczos method in FPA, is given in~\cite[sect.~5]{cgmm22}. Let $w \in \spR$ be a shift with $w \notin \left(\spec(A) \cup \spec(H_m)\right)$, and let $\Gamma$ be a union of simple closed curves enclosing these spectra and contained in that neighborhood. Then\footnote{Note that~\cite[p.~802]{cgmm22} contains a misprint in the bound.}
\begin{equation} \label{eq:fpa:bound}
    \begin{split}
        \norm{\fAb - \vf_m}
        \leq & \left( \frac{1}{2\pi} \int_{\Gamma} \abs{f(z)}\, \Big( \prod_{i=1}^{m} \norm{h_{w,z}}_{S_i} \Big)\, \norm{h_{w,z}}_{S_0}\, |\mathrm{d}z| \right) \norm{\err_m(w)} \\
        & + \frac{1}{2\pi} \norm{ \int_{\Gamma} f(z)\, (A - z I)^\inv \vg_m(w,z)\, \mathrm{d}z },
    \end{split}
\end{equation}
where $h_{w,z}(x) = (x-w)/(x-z)$, $\norm{h}_S = \sup_{x \in S} \abs{h(x)}$, and $S_0,S_1,\dots,S_m \subset \spR$ are sets such that the spectrum of $A$ is in $S_0$ and each Ritz value $\theta_i$  of the computed $H_m$ is in $S_i$, for $i = 1,\dots,m$. Here $\err_m(z)$ is the error of the Lanczos method in FPA for $(A-zI)^\inv \vb$, and $\vg_m(w,z)$ depends on the perturbations introduced at each Lanczos step for the shifted matrix $A-zI$. This bound holds for any norm induced by a HPD matrix commuting with $A$ (e.g., the Euclidean norm or the $A$-norm).

The second term in~\eqref{eq:fpa:bound} can be interpreted as an upper bound on the maximal attainable accuracy, while the first term may inherit the convergence delay of the Lanczos method in FPA for the single shifted linear system, relating the FPA behavior for $f$ to that for linear systems, which is reasonably well understood; see~\cite[Fig.~6]{cgmm22}. The bound~\eqref{eq:fpa:bound} is extended to the block Lanczos method in~\cite{xuch24}, under the assumption that Paige's results carry over to the block case. The article~\cite{pps22} gives a preliminary stability analysis of the rational Lanczos method for matrix functions. The same reduction to a single shifted linear system---through the reference shift $w$ and the factor $h_{w,z}$---underlies the exact-arithmetic a posteriori error estimate~\eqref{eq:error_bound_chen} of \cref{sec:errest_integration_quadrature}.

Given the role of linear systems in this analysis, in the following we briefly present the related main results and updates on the stability of the Lanczos method in the context of linear systems. The key tool is the backward error analysis described in~\cite[Thm.~$1'$]{gree89}, which we rephrase as follows: the tridiagonal matrix $H_m$ produced by an FPA Lanczos recurrence coincides with the one produced by an \emph{exact arithmetic} Lanczos recurrence applied to a generally larger matrix $\widetilde{A}$, whose eigenvalues are clustered in small neighborhoods of the eigenvalues of $A$. Note that $H_m$ is the tridiagonal matrix formed by collecting the computed coefficients of the Lanczos three-term recurrence, and not the projected matrix $V_m^H\!A V_m$, which in FPA is typically no longer tridiagonal because the computed basis $V_m$ loses orthogonality. As a consequence, the stability of the Lanczos method depends strongly on the eigenvalue distribution of $A$, as exemplified in~\cite{stra91}\footnote{Strakoš matrices were tested on CG, but the observed behavior is clearly connected to that of the Lanczos method; see, e.g.,~\cite{chen26} for more recent tests on the Lanczos method.}; see also~\cite{chtr24}, where the Lanczos method is shown to be forward stable under assumptions typically satisfied by many large random matrix models. We refer also to~\cite{chen26}, where Chen presented a description of the analyses by Paige and Greenbaum that simplifies their proofs while preserving their core ideas; see also the handbook account in~\cite[Chap.~4]{chen24}.

Building on these results, Greenbaum~\cite{gree89,gree97} showed that, despite the loss of orthogonality in $V_m$, convergence still occurs for linear systems, i.e., $f(x) = 1/x$; see also the results for CG~\cite{cls24,grst92,mest06,list13}. Moreover, the upper bounds derived in exact arithmetic are not lost but must be applied to the perturbed problem with matrix $\widetilde{A}$. This backward analysis can then explain the convergence delay for linear systems and, through~\eqref{eq:fpa:bound}, for matrix functions, whose error is bounded by the FPA error of a single shifted linear system.

Besides this link to linear systems, the FPA behavior of $\vf_m$ is also connected to that of Gauss quadrature~\cite{gome09} (see \cref{sec:errest_integration_quadrature,sec:bilinear_form}): both are determined by the same tridiagonal matrix $H_m$, so the sensitivity of $\vf_m$ to perturbations in FPA is closely related to the sensitivity of Gauss quadrature~\cite{ost07}.

\subsection{Stopping criteria and a posteriori error estimation} \label{sec:stopping_criteria}

A practical iterative method requires a stopping criterion to terminate the iteration once the desired accuracy is reached, typically based on an estimate of the error or a suitable residual. For KSMs applied to linear systems $A\vx = \vb$, the residual $\vr_m = \vb-A\vx_m$ is a natural choice, since its norm is often available cheaply without explicitly forming $\vr_m$; see, e.g.,~\cite[Chap.~6 and~7]{saad00}. For general matrix functions, however, there is no analogous residual notion, except in special settings where the approximation arises from an underlying differential equation (cf.~\cref{sec:exponential_integrators}). Many of the stopping criteria used in practice are therefore heuristic, while estimates with theoretical guarantees are often restricted to particular functions or function classes. Moreover, the a priori bounds from~\cref{sec:convergence_polynomial} are typically ill-suited as stopping criteria: their constants can be large or difficult to determine, and the bounds do not account for the dependence of Krylov convergence on $\vb$, in particular on its contributions in different eigendirections. In the following, we discuss a posteriori error estimates, their computational costs, and their reliability (a posteriori estimation already arose for Leja interpolation in~\cref{sec:leja_interp}).

\subsubsection{The difference of iterates as error estimator} \label{sec:difference_of_iterates}

The simplest such estimate compares Krylov approximations from different iterations. If $\vf_{m+d}$ is substantially more accurate than $\vf_m$ for a moderate $d\geq1$, then
\begin{equation}
    \norm{\fAb-\vf_m} \leq \norm{\fAb-\vf_{m+d}}+\norm{\vf_{m+d}-\vf_m} \approx \norm{\vf_{m+d}-\vf_m}.\label{eq:diff_of_iterates}
\end{equation}
This estimate can be evaluated without forming either approximation, because writing $\vf_j = V_j\vy_j$ and using orthonormality gives
\begin{equation*}
    \norm{\vf_{m+d}-\vf_m} = \norm{\vy_{m+d}-\begin{bmatrix} \vy_m\\\vnull_d\end{bmatrix}}.
\end{equation*}
Note that in FPA the computed basis $V_j$ is no longer orthonormal, so this identity holds only approximately. Computing the coefficient vectors still requires evaluating $f$ at $H_m$ and $H_{m+d}$, typically costing $\Ocal(m^3)$ operations per check, or $\Ocal(m^4)$ overall if checked at every iteration. The delay parameter $d$ should not be too large, to avoid unnecessary iterations, but choosing it too small can lead to premature termination. In particular, a single stagnating iteration may make the estimator almost zero for $d = 1$ even if the actual error norm remains large; $d = 2$ or $3$ often provides a reasonable compromise. The criterion is purely heuristic, however, and should be used with caution whenever a prescribed accuracy must be guaranteed; the general caveats on difference-based stopping estimates in~\cref{sec:leja_interp} apply here as well.

For Hermitian $A$, a related estimator from~\cite{esre21} avoids the delay by replacing~\eqref{eq:diff_of_iterates} with
\begin{equation*}
    \norm{f(\Htil_{m+d}) \ve_1\norm{\vb}-\begin{bmatrix}f(H_m)&0\\0&0\end{bmatrix} \ve_1\norm{\vb}},
\end{equation*}
where
\begin{equation}\label{eq:augmented_diff_of_iterates}
    \Htil_{m+d} = \begin{bmatrix}H_m&h_{m,m+1} \ve_m\ve_d^H\\h_{m+1,m} \ve_d\ve_m^H&\overline H_d\end{bmatrix}
\end{equation}
with
\begin{equation*}
    \overline H_d = \begin{bmatrix}h_{m-1,m-1}&h_{m-2,m-1}&&\\h_{m-1,m-2}&h_{m-2,m-2}&\ddots&\\&\ddots&\ddots&h_{m-d,m-d+1}\\&&h_{m-d+1,m-d}&h_{m-d,m-d}\end{bmatrix}.
\end{equation*}
Note that all entries of~\eqref{eq:augmented_diff_of_iterates} are available after iteration $m$. This construction is related to generalized averaged Gauss (or Spalevi\'c) quadrature~\cite{spal07}; cf.~\cref{sec:errest_integration_quadrature} for connections between the Lanczos method and Gauss quadrature.

\subsubsection{Error estimation for exponential integrators} \label{sec:errest_expint}

For the matrix exponential and related $\varphi$-functions, several error estimates exploit either truncated series expansions or the residual of the underlying differential equation. In~\cite{saad92}, the Krylov error for the exponential is expanded in terms of $\varphi$-functions~\eqref{eq:phi_functions}. Retaining only the first term gives the estimate
\begin{equation} \label{eq:error_estimate_exponential_saad}
    \norm{\exp(-\tau A) \vb-\vf_m} \approx \norm{\vb}h_{m+1,m}\tau\,\abs{\ve_m^T\!\varphi_1(-\tau H_m) \ve_1},
\end{equation}
which is inexpensive to evaluate using the augmentation trick~\eqref{eq:exponential_phi_trick}. Analogous estimates for higher-order $\varphi$-functions are given in~\cite{sidj98}, while related expansions for general analytic functions are developed in~\cite{jilv14}. Although~\eqref{eq:error_estimate_exponential_saad} is often accurate, its quality may deteriorate for large time steps when the terms in the error expansion do not decrease sufficiently rapidly. A more robust estimator based on the first two terms, together with an error correction, is proposed in~\cite{sidj98}.

An alternative approach uses the ODE residual. For $\vu'(t) = -A\vu(t)$, $\vu(0) = \vb$, define the residual $\vr_m(t) = -\vu_m'(t)-A\vu_m(t)$ and the error $\vepsilon_m(t) = \vu(t)-\vu_m(t)$, which satisfy
\begin{equation*}
    \vepsilon_m'(t) = -A\vepsilon_m(t)+\vr_m(t),\qquad\vepsilon_m(0) = \vnull;
\end{equation*}
see~\cite{bgh13}. Variation of constants then gives
\begin{equation*}
    \vepsilon_m(t) = \int_0^t\exp(-(t-\tau)A) \vr_m(\tau)\d\tau.
\end{equation*}
If $\norm{\exp(-tA)} \leq C_Ae^{-t\omega}$ for $t\geq0$, with $C_A > 0$ and $\omega\geq0$, this yields the bound
\begin{equation} \label{eq:error_bound_max_res}
    \norm{\vepsilon_m(t)} \leq C_A t\varphi_1(-t\omega)\max_{0 \leq \tau \leq t} \norm{\vr_m(\tau)};
\end{equation}
see~\cite[Lem.~4.1]{bgh13}. A crucial observation is that the residual can be computed inexpensively from the Arnoldi relation,
\begin{equation}\label{eq:res_arnoldi}
    \vr_m(t) = \beta_m(t) \vv_{m+1},\qquad \beta_m(t) = -\norm{\vb}h_{m+1,m} \ve_m^H\!\exp(-tH_m) \ve_1;
\end{equation}
see~\cite{bgh13,bokn20,cemo97,dgk98}, so that the maximum on the right-hand side of~\eqref{eq:error_bound_max_res} is obtainable with negligible overhead.

Extensions of residual-based approaches to higher-order and inhomogeneous differential equations are discussed in~\cite{krsc26}. While the bound~\eqref{eq:error_bound_max_res} yields a rigorous guarantee when suitable constants $C_A,\omega$ are known, it can be pessimistic. Moreover, controlling the residual over $[0,t]$ generally requires several evaluations of $\exp(-\tau H_m)$, which can be costly.

If $\Wcal(A)$ lies in the closed right half-plane so that $\norm{\exp(-tA)} \leq 1$, a possible alternative is
\begin{equation*}
    \norm{\vepsilon_m(t)} \leq \int_0^t\norm{\vr_m(\tau)}\d\tau,
\end{equation*}
which can be approximated by numerical quadrature~\cite{jawe21}. A particularly inexpensive bound for this setting is derived in~\cite{jak19}:
\begin{equation} \label{eq:error_bound_phi_jawecki}
    \norm{\varphi_p(-tA) \vb-\vf_m(t)} \leq h_{m+1,m}\gamma_m\norm{\vb}\frac{t^m}{(m+p)!},\qquad\gamma_m = \prod_{i=1}^{m-1}h_{i+1,i}
\end{equation}
for $p \geq 0$. This bound is asymptotically correct as $t \to 0$ and requires only $\Ocal(1)$ operations per iteration when its factors are updated recursively.  One should keep in mind that these residual-based estimates are cheap precisely because they avoid the Krylov basis $V_m$. Consequently, as noted elsewhere, they may silently fail to capture the resulting error when $V_m$ loses orthogonality.

\subsubsection{Error estimates from error-function representations} \label{sec:errest_integration_quadrature}

Next, we present approaches that are based on expressing the Lanczos error as the action of a matrix function on a vector, which is typically given via an integral representation.

The first approach relies on the connection to shifted linear system errors. For an analytic $f$, the Cauchy integral representation~\eqref{eq:matrix_function_cauchy} yields
\begin{equation*}
    \fAb-\vf_m = \frac{1}{2\pi i}\int_\Gamma f(z)\err_m(z)\d z,
\end{equation*}
where
\begin{equation}\label{eq:shifted_system_error}
    \err_m(z) = (zI-A)^\inv \vb-V_m(zI-H_m)^\inv \ve_1\norm{\vb}.
\end{equation}
The errors~\eqref{eq:shifted_system_error} can be expressed through the error at a single reference shift $w$,
\begin{equation*}
    \fAb - \vf_m = \left(\frac{1}{2\pi i} \int_\Gamma f(z) \det(h_{w,z}(H_m)) h_{w,z}(A) \d z \right) \err_m(w),
\end{equation*}
with $h_{w,z}$ as in \cref{sec:lanczos_finite_precision}~\cite[Cor.~2.4 and~2.5]{cgmm22}. Consequently,
\begin{equation} \label{eq:error_bound_chen}
    \norm{\fAb - \vf_m} \leq \left(\frac{1}{2\pi} \int_\Gamma \abs{f(z)} \abs{\det(h_{w,z}(H_m))} \norm{h_{w,z}(A)} |\d z| \right) \norm{\err_m(w)}.
\end{equation}
The bound thus separates the integral factor from the shifted linear system error. For Hermitian $A$, the former can be estimated from bounds on its spectral interval, the Ritz values of $H_m$, and a suitable quadrature rule on $\Gamma$. The latter can be controlled by established a priori or a posteriori estimates for linear systems. Different choices of contour, shift, quadrature rule, and linear system estimator give different bounds; see~\cite{cgmm22} for details and examples. Extensions to block Lanczos and non-Hermitian matrices are given in~\cite{ahpx25,xuch24}. In finite precision, the closely related bound~\eqref{eq:fpa:bound} of \cref{sec:lanczos_finite_precision} arises from the same construction, with the exact shifted-system errors replaced by their finite-precision counterparts.

A second approach exploits the relation between Lanczos and Gauss quadrature~\cite{fklr13,frsc15}; see also \cref{sec:bilinear_form}. It requires $\fAb - \vf_m = e_m(A) \vv_{m+1}$, with $e_m$ real-valued on the spectrum of the Hermitian matrix $A$. Such a representation arises, e.g., from the following theorem~\cite{fgs14,schw16b}.
\begin{theorem} \label{thm:error_function_stieltjes}
    Let $A \in \spC^{n \times n}$, let $\vb \in \spC^n$ and let $f$ be a Cauchy--Stieltjes function~\eqref{eq:stieltjes_function}. Assume that $A$ and $H_m$ have no eigenvalues on $\spR_0^-$ and denote the eigenvalues of $H_m$ by $\theta_1,\dots,\theta_m$. Then
\begin{equation} \label{eq:integral_representation_error_stieltjes}
        \fAb - \vf_m = e_m(A) \vv_{m+1}
\end{equation}
    with
\begin{equation} \label{eq:integral_representation_error_em_stieltjes}
        e_m(z) =  (-1)^{m+1} \norm{\vb} \gamma_m \int_0^\infty \frac{1}{w_m(t)}\frac{1}{z+t} \d\mu(t),
\end{equation}
    where $w_m(t) = \prod_{i=1}^{m} (t+\theta_i)$ and $\gamma_m = \prod_{i=1}^{m} h_{i+1,i}$.
\end{theorem}

Given the representation~\eqref{eq:integral_representation_error_stieltjes}, we have
\begin{equation*}
    \norm{\fAb-\vf_m}^2 = \vv_{m+1}^H\!(e_m(A))^2\vv_{m+1},
\end{equation*}
which can be written as the Riemann--Stieltjes integral
\begin{equation*}
    \vv_{m+1}^H\!(e_m(A))^2\vv_{m+1} = \int_{\lmin}^{\lmax}e_m(z)^2\d\alpha(z)
\end{equation*}
with the spectral measure
\begin{equation} \label{eq:spectral_measure}
    \alpha(z) = \sum_{\lambda_j \leq z} \abs{\vu_j}^2,
\end{equation}
where $\vu = Q^H\!\vv_{m+1}$ with $Q$ from the eigendecomposition $A = Q\diag(\lambda_1,\dots,\lambda_n)Q^H$, with $\lmin = \lambda_1 \leq \cdots \leq \lambda_n = \lmax$.

By the connection between Lanczos and Gauss quadrature (cf.~\cref{sec:bilinear_form}), $k$ Lanczos steps started from $\vv_{m+1}$ yield a Jacobi matrix $J_k$ for which $\ve_1^H\!g(J_k) \ve_1$ is the $k$-point Gauss approximation to $\int g(z)\d\alpha(z)$, with a rank-one modification $\Jtil_k$ giving Gauss--Radau quadrature (cf.~\cref{sec:hessenberg_low_rank}). When $f$ is Stieltjes and $A$ is HPD, the error function is completely monotonic on the spectrum of $A$, and the remainders have known signs. In particular,
\begin{equation} \label{eq:gauss_bounds_error}
    \ve_1^H\!(e_m(J_k))^2\ve_1 \leq \norm{\fAb-\vf_m}^2 \leq \ve_1^H\!(e_m(\Jtil_k))^2\ve_1;
\end{equation}
see~\cite[Thm.~4]{frsc15}. In principle, evaluating these quadrature rules requires $k$ additional matrix--vector products with $A$ which do not advance the original Lanczos iteration. The \emph{restart recovery} technique~\cite{fklr13,frsc15,schw16b} instead extracts the required data from $H_{m+k}$ after $m+k$ Lanczos steps, at a cost of $\Ocal(k^2)$ operations. The resulting bounds are retrospective: after iteration $m+k$, they provide error bounds for iteration $m$. Larger values of $k$ generally improve the accuracy of the quadrature estimate, but also increase this delay. For non-Hermitian matrices, Arnoldi quadrature yields analogous estimates but generally no guaranteed bounds, with recovery cost $\Ocal((m+k)^2)$~\cite[sect.~5]{frsc15}. An extension to Laplace transforms is discussed in~\cite[sect.~4.4.4]{tsol23}.

Two further approaches are worth mentioning. In~\cite[sect.~4]{tale07}, the error is expressed as $\fAb-\vf_m = Cg(A) \vv_{m+1}$, where $C$ is known and $g(z) = f[\theta_1,\dots,\theta_m,z]$ is a divided difference. This gives $\norm{\fAb-\vf_m} \leq \abs{C}\max_{z \in \spec(A)} \abs{g(z)}$, with the spectral maximum estimated using Ritz values from previous iterations. For rational functions, bounds based on shifted linear systems are developed in~\cite{frsi08a} and made rigorous using interval arithmetic and branch-and-bound techniques in~\cite{frsi09}.

\subsubsection{Experimental comparison of error estimators} \label{sec:comparison_err_est}
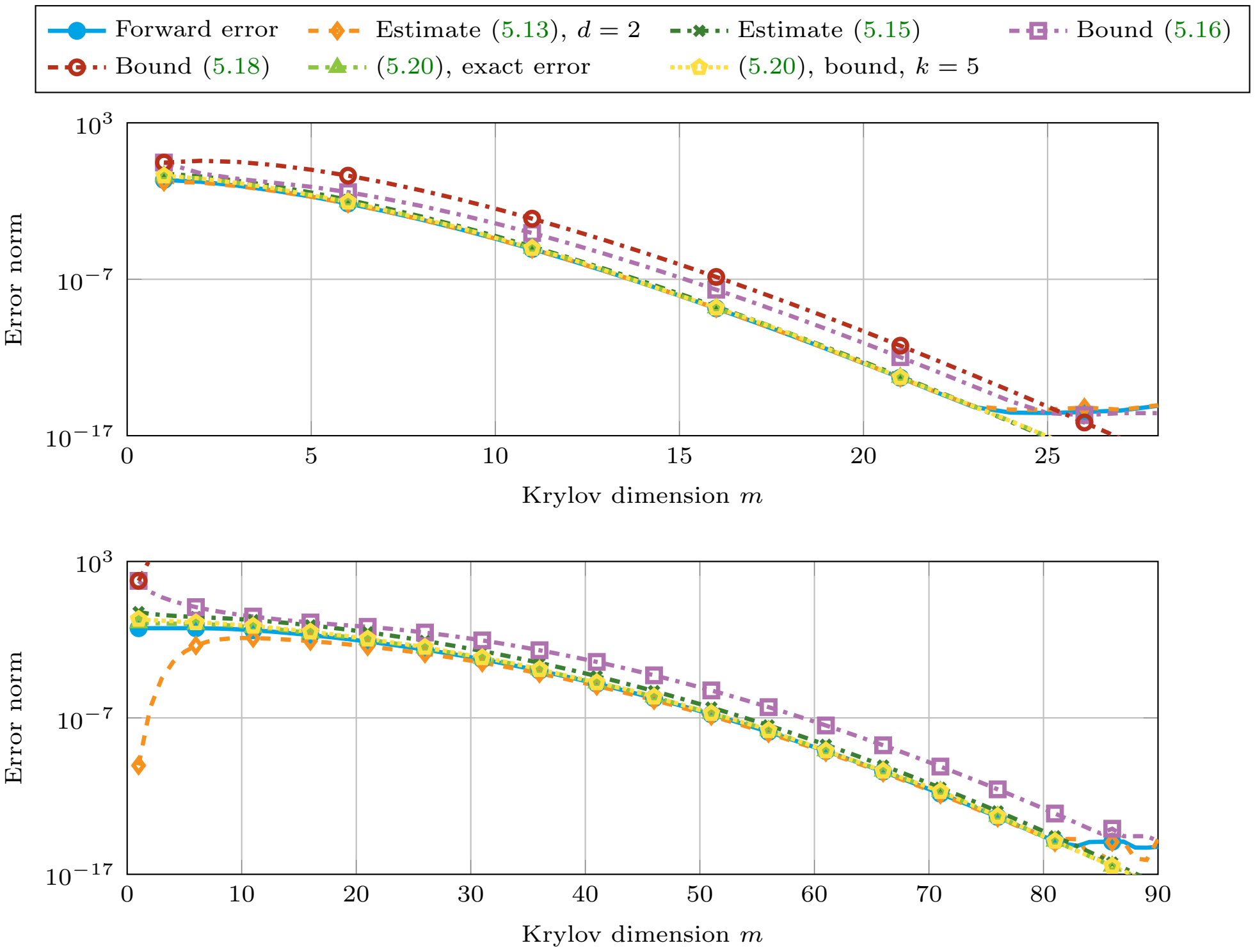
\begin{figure}[t]
    \centering
    \pgfplotsset{height=0.37\linewidth,width=0.94\linewidth,compat=1.10,every axis/.append style={legend style={/tikz/every even column/.append style={column sep=6pt}}}}
\pgfplotsset{every tick label/.append style={font=\scriptsize}}

\noindent%
\begin{tikzpicture}[scale=1]%
\begin{groupplot}[group style={group size=1 by 2, vertical sep=1.3cm}]

\nextgroupplot[legend columns=4, legend to name=legend-figure-4, cycle list name=list_bounds, grid=major, xlabel={\scriptsize Krylov dimension $m$}, ylabel={\scriptsize Error norm}, xmin = 0, xmax = 28, ymin = 1e-17, ymax = 1e3, ymode = log]

\addplot+[mark repeat=5] table [x ={iter},y ={error}] {fig/dat/krylov_error_estimators_exponential_t01.dat};\addlegendentry{\scriptsize Forward error}
\addplot+[mark repeat=5] table [x ={iter},y ={diff}] {fig/dat/krylov_error_estimators_exponential_t01.dat};\addlegendentry{\scriptsize Estimate~\eqref{eq:diff_of_iterates}, $d = 2$}
\addplot+[mark repeat=5] table [x ={iter},y ={saad}] {fig/dat/krylov_error_estimators_exponential_t01.dat};\addlegendentry{\scriptsize Estimate~\eqref{eq:error_estimate_exponential_saad}}
\addplot+[mark repeat=5] table [x ={iter},y ={res}] {fig/dat/krylov_error_estimators_exponential_t01.dat};\addlegendentry{\scriptsize Bound~\eqref{eq:error_bound_max_res}}
\addplot+[mark repeat=5] table [x ={iter},y ={jawecki}] {fig/dat/krylov_error_estimators_exponential_t01.dat};\addlegendentry{\scriptsize Bound~\eqref{eq:error_bound_phi_jawecki}}
\addplot+[mark repeat=5] table [x ={iter},y ={contour_ex}] {fig/dat/krylov_error_estimators_exponential_t01.dat};\addlegendentry{\scriptsize \eqref{eq:error_bound_chen}, exact error}
\addplot+[mark repeat=5] table [x ={iter},y ={contour_gm}] {fig/dat/krylov_error_estimators_exponential_t01.dat};\addlegendentry{\scriptsize \eqref{eq:error_bound_chen}, bound, $k = 5$}

\nextgroupplot[cycle list name=list_bounds, grid=major, xlabel={\scriptsize Krylov dimension $m$}, ylabel={\scriptsize Error norm}, xmin = 0, xmax = 90, ymin = 1e-17, ymax = 1e3, ymode = log]

\addplot+[mark repeat=5] table [x ={iter},y ={error}] {fig/dat/krylov_error_estimators_exponential_t2.dat};
\addplot+[mark repeat=5] table [x ={iter},y ={diff}] {fig/dat/krylov_error_estimators_exponential_t2.dat};
\addplot+[mark repeat=5] table [x ={iter},y ={saad}] {fig/dat/krylov_error_estimators_exponential_t2.dat};
\addplot+[mark repeat=5] table [x ={iter},y ={res}] {fig/dat/krylov_error_estimators_exponential_t2.dat};
\addplot+[mark repeat=5] table [x ={iter},y ={jawecki}] {fig/dat/krylov_error_estimators_exponential_t2.dat};
\addplot+[mark repeat=5] table [x ={iter},y ={contour_ex}] {fig/dat/krylov_error_estimators_exponential_t2.dat};
\addplot+[mark repeat=5] table [x ={iter},y ={contour_gm}] {fig/dat/krylov_error_estimators_exponential_t2.dat};

\end{groupplot}

\node[anchor=south, inner sep=0pt, yshift=3mm]
    at ($(group c1r1.north west)!0.5!(group c1r1.north east)$)
    {\pgfplotslegendfromname{legend-figure-4}};

\end{tikzpicture}
    \vskip -16pt
    \caption{Forward error norm and error estimates for Lanczos approximations to $\exp(-tA) \vb$ with $t=0.1$ (top) and $t=2$ (bottom). Here $A \in \spR^{1000\times1000}$ is diagonal with equispaced eigenvalues in $[10^{-2},10^2]$, and $\vb$ is the normalized vector of all ones.}
    \label{fig:err_est_exponential}
\end{figure}

We compare the error estimators for a diagonal $A \in \spR^{1000\times1000}$ with equispaced eigenvalues in $[10^{-2},10^2]$ and the normalized vector $\vb$ of all ones. \Cref{fig:err_est_exponential} shows results for $\exp(-tA) \vb$ with $t = 0.1$ and $t = 2$. For the contour bound~\eqref{eq:error_bound_chen}, a stadium-shaped contour is used, with its height and reference shift $w$ chosen by grid search. We report both the bound using the exact shifted system error and the computable version using the Gauss--Radau upper bound~\eqref{eq:gauss_bounds_error} with $k = 5$.

For $t = 0.1$, the difference of iterates \eqref{eq:diff_of_iterates} and the estimator~\eqref{eq:error_estimate_exponential_saad} closely track the actual error, as does the contour bound~\eqref{eq:error_bound_chen} when the exact shifted system error is used. Replacing the latter by the Gauss--Radau bound causes a substantial overestimate, which can be reduced by increasing $k$. The residual bound~\eqref{eq:error_bound_max_res} and the cheap bound~\eqref{eq:error_bound_phi_jawecki} remain within roughly one order of magnitude. For $t = 2$, the difference of iterates severely underestimates the error during the initial plateau, while~\eqref{eq:error_bound_phi_jawecki} becomes overly pessimistic because $\gamma_mt^m$ initially grows faster than $m!$.

\begin{figure}[t]
    \centering
    \pgfplotsset{height=0.37\linewidth,width=0.94\linewidth,compat=1.10,every axis/.append style={legend style={/tikz/every even column/.append style={column sep=6pt}}}}
\pgfplotsset{every tick label/.append style={font=\scriptsize}}

\noindent%
\begin{tikzpicture}[scale=1]%

\begin{semilogyaxis}[legend columns=3, legend style={at={(0.5,1)}, anchor=south, yshift=3mm}, cycle list name=list_bounds, grid=major, xlabel={\scriptsize Krylov dimension $m$}, ylabel={\scriptsize Error norm}, xmin = 0, xmax = 250, ymin = 1e-14, ymax = 2e2]

\addplot+[mark repeat=25] table [x ={iter},y ={error}] {fig/dat/krylov_error_estimators_invsqrt.dat};\addlegendentry{\scriptsize Forward error}
\addplot+[mark repeat=25] table [x ={iter},y ={diff}] {fig/dat/krylov_error_estimators_invsqrt.dat};\addlegendentry{\scriptsize Estimate~\eqref{eq:diff_of_iterates}, $d = 2$}
\addplot+[mark repeat=25] table [x ={iter},y ={contour_ex}] {fig/dat/krylov_error_estimators_invsqrt.dat};\addlegendentry{\scriptsize \eqref{eq:error_bound_chen}, exact error}
\addplot+[mark repeat=25] table [x ={iter},y ={contour_gm}] {fig/dat/krylov_error_estimators_invsqrt.dat};\addlegendentry{\scriptsize \eqref{eq:error_bound_chen}, bound, $k = 5$}
\addplot+[mark repeat=25] table [x ={iter},y ={gmlb}] {fig/dat/krylov_error_estimators_invsqrt.dat};\addlegendentry{\scriptsize Lower bound~\eqref{eq:gauss_bounds_error}, $k = 5$}
\addplot+[mark repeat=25] table [x ={iter},y ={gmub}] {fig/dat/krylov_error_estimators_invsqrt.dat};\addlegendentry{\scriptsize Upper bound~\eqref{eq:gauss_bounds_error}, $k = 5$}
\end{semilogyaxis}

\end{tikzpicture}
    \vskip -6pt
    \caption{Forward error norm and error estimates for Lanczos approximations to $A^\ihalf \vb$, with $A$ and $\vb$ as in \cref{fig:err_est_exponential}.}
    \label{fig:err_est_invsqrt}
    \vskip -13pt
\end{figure}
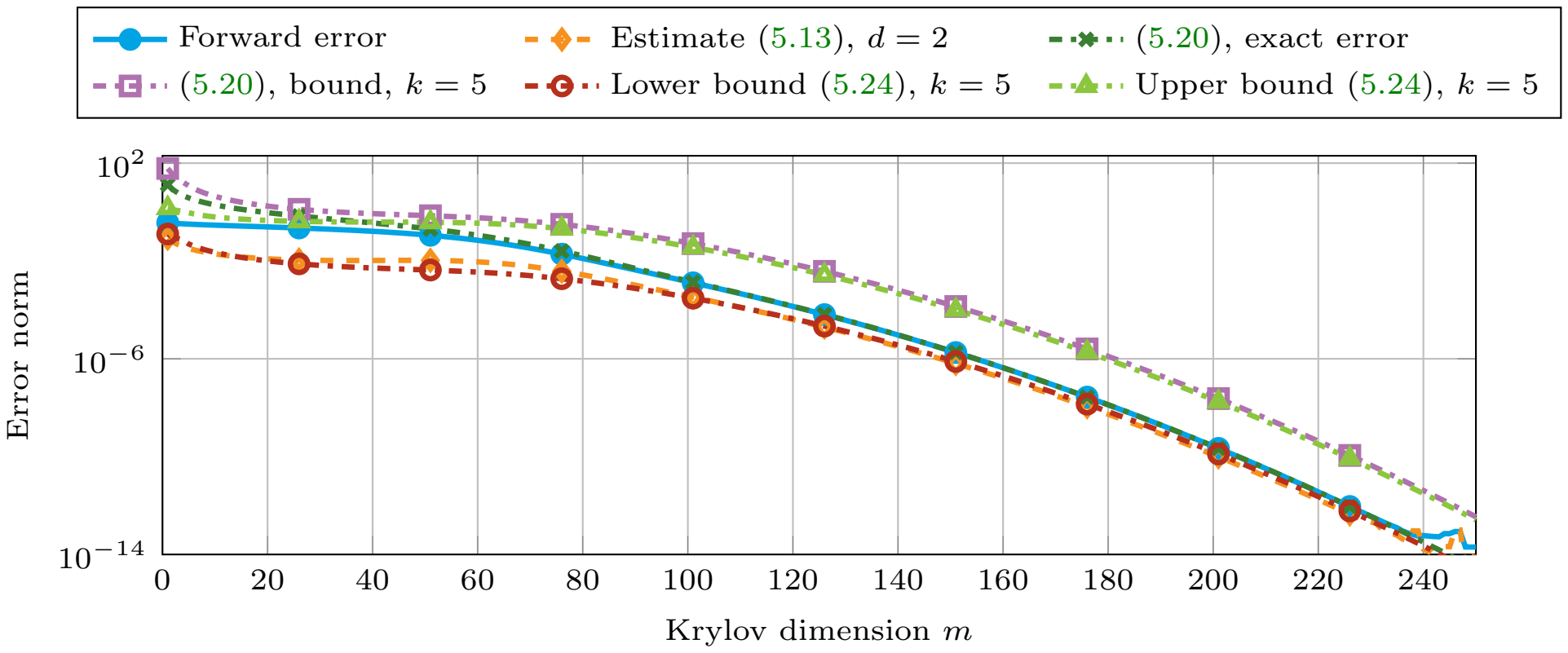

For $A^\ihalf \vb$, shown in~\cref{fig:err_est_invsqrt}, we additionally use the Gauss and Gauss--Radau bounds~\eqref{eq:gauss_bounds_error}. The estimates specific to the exponential are no longer considered. The contour bound is evaluated on a fixed ``Pac-Man contour'' with $w = 0$, as suggested in~\cite[Ex.~4.1]{cgmm22}. Unlike before for the exponential, no iteration-dependent optimization of the contour and shift is necessary. It is very tight when the exact shifted system error is used; with its Gauss--Radau upper bound, it behaves similarly to the direct quadrature upper bound. The difference of iterates and the quadrature lower bound initially underestimate the error substantially but become more accurate as the iteration proceeds.

\subsection{Limited memory techniques}
As outlined in \cref{sec:krylov_cost_memory}, storing the full basis $V_m$ required for forming the Arnoldi approximation~\eqref{eq:arnoldi_approximation} can be a major bottleneck for large-scale problems. We therefore summarize techniques for reducing these memory requirements, some of which also lower the orthogonalization cost in the non-Hermitian case.

\subsubsection{Two-pass Lanczos} \label{sec:two_pass}
For Hermitian $A$, the short recurrence of the Lanczos method allows the basis to be reconstructed in a second pass, avoiding its storage altogether~\cite{bori00,frsi08}. In the first pass, one computes the tridiagonal matrix $H_m$, retaining only the three most recent basis vectors. After forming $\vy_m := f(H_m) \ve_1\norm{\vb}$, a second Lanczos pass constructs the approximation
\begin{equation*}
    \vf_m = \sum_{i=1}^m[\vy_m]_i\vv_i
\end{equation*}
on the fly, again discarding basis vectors as soon as they are no longer needed. Thus, two-pass Lanczos avoids storing $V_m$ at the cost of approximately doubling the number of matrix--vector products. The second pass is otherwise cheaper, since the recurrence coefficients are already stored in $H_m$ and neither inner products nor stopping criterion estimates need to be recomputed (cf.~\cref{sec:stopping_criteria}).

\subsubsection{Restarted Krylov subspace methods} \label{sec:restarting}
The goal of restarted KSMs is to approximate $\fAb$ accurately without storing a Krylov basis of dimension larger than a prescribed $m = m_{\max}$. This is achieved by successively building subspaces of dimension at most $m$ in so-called \emph{cycles}. For matrix functions, we distinguish \emph{error-function restarting} and \emph{restarting via time stepping}.

\begin{figure}
    \centering
    \scalebox{.6}{\begin{tikzpicture}
\draw (1.75,0) node[minimum height=0.8cm, minimum width=2cm, draw,fill=NavyBlue!30, rounded corners] {$f(A)\vb$};
\draw[-> , thick] (1.75,-0.4) -- (1.75,-1.1) ;
\draw (1.75,-.75) node[fill=white] {$=$}; 

\draw (3.075,-1.5) node[draw, minimum width = 4cm, minimum height = 0.8cm, fill=gray!20, rounded corners] {$+$};
\draw[fill=BurntOrange!60, rounded corners] (2.7,-1.9) -- (-1.5,-1.9) -- (-1.5,-1.1) -- (2.7,-1.1); 
\draw (0.6,-1.5) node[minimum height=0.8cm, minimum width=3cm] {$V_m^{(1)}f(H_m^{(1)})\ve_1\norm{\vb}$};
\draw[fill=NavyBlue!30, rounded corners] (3.4,-1.9) -- (5.6,-1.9) -- (5.6,-1.1) -- (3.4,-1.1);
\draw (4.6,-1.5) node[minimum height=0.8cm, minimum width=2cm] {$e^{(1)}(A)\vv_{m+1}^{(1)}$};

\draw[-> , thick] (0,-1.9) -- (0,-2.5) -- (-2.175,-2.5);
\draw[-> , thick] (4.5,-1.9) -- (4.5,-2.8) ;
\draw (4.5,-2.35) node[fill=white] {$=$};

\draw (5.35,-3.2) node[draw, minimum width = 4cm, minimum height = 0.8cm, fill=gray!20, rounded corners] {$+$};
\draw[fill=BurntOrange!60, rounded corners] (5,-3.6) -- (0.75,-3.6) -- (0.75,-2.8) -- (5,-2.8);
\draw (2.9,-3.2) node[minimum height=0.8cm, minimum width=3cm] {$V_m^{(2)}e_m^{(1)}(H_m^{(2)})\ve_1$};
\draw[fill=NavyBlue!30, rounded corners] (5.7,-3.6) -- (7.85,-3.6) -- (7.85,-2.8) -- (5.7,-2.8);
\draw (6.85,-3.2) node[minimum height=0.8cm, minimum width=2cm] {$e_m^{(2)}(A)\vv_{m+1}^{(2)}$};

\draw[-> , thick] (2.25,-3.6) -- (2.25,-4.2) -- (-.5,-4.2);
\draw[-> , thick] (6.75,-3.6) -- (6.75,-4.5) ;
\draw (6.75,-4.05) node[fill=white] {$=$};

\draw (7.625,-4.9) node[draw, minimum width = 4cm, minimum height = 0.8cm, fill=gray!20, rounded corners] {$+$};
\draw[fill=BurntOrange!60, rounded corners] (7.325,-5.3) -- (3,-5.3) -- (3,-4.5) -- (7.325,-4.5);
\draw (5.2,-4.9) node[minimum height=0.8cm, minimum width=3cm] {$V_m^{(3)}e_m^{(2)}(H_m^{(3)})\ve_1$};
\draw[fill=NavyBlue!30, rounded corners] (7.925,-5.3) -- (10.1,-5.3) -- (10.1,-4.5) -- (7.925,-4.5);
\draw (9.1,-4.9) node[minimum height=0.8cm, minimum width=2cm] {$e_m^{(3)}(A)\vv_{m+1}^{(3)}$};
\draw[-] (4.5,-4.5) -- (8.5,-4.5);
\draw[-] (4.5,-5.3) -- (9.5,-5.3);
\draw[-> , thick] (4.5,-5.3) -- (4.5,-5.9) -- (1.725,-5.9);

\draw[-, thick ] (8.85,-5.3) -- (8.85,-5.8); 
\node at (8.85,-6.2) [rotate=90] {\textbf{\ldots}};

\draw (-4.25,-2.5) node[minimum height=0.8cm, minimum width=0.8cm, draw,fill=SpringGreen, thick] {$\vf_m^{(1)}=V_m^{(1)}f(H_m^{(1)})\ve_1\norm{\vb}$};
\draw[->, thick] (-4.25,-2.9) -- (-3.0,-3.75);
\draw (-3,-4.2) node[minimum height=0.8cm, minimum width=0.8cm, draw,fill=SpringGreen, thick] {$\vf_m^{(2)} = \vf_m^{(1)} + V_m^{(2)}e_m^{(1)}(H_m^{(2)})\ve_1$};
\draw[->, thick] (-2,-4.6) -- (-0.75,-5.45);
\draw (-0.75,-5.9) node[minimum height=0.8cm, minimum width=0.8cm, draw,fill=SpringGreen, thick] {$\vf_m^{(3)} = \vf_m^{(2)} + V_m^{(3)}e_m^{(2)}(H_m^{(3)})\ve_1$};
\draw[-, thick] (0.25,-6.3) -- (0.65,-6.55);
\node at (.95,-6.75) [rotate=150] {\textbf{\ldots}};
\end{tikzpicture}}
    \caption{Schematic illustration of error-function restarting. The approximations to $\fAb$ after each cycle evolve along the diagonal on the left (reproduced from~\cite[Fig.~2.1]{schw25a}).} \label{fig:restarting}
\end{figure}
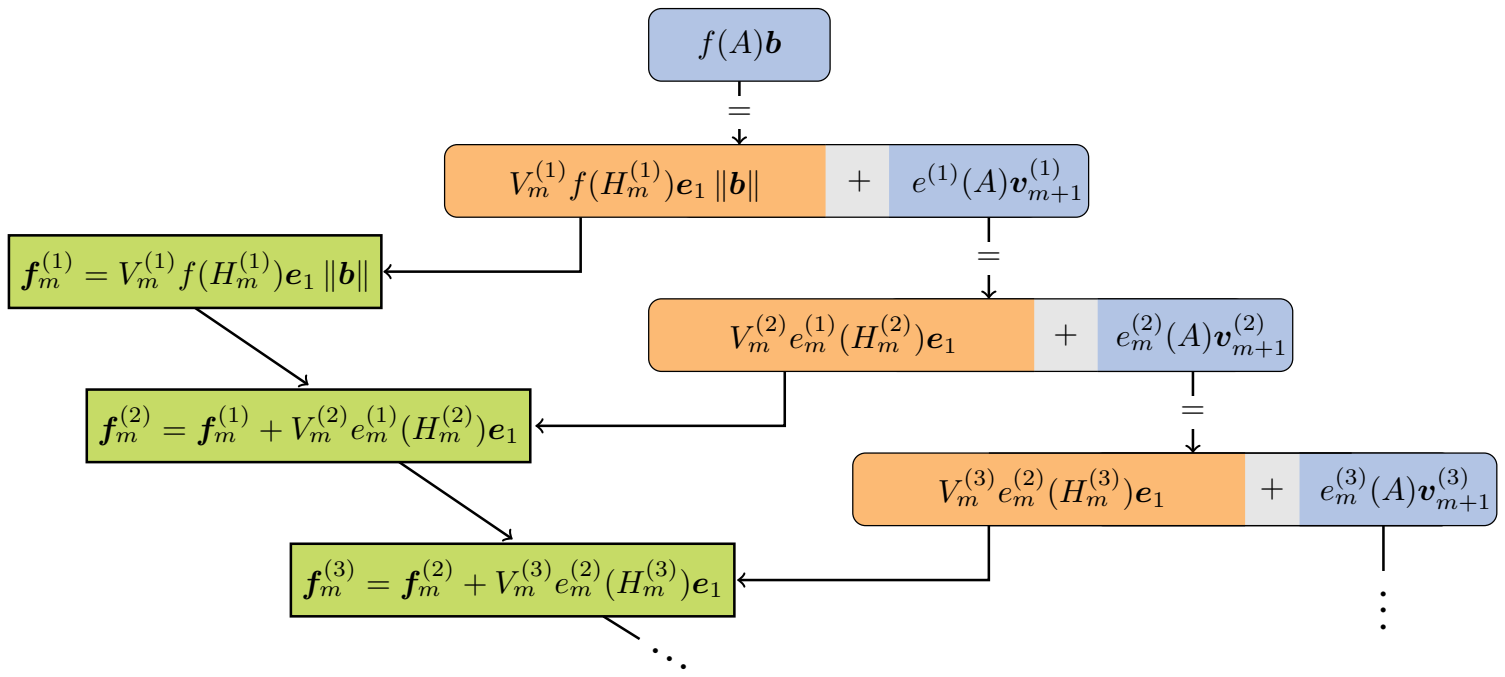

Error-function restarting is similar in spirit to restarting for linear systems, e.g., in GMRES~\cite{sasc86}. After obtaining the Arnoldi approximation $\vf_m =: \vf_m^{(1)}$, the basis is discarded and subsequent cycles approximate the remaining error as an additive correction. This requires representing the error after cycle $k$ as
\begin{equation*}
    \fAb-\vf_m^{(k)} = e_m^{(k)}(A) \vb^{(k)}.
\end{equation*}
The generic procedure is illustrated in \cref{fig:restarting}. Early restarting methods~\cite{eier06,its09,simp08,tale07} represent the error function $e_m^{(k)}$ by divided differences, which can be unstable in FPA. More stable approaches exploit integral representations of $f$, especially for Cauchy--Stieltjes functions; see \cref{thm:error_function_stieltjes}. Since the error function in~\eqref{eq:integral_representation_error_stieltjes} is again a scalar multiple of a Stieltjes function~\cite[Prop.~3.9]{schw16b}, the procedure can be applied recursively. Evaluating the error function in~\eqref{eq:integral_representation_error_em_stieltjes} requires numerical quadrature; tailored rules are discussed in~\cite[sect.~4]{fgs14}. This quadrature-based approach generalizes restarting for a fixed partial fraction approximation~\cite{aeeg08a}: rather than choosing one rational approximation beforehand, the quadrature-based method can adapt it in each cycle using spectral information from $H_m^{(k)}$~\cite{fgs14,schw16b}; see also \cref{sec:rational_approximation_quadrature} for the connection between quadrature rules and rational approximation.

Unlike unrestarted Arnoldi, restarted methods need not converge. Superlinear convergence for any restart length is established in~\cite[Thm.~4.2 and Cor.~4.3]{eier06} for entire functions of order one. For HPD $A$, convergence of restarted Lanczos is proved for $m = 1$ and a class including Cauchy--Stieltjes and Bernstein functions~\cite{aeeg08}, for arbitrary $m$ and Stieltjes functions~\cite{fgs14a}, and subsequently for Laplace transforms~\cite{tsol23}. Such results do not extend in general to non-Hermitian positive real matrices:~\cite[sect.~5.3]{schw16b} constructs a normal matrix with field of values in the right half plane for which restarted Arnoldi diverges for every $m < n$.

Even in cases where the restarted Arnoldi method still converges, its convergence might be considerably delayed. One remedy is \emph{deflated (or thick) restarting}~\cite{eeg11,nieh06,wps18}, where approximate eigenvectors from one cycle enrich the next Krylov subspace. At the end of the first cycle, one computes a partial Schur decomposition $H_m^{(1)} U^{(1)} = U^{(1)}T^{(1)}$ for $\ell$ selected Ritz values, often near singularities or branch cuts of $f$. With $Y^{(1)} = V_m^{(1)} U^{(1)}$ and $\vu^{(1)} = (U^{(1)})^H\!\ve_m$, the Arnoldi relation gives $AY^{(1)} = Y^{(1)}T^{(1)}+h_{m+1,m}^{(1)} \vv_{m+1}^{(1)}(\vu^{(1)})^H$. Extending this relation by $m$ Arnoldi steps produces an \emph{Arnoldi-like decomposition}~\cite{eier06,eeg11},
\begin{equation} \label{eq:arnoldi_like_deflated}
    A[Y^{(1)}\ V^{(2)}] = [Y^{(1)}\ V^{(2)}]\begin{bmatrix}T^{(1)}&S^{(1)}\\h_{m+1,m}^{(1)} \ve_1(\vu^{(1)})^H&H_m^{(2)}\end{bmatrix}+h_{m+1,m}^{(2)} \vv_{m+1}^{(2)} \ve_{\ell+m}^H.
\end{equation}
The corresponding approximation is obtained by applying $f$ to the small block matrix in~\eqref{eq:arnoldi_like_deflated}, analogously to~\eqref{eq:arnoldi_approximation}, and retains a polynomial interpolation characterization~\cite{eier06,eeg11}. Repeating the process typically improves the selected approximate eigenvectors and accelerates convergence, although rigorous results are limited~\cite{eeg11,fgs14a}. An alternative way to improve convergence behavior is the restarted Radau--Lanczos~\cite{flss17}, discussed in \cref{sec:hessenberg_low_rank} below.

Extensions of restarted Arnoldi to the block case are treated in~\cite{fls17,fls20}. Related use of Ritz vectors for multiple right-hand sides is considered in~\cite{honi08}, and restarting for Laplace transforms is developed in~\cite{fkst23}; see also the surveys~\cite{gkl20,gusc21}.

Error function restarting applies to various functions, provided a stable error representation is available. In contrast, \emph{restarting via time stepping} exploits an underlying differential equation and is particularly natural for the exponential~\cite{bokn20}. Recall that $\exp(-A) \vb$ is the solution at $t = 1$ of $\vu'(t) = -A\vu(t), \vu(0) = \vb$. After $m$ Arnoldi steps, the approximation $\vu_m(t) = V_m\exp(-tH_m) \ve_1\norm{\vb}$ has the ODE residual $\vr_m(t) = \beta_m(t) \vv_{m+1}$ from~\eqref{eq:res_arnoldi}. Since $\abs{\beta_m(t)} = \norm{\vr_m(t)}$ and $\beta_m(0) = 0$ for $m > 1$, the residual stays below any prescribed positive tolerance on a sufficiently small initial time interval~\cite[Lem.~1]{bokn20}. The \emph{residual-time (RT) restarting} technique proposed in~\cite{bokn20} therefore chooses a time step $t_0$ for which $\abs{\beta_m(s)}$ remains sufficiently small on $[0,t_0]$, discards the current Krylov basis, and solves the shifted initial value problem $\vutil'(t) = -A\vutil(t), \vutil(0) = \vu_m(t_0)$ for the remaining time $1-t_0$. This is repeated until $t = 1$; see \cref{fig:rt_rst}. Sampling $\beta_m$ at selected time points incurs only small-matrix exponential evaluations, and the Krylov dimension can also be chosen adaptively~\cite{bokn20}.

\begin{figure}
    \centering
    \input{fig/rt_restarting.tikz}
    \caption{Schematic illustration of residual-time restarting for approximating $\exp(-A) \vb$ (reproduced from~\cite[Fig.~2.2]{schw25a}).} \label{fig:rt_rst}
    \vskip -12pt
\end{figure}

Closely related substepping strategies are available in Expokit~\cite{sidj98}, phipm~\cite{niwr12}, and KIOPS~\cite{grt18}, the latter two also adapting the Krylov dimension for combinations of $\varphi$-functions. RT restarting has been extended to inhomogeneous first-order systems, whose solution can be expressed as $\vu(t) = \vb+t\varphi_1(-tA)(\vg-A\vb)$ in~\cite{bkt21}, and to second-order systems involving the entire functions $\psi(x^2) = 2(1-\cos x)/x^2$ and \mbox{$\sigma(x^2) = \sin x/x$} in~\cite{bks24}. The latter generally requires two Krylov spaces or a block space. A unifying framework and further generalizations are presented in~\cite{krsc26}.

\subsubsection{Multishift KSMs for rational functions in partial fraction form} \label{sec:multishift}

Approximating $\fAb$ by a rational function in partial fraction form~\eqref{eq:rAb_pfe} reduces the problem to a family of shifted linear systems~\eqref{eq:shifted_linear_systems}. We first consider HPD $A$ and real negative poles, so that all systems can be solved by CG~\cite{hest52}. Crucially, Krylov subspaces are shift invariant,
\begin{equation} \label{eq:shift_invariance}
    \spK_m(A,\vb) = \spK_m(A+\xi I,\vb)\qquad\text{for all }\xi \in \spC,
\end{equation}
so that a single Krylov basis serves all systems if their initial residuals are collinear, as is the case for zero initial guesses. This observation has long been used for solving shifted systems simultaneously~\cite{freu93,frgl98,frma99}.

The multishift CG method~\cite{frma99} exploits recurrences for the iterates of all shifted systems without additional matrix--vector products or inner products. Each system beyond the first requires storing two additional vectors, as well as two vector additions, and three scalings per iteration. It thereby approximates~\eqref{eq:rAb_pfe} via
\begin{equation*}
    \fAb \approx r(A) \vb \approx \ptil(A) \vb+\sum_{i=1}^{\ell}\omega_i\vx_m^{(i)},
\end{equation*}
requiring storage of $2\ell+1$ vectors. For more severe memory restrictions, the iterates can instead be accumulated directly into the combined approximation, reducing storage to $\ell+2$ vectors at the expense of additional vector operations; see~\cite{efls02}, where this is used for the matrix sign function in lattice QCD (cf.~\cref{sec:qcd}).

The worst-conditioned shifted system, typically corresponding to the smallest positive shift, governs the iteration count, but converged systems can be removed from subsequent updates~\cite{efls02}. For Stieltjes functions, the convergence estimate in \cref{thm:convergence_stieltjes} suggests that multishift CG and unrestarted Lanczos often require comparable numbers of matrix--vector products. When an accurate rational approximation with few poles is available, the fixed memory requirement makes multishift CG attractive compared with restarted Lanczos, as was also observed in~\cite{gusc21}. For Hermitian indefinite matrices, shifted MINRES can be used~\cite{pjed20}; non-Hermitian alternatives include shifted GMRES~\cite{frgl98}, FOM~\cite{simo03}, and QMR~\cite{freu93}; see also~\cite[sect.~14]{sisz06}.

\subsubsection{Other limited memory techniques} \label{sec:limited_memory_other}

We briefly discuss two more specialized techniques for Hermitian matrices. The first compresses the Lanczos basis using rational Krylov subspaces (cf.~\cref{sec:fA_rational_krylov})~\cite{casi25}. Suppose a rational approximant $r \approx f$ with poles $\{\xi_i\}_{i=1}^k$ is known. After $m+k$ Lanczos steps, consider the decomposition of a hypothetically larger Lanczos basis and tridiagonal matrix as
\begin{equation*}
    V_M = [V_{m+k},\Vhat],\qquad H_M =
    \begin{bmatrix} H_{m+k} & \vb_1 \ve_1^H \\
        \ve_1\vb_1^H & \Hhat
    \end{bmatrix}.
\end{equation*}
One computes a basis $Q_k \in \spC^{(m+k)\times k}$ for $\spQ_k(H_{m+k},\vb_1)$ with poles $\xi_1,\dots,\xi_k$, involving only the small matrix $H_{m+k}$. Using results on low-rank updates of matrix functions~\cite{bcks21}, the $M$th Lanczos approximation to $r(A) \vb$ can be decomposed as
\begin{equation*}
    V_M r(H_M) \ve_1\norm{\vb} = V_{m+k} r(H_{m+k}) \ve_1 \norm{\vb} + \vw + \vr,
\end{equation*}
where $\vw = -V_{m+k} Q_kr(Q_k^H\!H_{m+k}Q_k)Q_k^H\!\ve_1\norm{\vb}$ is computable from the current basis, and
\begin{equation*}
    \vr = [V_{m+k} Q_k,\Vhat]r\!\left(\begin{bmatrix}Q_k^H\!H_{m+k}Q_k&Q_k^H\!\vb_1\ve_1^H\\\ve_1\vb_1^H\!Q_k&\Hhat\end{bmatrix}\right)\begin{bmatrix}Q_k^H\!\ve_1\norm{\vb}\\\vnull\end{bmatrix}.
\end{equation*}
\begin{sloppypar*}
Crucially, the old basis occurs in the remaining term only through \mbox{$\Vtil_k = V_{m+k} Q_k \in \spC^{n\times k}$} and can therefore be discarded. Subsequent Lanczos cycles update the approximation while storing at most $m+k$ basis vectors. For sufficiently accurate $r$, the resulting approximations closely track the unrestarted Lanczos approximations at essentially the same number of operations involving vectors of length $n$~\cite{casi25}.
\end{sloppypar*}

A second approach is the \emph{Lanczos-OR} method~\cite{cgmm23}, which yields an optimal Krylov approximation for a rational function $r = p/q$, with coprime polynomials $p,q$. Let $V_M,H_M$ denote the Lanczos basis and tridiagonal matrix at the invariance index (the smallest $M$ at which $\spK_M(A,\vb)$ becomes invariant under $A$), and define $\ptil = ps$, $\qtil = qs$ for a polynomial $s$ chosen such that $\qtil(A)$ is positive definite. The $m$th approximation is defined by
\begin{equation} \label{eq:lanczos_or}
    \vf_m^{\mathrm{OR},s} := V_m\left([\qtil(H_M)]_{1:m,1:m}\right)^\inv[\ptil(H_M)]_{1:m,1:m} \ve_1\norm{\vb},
\end{equation}
and is optimal in the $\qtil(A)$-norm,
\begin{equation*}
    \norm{r(A) \vb-\vf_m^{\mathrm{OR},s}}_{\qtil(A)} = \min_{\vx \in \spK_m(A,\vb)} \norm{r(A) \vb-\vx}_{\qtil(A)}.
\end{equation*}
Despite the appearance of $H_M$, only the leading $m+\lceil d/2\rceil$ Lanczos coefficients are needed, where $d = \max\{\deg\ptil,\deg\qtil\}$, since the leading $m\times m$ blocks of a polynomial in a tridiagonal matrix depend only on a slightly larger leading principal submatrix~\cite[Lem.~2.5]{cgmm23}. A streaming $LDL^T$ factorization reduces the storage to three Lanczos vectors and a number of additional vectors proportional to the denominator degree~\cite{cgmm23}. An Arnoldi-based extension to non-Hermitian matrices is considered in~\cite{cgw25}, but does not admit the same short-recurrence implementation.

\subsection{Algorithmic enhancements} \label{sec:enhancements}

Besides the limited memory techniques discussed above, several algorithmic enhancements aim to accelerate convergence or reduce arithmetic cost. Many of these techniques, such as preconditioning and subspace recycling, have long been established for linear systems but present additional challenges for general matrix functions. We summarize the most important recent developments in the following.

\subsubsection{Randomized sketching} \label{sec:sketching}

A recent approach for reducing the orthogonalization cost of KSMs for $\fAb$ is \emph{randomized sketching}~\cite{matr20,wood14}, building on developments for linear systems and eigenvalue problems~\cite{bagr22,dgst26,natr24}. These methods either use randomized Gram--Schmidt (RGS)~\cite{bagr22} or combine truncated orthogonalization with randomization to stabilize the resulting basis. They are mainly of interest for non-Hermitian matrices, where orthogonalization dominates the cost of Arnoldi, particularly in parallel computing environments.

The common ingredient is an \emph{oblivious subspace embedding}~\cite{dmm06,sarl06,wood14}, i.e., $S \in \spR^{s \times n}$, $s \ll n$, which approximately preserves norms on any prescribed $m$-dimensional subspace $\Vcal \subset \spR^n$ with high probability. More precisely, $S$ is an oblivious $(\varepsilon,\delta,m)$-subspace embedding if, for every such $\Vcal$, with probability at least $1-\delta$,
\begin{equation} \label{eq:sketch}
    (1 - \varepsilon) \norm{\vv}^2 \leq \norm{S \vv}^2 \leq (1 + \varepsilon) \norm{\vv}^2 \quad \text{for all } \vv \in \Vcal.
\end{equation}
Typical constructions use Gaussian matrices or subsampled randomized trigonometric transforms, based on randomly selected rows of a Fourier or Walsh--Hadamard transform with randomized signs. The latter can be applied efficiently without forming $S$ explicitly. The required sketching dimension grows linearly in $m$, logarithmically in $\delta^\inv$, and quadratically in $\varepsilon^\inv$; high embedding accuracy would therefore require prohibitively large sketches, so rather moderate values such as $\varepsilon = 1/2$ are commonly used~\cite{matr20,trop11}. Such sketches then preserve norms only up to a constant factor, providing correspondingly weak accuracy guarantees.  As an alternative to oblivious subspace embeddings with probabilistic guarantees,~\cite{berg26} proposes structure-aware deterministic row-selection sketches.

The mapping $S$ induces the inner product $\ip{\vu}{\vv}_S := \ip{S \vu}{S \vv}$ on subspaces satisfying~\eqref{eq:sketch}. RGS \cite{bagr22} performs orthogonalization in this inner product, producing a basis that is generally not Euclidean-orthonormal but has a condition number of at most $\sqrt{(1+\varepsilon)/(1-\varepsilon)}$. Because inner products involve vectors of length $s$ rather than $n$, this can reduce communication costs, especially on parallel architectures. Since the other operations still involve vectors of length $n$, the asymptotic arithmetic complexity is not improved, but the reduction in global inner products can be substantial. The corresponding matrix function approximation is considered in~\cite{ckn24}.

An alternative is to compute a nonorthogonal basis $\bar V_m$ by $k$-truncated Arnoldi and use the sketched projection
\begin{equation*}
    \bar{\vf}_m = \bar V_m f\left((S\bar V_m)^\dagger SA\bar V_m\right)(S\bar V_m)^\dagger S\vb;
\end{equation*}
see~\cite{gusc23}. This \emph{sketched FOM (sFOM)} approximation avoids the quadratic orthogonalization cost by only orthogonalizing each new basis vector against a fixed number of predecessors and performing the subsequent projection in the smaller sketched space. For numerical stability, one can employ \emph{basis whitening}. If $S\bar V_m = Q_m R_m$ is a thin QR factorization, the same approximation can be expressed as
\[
    \bar{\vf}_m = \bar V_m\left(R_m^\inv f\left(Q_m^H\!SA\bar V_m R_m^\inv\right)Q_m^H\!S\vb\right).
\]
Here, $\bar V_m R_m^\inv$ need not be formed explicitly, avoiding an operation with cost $\Ocal(m^2n)$. The sFOM approximation often behaves remarkably similarly to full Arnoldi, but failures have also been observed~\cite{ckn24,gusc23}. Its behavior for entire functions, such as the exponential, is analyzed in~\cite{pss24}, whereas convergence for functions with singularities or branch cuts is less well understood. In particular, the numerical behavior may be affected not only by the conditioning of $\bar V_m$ but also by the loss of orthogonality among its columns, even when the sketch itself is a satisfactory subspace embedding. A related sketched GMRES-type approximation admits convergence guarantees for Stieltjes functions when the field of values of $A$ lies in the right half plane, but requires expensive numerical quadrature~\cite{gusc23}. An ODE-based interpretation of sketched projections is given in~\cite{krsc26}.

For a fixed sketch, whitened sFOM and RGS-based approximations on the same Krylov space coincide in exact arithmetic. In FPA, RGS typically maintains a better-conditioned basis and is therefore less sensitive to rounding errors, but is also more expensive. Moreover, unlike RGS, truncated Arnoldi with sketching allows a two-pass implementation (cf.~\cref{sec:two_pass}). To improve the conditioning of $\bar V_m$, the \emph{sketch-and-select} approach~\cite{gusi24} chooses the vectors used for orthogonalization adaptively rather than simply taking the $k$ most recent ones.

Another stabilization technique recovers the full Arnoldi approximation from a truncated Arnoldi basis by a rank-one correction of its Hessenberg matrix~\cite{ckn24}. The required correction can be estimated through a randomized least-squares problem, for example using Blendenpik~\cite{amt10}. This idea is refined in~\cite{gkss26} under the name \emph{similarity restoration}: the projected matrix is made similar to the Hessenberg matrix of full Arnoldi, and hence yields the same approximation. Restoration can be performed periodically, rather than at every iteration, to limit the additional cost. Further applications of sketching include recycling~\cite{bugu24} (see also~\cref{sec:recycling} below), two-sided non-Hermitian Lanczos~\cite{siwa25}, and restarted KSMs~\cite{gmam25,gln26}.

\subsubsection{Recycling} \label{sec:recycling}

In applications, one often needs a sequence of related matrix function actions $f(A^{(i)}) \vb^{(i)}, i = 1,2,\dots,s$, where $A^{(i)}, \vb^{(i)}$ only change slowly as $i$ increases. This is the case, e.g., in exponential integration (see \cref{sec:exponential_integrators}) or lattice QCD (see \cref{sec:qcd}).
\emph{Krylov subspace recycling} reuses information from preceding problems by augmenting the Krylov subspace with an iteratively updated space $\Ucal$, forming $\Ucal + \spK_m(A^{(i)}, \vb^{(i)})$. Typically, $\Ucal$ contains approximate eigenvectors associated with eigenvalues near singularities of $f$, which can be progressively refined over the sequence. Recycling is well studied for linear systems~\cite{ssk20}, but has only recently been extended to matrix functions.

In~\cite{bfrs22}, recycling techniques for shifted linear systems are combined with the Cauchy integral representation~\eqref{eq:matrix_function_cauchy}: let the columns of $U$ span $\Ucal$, let $V_m$ be the Arnoldi basis, and set $\bVcal_m = [U,V_m]$, $\bWcal_m = [AU,V_m]$ and $G_m = \operatorname{diag}(I,H_m)$. An augmented approximation to $(zI - A) \vx(z) = \vb$ can be written as
\begin{equation*}
    \vx_m(z) = \bVcal_m\left(\bVcal_m^H\!\bWcal_m(zI-G_m)+\bVcal_m^H\!R_z\right)^\inv\bVcal_m^H\!\vb,
\end{equation*}
where $R_z = [z(U-AU),-h_{m+1,m} \vv_{m+1} \ve_m^H]$. Consequently,
\begin{equation} \label{eq:augmented_arnoldi}
    \vftil_m = \frac{1}{2\pi i}\bVcal_m\int_\Gamma f(z)\left(\bVcal_m^H\!\bWcal_m(zI-G_m)+\bVcal_m^H\!R_z\right)^\inv\!\!\d z\,\bVcal_m^H\!\vb.
\end{equation}
Three variants of this construction are discussed in~\cite{bfrs22}. Numerical experiments show that recycling may substantially reduce the number of iterations needed compared to standard Arnoldi. Unlike the standard Arnoldi approximation, however, the contour integral in~\eqref{eq:augmented_arnoldi} generally cannot be reduced to evaluating $f$ at a single small matrix. It must instead be approximated by numerical quadrature, introducing additional choices of contour, quadrature rule, and number of nodes, as well as computational overhead.

The subsequent approach in~\cite{bugu24} avoids this quadrature by combining recycling with randomized sketching (see \cref{sec:sketching}). For a basis $W_m$ of the augmented space and a thin QR factorization $S W_m = Q_m R_m$, where $S$ is again a subspace embedding operator (see \cref{sec:sketching}), the sketched-recycled approximation is
\begin{equation*}
    \vfhat_m = W_m \left(R_m^\inv f \left(Q_m^H\!S A W_m R_m^\inv\right) Q_m^H\!S \vb \right).
\end{equation*}
This considerably reduces computational cost while largely retaining the convergence improvement over standard Arnoldi; occasionally, a loss of attainable accuracy due to sketching can be observed~\cite{bugu24}. The method avoids the quadrature required by~\eqref{eq:augmented_arnoldi}, at the price of additional sketched matrix operations. A GMRES-type variant, based on different search and constraint spaces, is also discussed in~\cite{bugu24}.

\subsubsection{Preconditioning} \label{sec:preconditioning}
Preconditioning is standard for linear systems, where for invertible $M$, the system $A\vx = \vb$ is equivalent to either $M^{-1}A\vx = M^{-1}\vb$ or $AM^{-1}\vy = \vb, \vx = M^{-1}\vy$. For $M^{-1} \approx A^\inv$, either preconditioned system can be expected to have more favorable convergence properties than the original one. The same motivation applies to $\fAb$: convergence of KSMs can be slow for ill-conditioned $A$, so a preconditioner that improves the spectral properties of the problem can reduce the iteration count. In essence, the possibility of preconditioning in this way relies on the identities $(AM)^{-1} = M^{-1}A^{-1}$ or $(MA)^{-1} = A^{-1}M^{-1}$. As no corresponding identity holds for general matrix functions, a straightforward adaptation of preconditioning is substantially more difficult. Consequently, existing methods are largely restricted to specific function classes or applications.

For fractional powers, if $A$ and $M$ commute and the relevant fractional powers are compatible (in particular, for commuting positive definite matrices),
\begin{equation*}
    (AM)^\alpha = A^\alpha M^\alpha = M^\alpha A^\alpha.
\end{equation*}
This motivates choosing $M = p(A)$, where $p$ is a polynomial, and approximating $A^\alpha\vb$ through $(Ap(A))^\alpha p(A)^{-\alpha} \vb$. The drawback is that forming the starting vector may itself require a matrix function evaluation. To avoid this,~\cite{frst24} considers $\alpha = -1/2$ and $p = q^2$, with $q(A)$ positive definite and known, yielding $A^\ihalf \vb = (Aq(A)^2)^\ihalf q(A) \vb$. The approach extends to the square root via $A^\half \vb = A^\ihalf A\vb$, including singular $A$ in the formulation analyzed there.

One aims to choose $q(A) \approx A^\ihalf$, e.g., using Chebyshev approximation, error minimization, or the interpolating polynomial associated with a short preliminary Arnoldi run on a random vector~\cite{frst24}. If $q$ has degree $d-1$, each preconditioned iteration requires $2d-1$ products with $A$, in addition to forming the starting vector. Thus, polynomial preconditioning generally reduces the number of Krylov iterations, but not necessarily the number of matrix--vector products. The resulting reduction in orthogonalization and memory requirements is therefore most attractive when communication rather than matrix--vector multiplication dominates (cf.~\cref{sec:hpc}), especially for non-Hermitian problems. A more general integral-based preconditioning framework, including polynomial and rational constructions, is proposed in~\cite{rami26}.

A different preconditioning construction is presented in~\cite{pjed20} in the context of Gaussian sampling. For suitable positive definite $A$ and $M$, the factor
\begin{equation*}
    R = A M^\half (M^\half A M^\half)^\ihalf
\end{equation*}
satisfies $R R^H = A$. Hence $R \vb$ and $A^\half \vb$ have the same distribution for a standard Gaussian vector $\vb$, although they are generally different vectors. Unlike polynomial preconditioning, this allows more general preconditioners, but it cannot be used for general applications requiring the (inverse) square root, as it is not possible to efficiently retrieve the ``original'' vector $A^\half \vb$ from $R\vb$.

Another situation in which preconditioning matrix function computations is possible is identified in~\cite{coto26}: when approximating the log-determinant via~\eqref{eq:logdet}, one can exploit the cyclic property of the trace to write
\begin{equation}\label{eq:preconditioner_logdet}
    \tr{\log(A+I)} = \tr{\log(M)} + \tr{\log(M^{-1/2}(A+I)M^{-1/2}}
\end{equation}
\begin{sloppypar*}
for a positive definite preconditioner $M$. Specifically, they propose using \mbox{$M = \widetilde{A} + I$}, where $\widetilde{A}$ is a low-rank approximation of $A$ (e.g., a Nyström approximation; see~\cite{hmt11}). Then, $\tr{\log(M)}$ can be evaluated cheaply, and only the second term in~\eqref{eq:preconditioner_logdet} needs to be approximated by a stochastic trace estimator (cf.~\cref{sec:fA_kernel}). As \mbox{$M^{-1/2}(A+I)M^{-1/2}$} is typically much better conditioned than $A+I$, the matrix--vector products or quadratic forms required by the stochastic estimator can be approximated with fewer Krylov iterations.
\end{sloppypar*}

We brief\/ly note that shift-and-invert rational KSMs have sometimes also been termed preconditioning~\cite{mono04,esho06}; we discuss them in~\cref{sec:fA_rational_krylov_SI}.

\subsubsection{Low-rank modifications of the Hessenberg matrix} \label{sec:hessenberg_low_rank}
Several Arnoldi variants replace~\eqref{eq:arnoldi_approximation} by
\begin{equation} \label{eq:modified_arnoldi_approximation_low_rank}
    \vftil_m := V_m f(H_m + \vw \ve_m^H) \ve_1 \norm{\vb},
\end{equation}
using a rank-one modification of the projected matrix. Such a change, confined to the last column, still allows the resulting approximant to be characterized by interpolation at the eigenvalues of the modified matrix~\cite{flss17,hoho05,efls02}. Actually, such modifications are the \emph{only} additive updates preserving the interpolation property~\cite{flss17}. Different methods arise depending on the choice of $\vw$.

One possibility is to interpolate at \emph{harmonic Ritz values} rather than the usual Ritz values. For a target $\tau$, these correspond to vectors $\vv \in \spK_m(A,\vb)$ satisfying $(A-\tau I) \vv-(\theta - \tau) \vv \perp (A - \tau I) \spK_m(A,\vb)$; see~\cite{ppv95}. They are obtained in~\eqref{eq:modified_arnoldi_approximation_low_rank} by setting $\vw = \abs{h_{m+1,m}}^2(H_m - \tau I)^{-H} \ve_m$~\cite{hoho05}. Harmonic Arnoldi was introduced for the matrix sign function in~\cite{efls02}, extended to non-Hermitian matrices in~\cite{hoho05}, and also used to establish convergence of restarted approximations for Stieltjes functions in settings where plain restarting may fail in~\cite{fgs14a}.

For HPD $A$, the restarted Radau--Lanczos method~\cite{flss17} instead uses an $(m+1)\times(m+1)$ modification,
\begin{equation*}
    \begin{bmatrix}
        H_m & h_{m,m+1} \ve_m \\
        h_{m+1,m} \ve_m^H & d_m + \theta_0
    \end{bmatrix},\qquad d_m = h_{m+1,m}^2 \ve_m^H\!(H_m - \theta_0 I)^\inv \ve_m.
\end{equation*}
Here the last diagonal element is chosen so that the eigenvalues of the modified matrix are the nodes of a Gauss--Radau quadrature rule with prescribed node $\theta_0$. The additional interpolation condition can restore convergence in cases where plain restarting diverges; block variants are discussed in~\cite{fls20}.

Another approach uses the already available vector $\vv_{m+1}$ by approximating the missing diagonal entry of $H_{m+1}$~\cite{ers17}, for instance by setting $\htil_{m+1,m+1} = h_{m,m}$. For non-Hermitian matrices, the entire last column of $H_{m+1}$ is generally unknown; several approximations to it, including zero, sparse, and scaled-column choices, are considered in~\cite{emr21}.

\section{Rational Krylov subspace methods} \label{sec:fA_rational_krylov}

Despite the proliferation of polynomial KSMs described in \cref{sec:fA_polynomial_krylov}, there are situations in which the approximation quality of polynomials is limited, e.g., on unbounded domains, near discontinuities, or on equispaced points~\cite{tref13}. Even in less pathological situations, the degree required to reach a desired accuracy of the approximation~\eqref{eq:arnoldi_approximation} may be impractically large.

In this section, we discuss \textit{rational} KSMs for the approximation of $\fAb$ that leverage the superior approximation quality of rational functions. The concept was first introduced by Ruhe in the context of eigenvalue problems~\cite{ruhe84} but nowadays also finds application in matrix function approximation; see the survey~\cite{gutt13} as well as the theses~\cite{berl17,gutt10}.

\begin{definition} \label{def:rat_krylov_space}
        The rational Krylov subspace of dimension $m$ corresponding to a matrix \mbox{$A \in \spC^{n\times n}$} and a vector $\vb \in \spC^n$ is defined as
    \begin{equation}\label{eq:rat_krylov_subspace}
        \spQ_m(A,\vb) := q_{m-1}(A)^\inv \spK_m(A,\vb) = q_{m-1}(A)^\inv \spn\{ \vb, A\vb, A^2\vb, \dots, A^{m-1} \vb \}
    \end{equation}
    where $q_{m-1}$ denotes the denominator polynomial, which we assume to be factored, i.e.,
    \begin{equation*}
        q_{m-1}(z) = \prod_{j=1}^{m-1} (1 - z/\xi_j).
    \end{equation*}
    The scalars $\xi_j \in \spC\cup\{\infty\}, j = 1, \dots , m-1$ denote the poles of $\spQ_m$, which must not coincide with eigenvalues of $A$ to ensure the invertibility of $q_{m-1}(A)$.
\end{definition}

The denominator polynomial $q_{m-1}(z)$ is typically prescribed a priori while the numerator polynomial is constructed adaptively and implicitly from the polynomial Krylov subspace $\spK_m(A,\vb)$ as before. The notation $q_{m-1}$ is typically retained even though its degree reduces by one for each of the poles chosen as infinity. From~\eqref{eq:rat_krylov_subspace}, the maximum dimension of $\spQ_m(A,\vb)$ is the invariance index of $\spK_m(A,\vb)$.

As for polynomial KSMs, one is typically interested in constructing an orthonormal basis $V_m \in \spC^{n \times m}$ of the rational Krylov subspace $\spQ_m(A,\vb)$, where we assume that $\spQ_m(A,\vb)$ has invariance index greater than $m$. The first computational procedure to achieve this was the rational Arnoldi method proposed by Ruhe~\cite{ruhe94}. It differs from the standard (polynomial) Arnoldi method in two ways. First, a continuation vector is chosen as a linear combination of the previously generated basis vectors before each iteration to ensure the stability of the method~\cite{begu17a}. Second, each iteration of the rational Arnoldi method incorporates one factor of the denominator polynomial $q_{m-1}$ by solving a linear system with the matrix $(I - A / \xi_j)$. A modern description of the rational Arnoldi method can be found in~\cite[Alg.~3.1]{begu15}. While the order of poles is inconsequential in exact arithmetic, it manifests itself in a different conditioning of the basis $V_m$ in FPA; see \cite{ruhe84} and \cite[sect.~6.5]{gutt10}. In practice, this is typically addressed by the choice of suitable continuation vectors and re-orthogonalization; see \cite{begu17a} and \cite[sect.~6.4]{gutt10}.

A rational Lanczos procedure has been proposed for Hermitian matrices, constituting a three-term recurrence~\cite{debu07,gutt10,pps22}. The short recurrence yields the projected matrix $V_m^H\!A V_m$ without access to the full basis $V_m$, which suffices for derived quantities, such as bilinear forms or trace estimates; forming the approximation $\fAb$ itself, however, still requires $V_m$, so the basis must either be stored or regenerated in a second pass. This approach has previously been considered computationally unattractive since it requires twice as many linear system solves as the rational Arnoldi method~\cite{gutt10}. However, these can be combined into a single linear system solve with multiple right-hand sides~\cite{pps22}.

In the general non-Hermitian case, the rational Arnoldi decomposition reads
\begin{equation} \label{eq:rational_arnoldi_decomposition}
    A V_{m+1} \umat{K_m} = V_{m+1} \umat{H_m}
\end{equation}
with
\begin{equation*}
    \umat{H_m} =
    \begin{pmatrix}
        H_m\\
        h_{m+1,m} \ve_m^H
    \end{pmatrix},
    \quad
    \umat{K_m} =
    \begin{pmatrix}
        I_m + H_m D_m\\
        h_{m+1,m} \xi_m^\inv \ve_m^H
    \end{pmatrix},
\end{equation*}
where $D_m = \diag(\xi_1^\inv, \dots, \xi_m^\inv)$ and $H_m, K_m \in \spC^{m \times m}$ are two unreduced upper Hessenberg matrices. Analogously to~\eqref{eq:arnoldi_approximation}, this gives rise to a rational Arnoldi approximation to $\fAb$,
\begin{equation} \label{eq:rat_arnoldi_approximation}
    \vf_m := V_m f(V_m^H\!A V_m) V_m^H\!\vb =  V_m f(V_m^H\!A V_m) \ve_1 \norm{\vb}.
\end{equation}
Choosing the last pole as $\xi_m = \infty$ simplifies~\eqref{eq:rational_arnoldi_decomposition} to $A V_m K_m = V_{m+1} \umat{H_m}$ with $K_m$ invertible. With the usual truncation of the right-hand side, we have \mbox{$V_m^H\!AV_m = H_m K_m^\inv$} and we can write~\eqref{eq:rat_arnoldi_approximation} as $\vf_m =  V_m f(H_m K_m^\inv) \ve_1\norm{\vb}$.

The rational Arnoldi approximation~\eqref{eq:rat_arnoldi_approximation} satisfies similar exactness, interpolation, and near-optimality properties as in the polynomial case.
\begin{theorem}[{\cite[Lem.~3.1]{gutt13}}]
Let $V_m$ be an orthonormal basis of $\spQ_m(A,\vb)$. Then for any rational function $r_{m-1,m-1} \in q_{m-1}^\inv \Pi_{m-1}$ for which $r_{m-1,m-1}(V_m^H\!A V_m)$ is defined, we have
\[
    r_{m-1,m-1}(A) \vb =  V_m r_{m-1,m-1}(V_m^H\!A V_m) \ve_1\norm{\vb},
\]
i.e., the rational Arnoldi approximation for $r_{m-1,m-1}(A) \vb$ is exact.
\end{theorem}

\begin{theorem}[Thm.~3.3 in~\cite{gutt13}]
Assume $f(V_m^H\!A V_m)$ and $q_{m-1}(V_m^H\!A V_m)^\inv$ are defined. Then the rational function $r_{m-1,m-1}$ underlying the rational Arnoldi approximation \mbox{$\vf_m = r_{m-1,m-1}(A) \vb$} defined by~\eqref{eq:rat_arnoldi_approximation} interpolates $f$ at the rational Ritz values $\spec(V_m^H\!A V_m)$.
\end{theorem}

The following result corresponds to~\cite[Cor.~3.4]{gutt13} with updated constant due to the recently proven Crouzeix conjecture~\cite{jin26,losc26}.

\begin{theorem}\label{thm:quasioptimality_rational}
    Let $f$ be analytic in a neighborhood of a compact set $\Sigma \supseteq \Wcal(A)$. Then the rational Arnoldi approximation defined in~\eqref{eq:rat_arnoldi_approximation} satisfies
    \begin{equation*}
        \norm{\fAb - V_m f(V_m^H\!A V_m) \ve_1\norm{\vb} } \leq 2 K \norm{\vb} \min_{r_{m-1,m-1} \in q_{m-1}^\inv \Pi_{m-1}} \norm{ f - r_{m-1,m-1} }_{\Sigma}
    \end{equation*}
    with a constant $K = 2$ for $A$ non-Hermitian. If $A$ is Hermitian, the result holds with $K = 1$ and $\Sigma \supseteq \spec(A) \cup \spec(V_m^H\!A V_m)$.
\end{theorem}

Several error bounds and estimates for the rational Krylov approximation~\eqref{eq:rat_arnoldi_approximation} are available in the literature, typically restricted to specific function classes.  For the matrix exponential, estimates analogous to~\eqref{eq:error_estimate_exponential_saad} have been derived for general poles and matrices~\cite{best24}, and for the matrix $\varphi$-functions, estimates for rational KSMs with equidistant poles sharing a common real part have been proposed for negative semi-definite matrices~\cite{gock14,gogr14}. For Cauchy--Stieltjes functions (also called Markov functions; cf.~\cref{def:stieltjes_function}) and Laplace--Stieltjes functions, bounds exist for positive definite matrices with an emphasis on Kronecker structure~\cite{maro20}, while for Cauchy--Stieltjes functions of HPD matrices the error can be related to that of a shifted linear system in the same subspace~\cite{simu24}. Further bounds cover functions with the integral representation $f(x) = \int_0^\infty \frac{g(t)}{t + x}\,\d t$, $x > 0$, of positive definite matrices~\cite{more08} and fractional powers of positive definite matrices~\cite{mono18}. In the block setting, error formulas for block rational Krylov approximations to $f(A)\vB$ for a block of vectors $\vB$ are derived for general poles and matrices in~\cite{maro26}.

The efficiency of rational Krylov approximations hinges on two key ingredients: the choice of poles and the efficiency of solving the sequence of shifted linear systems; regarding the latter issue, see also \cref{sec:rational_approximation,sec:hpc}. After addressing the special cases of shift-and-invert and extended KSMs in \cref{sec:fA_rational_krylov_SI,sec:fA_rational_krylov_ext}, we review various pole selection strategies in \cref{sec:fA_rational_krylov_poles}.

In \cref{sec:fA_rational_krylov_inner_outer}, we discuss direct and preconditioned iterative solvers for the inner iteration as well as inexact rational KSMs.

\subsection{Shift-and-invert Krylov subspace methods} \label{sec:fA_rational_krylov_SI}

What is nowadays commonly referred to as the \emph{shift-and-invert} KSM was independently introduced by Moret and Novati as \emph{restricted denominator} rational approximations~\cite{mono04} and van Den Eshof and Hochbruck as \emph{preconditioning} Lanczos approximations~\cite{esho06}. Both works focused on the matrix exponential.

The basic idea behind shift-and-invert KSMs is that all poles of the rational Krylov subspace~\eqref{eq:rat_krylov_subspace} coincide, i.e., $\xi_1 = \dots = \xi_{m-1} =: \xi$. A result from approximation theory dictates that this shared pole is real-valued, which is asymptotically optimal for the real spectrum of a Hermitian positive semidefinite $A$~\cite{esho06}. From the restricted denominator viewpoint, shift-and-invert methods construct approximants
\begin{equation*}
 f(A)\vb \approx (I - A/\xi)^{-m+1}p_{m-1}(A)\vb,
\end{equation*}
where the numerator polynomial $p_{m-1}$ is built from the polynomial Krylov subspace $\spK_m(A,\vb)$. The preconditioning viewpoint considers the spectral transformation induced by $(I - A/\xi)^\inv$ that leads to rapid convergence of polynomial KSMs in the subspace \mbox{$\spK_m((I - A/\xi)^\inv,\vb)$}. The (optimal) choice of the shift $\xi$ is discussed in \cref{sec:fA_rational_krylov_poles}.

From a computational perspective, shift-and-invert methods have the advantage that the linear system solve in each rational Krylov iteration involves the same matrix $(I - A/\xi)$. This is particularly attractive if it is possible to efficiently compute (and store) a matrix decomposition of $(I - A/\xi)$ for forward and backward substitution. Approaches for the solution of the shifted linear system are discussed in more detail in \cref{sec:fA_rational_krylov_inner_outer}.

Restarting shift-and-invert methods as discussed in \cref{sec:restarting} for polynomial KSMs have been proposed for general functions and positive semi-definite matrices in~\cite{mopo12}. Moreover, shift-and-invert residual-time restarting procedures for the matrix exponential of non-Hermitian matrices have been studied~\cite{botc21,bokn20}.

Error analyses of general rational KSMs clearly apply to shift-and-invert methods. Specialized shift-and-invert analysis is available via error bounds for the matrix exponential~\cite{mono04,esho06}, as well as error estimates for $\varphi$-functions~\cite{gock14,gogr13}.

\subsection{Extended Krylov subspace methods} \label{sec:fA_rational_krylov_ext}

Extended Krylov subspace methods were first proposed by Druskin and Knizhnerman for the matrix square root and related functions~\cite{drkn98}.  They are often seen as a compromise between polynomial and rational KSMs, as they require no pole selection---and consequently no shifted linear system solves, so a single matrix factorization can be reused---but still provide the benefits of a rational approximation.  They are mathematically equivalent to rational Krylov approaches with poles fixed at $0$ and $\infty$.

Extended Krylov subspaces are defined differently by different authors, and we base our definition on the recent work~\cite{lusc26}, which also contains an overview of the many different implementation variants in the literature:
\begin{equation} \label{eq:ek_subspace}
    \spE_{\ell,m}(A, \vb) := \spn \{A^{-\ell+1} \vb, \ldots, A^{-2} \vb, A^\inv \vb, \vb, A \vb, A^2 \vb, \ldots, A^{m-1} \vb\}.
\end{equation}
An Arnoldi relation of the form~\eqref{eq:rational_arnoldi_decomposition} holds, meaning the approximation~\eqref{eq:rat_arnoldi_approximation} to $\fAb$ has the same form as well.

Generating a basis of $\spE_{\ell,m}(A, \vb)$ entails numerous nontrivial choices about the order in which $A$ and $A^\inv$ are applied, how the resulting matrix--vector products and linear solves are batched (or not), and how the basis is orthogonalized.  Indeed, these choices are not exclusive to extended methods---the situation similarly complicated for rational methods---but the extended framing makes them easier to analyze, as we are restricted to two repeating poles. A useful distinction, developed systematically in~\cite{lusc26}, is whether $A$ and $A^\inv$ act exclusively on even or odd indexed vectors, respectively, (a \emph{split-channel} approach) or on the same running vector (a \emph{mixed-channel} approach). Further variants arise when the basis associated with one operator is built in full before the other, as in the original method of Druskin and Knizhnerman~\cite{drkn98}, or when one arbitrarily builds in either direction, as treated in~\cite{meva15}.

As with polynomial and rational KSMs, the cost of generating and orthogonalizing the basis depends strongly on the symmetry of $A$. For Hermitian $A$, the extended Krylov basis can be generated by a short recurrence that generalizes the Lanczos process to the alternating powers of $A$ and $A^\inv$; recursion relations for the basis vectors and for the entries of the compressed matrix are derived in~\cite{jare09,jare11,lusc26}. For non-Hermitian $A$, full orthogonalization is required in general, although a two-sided short-recurrence variant that additionally applies $A^H$ and $A^{-H}$---analogous to the two-sided Lanczos process, and subject to similar stability caveats---is available~\cite{schw16a}. Structure-preserving variants have also been developed, for instance for Hamiltonian matrices~\cite{bfs22}. Block and global extensions, which approximate $f(A)\vB$ for a block of vectors $\vB$, the latter using a trace-based global inner product, are considered in~\cite{bej20,bgjj19,jjr21}.  A structural correspondence between block (extended) Krylov subspaces and orthogonal matrix polynomials~\cite{riva26} recasts basis generation in terms of Laurent matrix polynomials, yielding sparse orthogonalization recurrences---including a CMV-type formulation---for the extended block case.

Convergence results and error estimates for extended Krylov approximations are available for several function classes. For Laplace--Stieltjes functions of HPD matrices, the error decreases monotonically with the subspace dimension~\cite{schw16}, and convergence analyses for Cauchy--Stieltjes functions are given in~\cite{knsi10,xuxu23a}. For the $\varphi$-functions arising in exponential integrators, error estimates follow from the shift-and-invert analysis discussed in \cref{sec:fA_rational_krylov_SI}.  Numerical stability analysis remains largely open, but~\cite{lusc26} proves a result on the loss of orthogonality for HPD matrices.

\subsection{Pole selection} \label{sec:fA_rational_krylov_poles}

Elements from a rational Krylov subspace $\spQ_m(A,\vb)$ can be viewed as rational functions $q_{m-1}(A)^\inv p_{m-1}(A)$ acting on the vector $\vb$, just as elements of a polynomial Krylov subspace $\spK_m(A,\vb)$ can be viewed as polynomials $p_{m-1}(A)$ acting on $\vb$. In the polynomial case, the Krylov approximation~\eqref{eq:arnoldi_approximation} picks a quasi-optimal polynomial from $\spK_m(A,\vb)$ without requiring any input beyond $A, \vb$, and $m$ (cf.~\cref{thm:quasioptimality}). Rational Krylov approximations~\eqref{eq:rat_arnoldi_approximation} satisfy a similar quasi-optimality property (cf.~\cref{thm:quasioptimality_rational}). However, this property assumes a prescribed denominator polynomial $q_{m-1}$: the rational KSM additionally requires the poles $\xi_1,\dots,\xi_{m-1}$ as input. Hence, the choice of poles decisively impacts the quality of rational Krylov approximations, and much research effort has been devoted to their optimal selection.

The majority of the literature on rational KSMs assumes prior pole selection, summarized in \cref{sec:fA_rational_krylov_poles_prior}. Some approaches for adaptive pole selection are described in \cref{sec:fA_rational_krylov_poles_adaptive}. The latter conceptually leads to nested sequences of poles, which only holds for some prior pole selection techniques.

\subsubsection{Prior pole selection} \label{sec:fA_rational_krylov_poles_prior}

By \cref{thm:quasioptimality_rational}, the accuracy of rational Krylov approximations is directly related to the problem of uniform rational approximation of the function $f$ on a compact set $\Sigma \supseteq \Wcal(A)$ enclosing the field of values of $A$. This makes rational approximation theory a natural starting point for selecting the poles $\xi_1, \dots, \xi_{m-1}$ from a second set $\Xi \subset \overline{\spC} \setminus \Sigma$, possibly shared for a set of parameters $T$, as is the case with a family of exponential functions $f^t(z) = e^{-t z}$ for various time step sizes $t \in T$.

As a rough guide, the technique is dictated by the available spectral information and the function class.  Logarithmic potential theory provides a useful lens for understanding rational approximation problems~\cite{levin2006potential}; see~\cite[sect.~7.1--7.2]{gutt10} and~\cite[sect.~4]{gutt13} for an introduction. The function-class-based exposition of~\cite[sect.~4.1--4.3]{gutt13} gives asymptotically optimal pole choices for the resolvent, exponential, and Markov functions of HPD matrices, while for other functions or non-Hermitian problems, optimal pole selection is less well-understood. Bounds on the spectral interval of HPD matrices allow for closed-form poles (e.g., Zolotarev, equidistributed sequences, the single real shift of~\cite{esho06}, or Gauss--Jacobi poles~\cite{abdn19}); sampling-based methods (AAA~\cite{nst18}, RKFIT~\cite{begu17}) apply for given or drawn samples from the spectral interval or field of values; and adaptive pole selection is a robust default for certain function classes when poles are chosen on the fly from extremal eigenvalue estimates, cf.~\cref{sec:fA_rational_krylov_poles_adaptive}. Closed-form poles are only available for certain function classes (e.g., the exponential, logarithm, Cauchy--Stieltjes functions, $\varphi$-functions, or fractional powers), while sampling-based methods apply to arbitrary analytic $f$.  The strategies summarized below are grouped by methodology instead of function class.

\paragraph{Classical rational approximation problems}
Examples of classical rational approximation problems include uniform rational best approximation of the exponential function $f(x) = e^{-x}$ on the positive real line~\cite{ande81,borw83,crv84,cmv69}, Leja--Bagby points~\cite{bagb69}, or the rational approximation problems considered by Carath{\'e}odory and Fej{\'e}r~\cite{cafe11} and Zolotarev~\cite{zolo77}. We refer to \cref{sec:rational_approximation_explicit} for a description of uniform rational best approximation of the exponential as well as Zolotarev's third problem. Using the poles of the solutions to these problems in rational KSMs yields reasonable although not necessarily optimal pole selections for a given problem.

In van Den Eshof and Hochbruck's work on shift-and-invert methods, an asymptotic analysis of uniform rational approximation errors of $f(x) = e^{-x}$ for $x \geq 0$ leads to shifts that are inversely proportional to the Krylov subspace dimension $m$~\cite{esho06}. The recent works~\cite{gush26,gush26a} derive shared single and distinct real poles for the asymptotic best rational approximation of families of the exponential function $\exp(-t A)$ with Hermitian positive semi-definite $A$ and parameters $t \geq 0$. A Carath\'eodory--Fej\'er approach has recently been employed to compute shared poles for linear combinations of $\varphi$-functions~\cite{almo25}. A number of works rely on reformulations into Zolotarev's third problem on the real line~\cite{gush26,gush26a} and in the complex plane~\cite{dkz09,kdz09}. In~\cite{kdz09}, imaginary complex-conjugate poles are derived for the action of the resolvent function of positive definite matrices. The work~\cite{dkz09} introduces equidistributed sequences of real poles for the action of the exponential function of real symmetric semi-definite matrices, using the inverse Fourier transform to write the real-valued exponential in terms of the resolvent function on the imaginary axis.

\paragraph{Rational approximation from discrete samples}
\begin{sloppypar}
A generally applicable option when bounds or estimates on the spectral region of $A$ are available is to sample the spectrum and apply a general-purpose method for rational approximation from discrete samples. Algorithms such as vector fitting~\cite{gust06,guse99}, rational Krylov fitting (RKFIT)~\cite{begu15,begu17}, or adaptive Antoulas--Anderson (AAA)~\cite{nst18,natr26} are designed for this task and their approximants yield poles that can be used in rational KSMs. Vector fitting and RKFIT are based on iterative relocation of $m-1$ initially chosen poles of the denominator polynomial $q_{m-1}$, while the AAA algorithm relies on the representation of the rational function in barycentric form and sequentially increases the denominator degree via greedy selection of sample points as support points.
\end{sloppypar}

The RKFIT method~\cite{begu17} addresses, for a target operator $F \approx f(A)$, the rational least squares problem
\begin{equation}\label{eq:rkfit_objective}
    \norm{F\vb - r(A)\vb}_2^2 \rightarrow \min
\end{equation}
for fitting rational approximants of type $(m+k-1,m-1)$\footnote{(numerator degree, denominator degree)} for $k\geq -m+1$ and admits the generalizations of $F$ to families of matrices $\{F^{[j]}\}_{j=1}^\ell\subset\spC^{n\times n}$ and of $\vb$ to block vectors $\vB\in\spC^{n\times k}$.
The iterative minimization of~\eqref{eq:rkfit_objective} starts from an initial guess $q_{m-1}$ for the denominator polynomial and involves two rational Krylov subspaces: a search space $\Scal=\spQ_m(A,\vb)$ and a target space $\Tcal=\spK_{m+k}(A,q_{m-1}(A)^{-1}\vb)$.
The mechanism of RKFIT is the identification of a numerator polynomial $\widehat{q}_{m-1}$ from $\Scal$ that can be used as update of the denominator polynomial $q_{m-1}$ of $\Tcal$.
To this end, each iteration solves the linear least squares problem $\widehat{\vv} = \text{argmin}_{\vv\in\Scal, \norm{\vv}_2=1} \norm{\left(I - P_{\Tcal}\right)F\vv}_2$, where $P_{\Tcal}$ denotes the spectral projector onto $\Tcal$. The solution $\widehat{\vv}\in\Scal$ then has a one-to-one correspondence to the sought polynomial $\widehat{q}_{m-1}$.
Computational efficiency is ensured by working with diagonal matrices $F$ obtained from evaluating the function $f$ at samples of the spectrum of $A$.
The idea of using rational KSMs themselves for pole optimization was first introduced for the exponential of positive definite matrices for optimizing a single or a few cyclically repeated real poles in the context of Maxwell's equations~\cite{beg15}.

\paragraph{Approaches based on error bounds}
Some approaches for particular function class\-es utilize error bounds on the rational Krylov approximation as pole optimization objective. For analytic functions defined on convex compact sets $\Sigma \supseteq \Wcal(A)$,~\cite{bere09} utilizes the Riemann mapping $\phi: \overline{\spC} \setminus \Sigma \rightarrow \overline{\spC} \setminus \mathbb{D}$ to the exterior of the closed unit disk $\mathbb{D}$ and the Faber transform (cf.~\cref{sec:faber}) to establish bounds on polynomial and rational Krylov approximations.
For the case of Cauchy--Stieltjes functions, $\Sigma$ symmetric with respect to the real axis, and $-\infty\leq\alpha<\beta<\min\{\text{Re}(z) : z\in\Sigma\}$, the rational Krylov approximation error can be upper bounded by $C \max_{\xi\in\phi([\alpha,\beta])} \frac{1}{\abs{B(\xi)}}$, where $C\in\spR$ depends on $f, \Sigma,$ and $\beta$ and where the \emph{Blaschke product} $B$ is defined by
\begin{equation*}
    B(\xi) = \frac{\xi^{m-1}q(1/\xi)}{q(\xi)} = \prod_{j=1}^{m-1} \frac{1-\xi_j\xi}{\xi-\xi_j},
\end{equation*}
with $\xi_j$ real and $1<\abs{\xi_j}\leq\infty$.
The objective of maximizing $\abs{B(\xi)}$ on the interval $[\phi(\alpha),\phi(\beta)]$ leads to the quasi-optimal poles $\xi_j = \chi_{[\phi(a),\phi(b)],\mathbb{D}} \left(e^{2\pi i\frac{2j-1}{4(m-1)}}\right)$ for \mbox{$j=1,\dots,m-1$}, where the conformal bijective map $\chi_{[\phi(a),\phi(b)],\mathbb{D}}$ may be expressed in terms of Jacobi elliptic functions.
Explicit expressions for one and two cyclically repeated poles are given in~\cite[sect.~6.1]{bere09}.

\begin{sloppypar}
Moreover, in~\cite{gogr14}, the optimization of poles that are restricted to have the same real part is discussed for the approximation of $\varphi$-functions of negative semi-definite matrices. The choice of the single pole in shift-and-invert methods for \mbox{$\varphi$-functions} has been addressed by relating the Krylov error to the modulus of smoothness of the functions~\cite{gogr13}. For functions with the integral representation \mbox{$f(x) = \int_0^\infty \frac{g(t)}{t+x}\d t, x > 0$}, the single shift is chosen by minimizing function-specific error bounds~\cite{more08}. The latter approach as well as the favorable conditioning of the matrix $(\xi I - A)$ for the choice $\xi = \sqrt{\lambda_{\min}(A)\lambda_{\max}(A)}$ are discussed in the context of fractional powers of positive definite matrices~\cite{mono18}. In~\cite{kbo19}, a pole selection and update procedure is proposed for parameter-dependent exponential functions of semi-definite non-Hermitian matrices by minimizing the averaged residual norm~\cite{bgh13}.
\end{sloppypar}

\paragraph{Approaches based on quadrature}
Another line of work relies on the poles of rational functions arising from quadrature rules. Mapping the integrand of the Cauchy integral definition~\eqref{eq:matrix_function_cauchy} conformally to the annulus $\{z \in \spC : 1 < \abs{z} < R\}$, allows the application of the trapezoidal rule, which yields rational approximants in partial fraction form~\cite[sect.~7.3]{gutt10}. This procedure is discussed for functions with singularities or branch-cuts on the negative real semi-axis such as $f(A) = A^{\alpha}$ or $f(A) = \log(A)$ in~\cite{hht08}, cf.~\cref{sec:rational_approximation_quadrature}. Moreover, Gauss--Jacobi quadrature on the spectral interval of positive definite matrices can be used to construct positive, real, and simple poles for fractional powers and fractional resolvent functions~\cite{abdn19}.

\paragraph{Special cases and applications}
\begin{sloppypar}
We summarize the previously mentioned approaches for the optimization of the single pole $\xi \in \spR$ in shift-and-invert methods (cf.~\cref{sec:fA_rational_krylov_SI}). These include classical rational approximation problems~\cite{gush26,gush26a,esho06}, rational approximation from discrete samples~\cite{beg15}, and pole optimization based on error bounds~\cite{bere09,bgh13,gogr13,kbo19,more08,mono18}.
\end{sloppypar}

Among the discussed approaches, Leja--Bagby points~\cite{bagb69} and equidistributed sequences~\cite{dkz09} generate nested sequences of poles: a set of $m$ poles is obtained by adding one pole to the previously computed set of $m-1$ poles. For the remaining techniques, there is generally no overlap between the sets of $m-1$ and $m$ optimized poles. Despite the practical appeal of pole sequences, the latter construction has been shown to allow for a faster asymptotic rate of convergence; see~\cite[sect.~4]{gutt13}.

We emphasize again that some previously described techniques optimize shared poles for the families of parameter-dependent matrix functions~\cite{begu17,beg15,gush26,gush26a,kbo19} and $\varphi$-functions~\cite{almo25}, respectively.

\paragraph{Comparisons}
Some works compare different existing pole selection techniques for specific applications. For instance, in~\cite{maro20} rational Krylov approximations with Zolotarev poles, poles from equidistributed sequences, and adaptively chosen poles are studied for Stieltjes functions of HPD and Kronecker product matrices. In~\cite{bcks21}, single repeated and rational best approximation poles are discussed for the exponential, single repeated and cyclically repeated quasi-optimal poles from Jacobi elliptic functions for Cauchy--Stieltjes functions, and Zolotarev poles for the sign function. In~\cite{hano17a,hano17}, equidistributed poles are employed for the approximation of $\varphi$-functions of negative definite matrices.

\subsubsection{Adaptive pole selection} \label{sec:fA_rational_krylov_poles_adaptive}

Adaptive pole selection circumvents the problem of prior pole selection discussed in the previous section. However, only one such approach with some subsequent generalizations has been proposed in the literature and its discussion has been limited to the matrix exponential, the resolvent function, and Cauchy--Stieltjes functions. By construction, this approach generates nested sequences of poles.

The idea was first mentioned in the context of model order reduction~\cite{grim97} but only fully explored in~\cite{dlz10} for matrix functions. The latter work focuses on the approximation of $\exp(-tA) \vb$ for positive definite $A \in \spR^{n\times n}$ with known extremal eigenvalues $\lambda_{\min}$ and $\lambda_{\max}$. The problem is then shifted to the frequency domain where it takes the form of $(A+\xi I)^\inv \vb$ on the imaginary axis. The residual of the rational Krylov approximation $\vf_m = V_m (V_m^H\!AV_m + \xi I)^\inv \ve_1\norm{\vb}$ to the linear system can be written as
\begin{equation} \label{eq:adaptive_poles_residual}
    \norm{\vb - (A + \xi I) \vf_m} = \frac{r_{m-1}(A) \vb}{r_{m-1}(-\xi)},\qquad
    r_{m-1}(z) = \prod_{j=1}^{m-1} \frac{z - \theta_j}{z + \xi_j},
\end{equation}
where $\theta_j$ are the rational Ritz values of $A$ on $\spQ_m(A,\vb)$. It follows from $\theta_j \in \Sigma$ with $\Sigma = [\lambda_{\min},\lambda_{\max}]$ that the function $1/r_{m-1}(-\xi)$ has poles in $\Xi = -\Sigma = [-\lambda_{\max},-\lambda_{\min}]$, making the pole selection problem correspond to Zolotarev's third problem (cf.~\cref{sec:rational_approximation_explicit}). Equation~\eqref{eq:adaptive_poles_residual} suggests the objective
\begin{equation} \label{eq:adaptive_poles_objective}
    \max_{\xi \in \Xi} \frac{1}{\abs{r_{m-1}(\xi)}}.
\end{equation}
Choosing the first two poles $\xi_1 = \lambda_{\min}$ and $\xi_2 = \lambda_{\max}$ then allows the selection of $\xi_m$ via~\eqref{eq:adaptive_poles_objective} once the Ritz values $\theta_1,\dots,\theta_{m-1}$ have been computed from the $(m-1)$st rational Krylov iteration.

A generalization of the procedure to non-Hermitian $A \in \spR^{n\times n}$ with simple eigenvalues is proposed in~\cite{drsi11}. The main difference to the previously discussed setting is that $\Sigma$ and $\Xi = -\Sigma$ are generally complex-valued, which is reflected in the objective~\eqref{eq:adaptive_poles_objective} being maximized over the boundary $\partial\Xi$. The latter only needs to be roughly estimated via the convex hull of two extremal initial poles $\xi_1$ and $\xi_2$, their complex conjugates $\xi_3 = \overline{\xi_1}$ and $\xi_4 = \overline{\xi_2}$, and the first four rational Ritz values that can be computed with $\xi_1,\dots,\xi_4$.

Further generalizations are discussed for Cauchy--Stieltjes functions of non-normal matrices $A \in \spC^{n\times n}$ where the symmetry $\Sigma = -\Xi$ does not hold~\cite{gukn11,gukn13} and for block rational Krylov approximations of the exponential as well as Cauchy--Stieltjes functions acting on block vectors~\cite{bbj24}.

\subsubsection{Comparison of different pole choices against other Krylov variants} \label{sec:rk_comparison}

\begin{figure}
    \centering
    \pgfplotsset{height=0.37\linewidth,width=0.48\linewidth,compat=1.10,every axis/.append style={legend style={/tikz/every even column/.append style={column sep=6pt}}}}
\pgfplotsset{every tick label/.append style={font=\scriptsize}}

\noindent%
\begin{tikzpicture}[scale=1]%
\begin{groupplot}[group style={group size=2 by 1, horizontal sep=2cm}]

\nextgroupplot[cycle list name=list_convergence, grid=major, xlabel={\scriptsize Subspace dimension $m$}, ylabel={\scriptsize Error norm}, xmin = 0, xmax = 80, ymin = 1e-16, ymax = 1e0, ymode = log,unbounded coords=discard]

\addplot table[x=iter,y=polynomial] {fig/dat/comparison_rational_krylov_methods_exponential.dat};
\addplot table[x=iter,y=shift_invert] {fig/dat/comparison_rational_krylov_methods_exponential.dat};
\addplot table[x=iter,y=extended] {fig/dat/comparison_rational_krylov_methods_exponential.dat};
\addplot table[x=iter,y=rational_eds] {fig/dat/comparison_rational_krylov_methods_exponential.dat};     \addplot table[x=iter,y=adaptive] {fig/dat/comparison_rational_krylov_methods_exponential.dat};     \addplot table[x=iter,y=rkfit_per_m] {fig/dat/comparison_rational_krylov_methods_exponential.dat};     \addplot table[x=iter,y=rkfit_fixed] {fig/dat/comparison_rational_krylov_methods_exponential.dat};

 \nextgroupplot[cycle list name=list_convergence, grid=major, xlabel={\scriptsize Subspace dimension $m$}, ylabel={\scriptsize Error norm}, xmin = 0, xmax = 80, ymin = 1e-16, ymax = 1e0, ymode = log,legend style={at={(-1.375,1.05)},anchor=south west},legend columns=4,unbounded coords=discard]

\addplot table[x=iter,y=polynomial] {fig/dat/comparison_rational_krylov_methods_invsqrt.dat};\addlegendentry{\scriptsize Polynomial}
\addplot table[x=iter,y=shift_invert] {fig/dat/comparison_rational_krylov_methods_invsqrt.dat};\addlegendentry{\scriptsize Shift-Invert}
\addplot table[x=iter,y=extended] {fig/dat/comparison_rational_krylov_methods_invsqrt.dat};      \addlegendentry{\scriptsize Extended}
\addplot table[x=iter,y=rational_eds] {fig/dat/comparison_rational_krylov_methods_invsqrt.dat};\addlegendentry{\scriptsize EDS poles}
\addplot table[x=iter,y=adaptive] {fig/dat/comparison_rational_krylov_methods_invsqrt.dat};\addlegendentry{\scriptsize Adaptive poles}
\addplot table[x=iter,y=rkfit_per_m] {fig/dat/comparison_rational_krylov_methods_invsqrt.dat};\addlegendentry{\scriptsize RKFIT per $m$}
\addplot table[x=iter,y=rkfit_fixed] {fig/dat/comparison_rational_krylov_methods_invsqrt.dat};\addlegendentry{\scriptsize RKFIT sequence}

\end{groupplot}
\end{tikzpicture}
    \vskip -6pt
    \caption{Convergence history of different rational KSMs for $\exp(-tA) \vb$, $t=2$ (left) and $A^{-1/2}\vb$ (right). The diagonal matrix $A \in \spR^{1000\times1000}$ has equispaced eigenvalues in $[10^{-2}, 10^2]$ and $\vb$ is the normalized vector of ones.}
    \vskip -12pt
\label{fig:comparison_rational_krylov}
\end{figure}
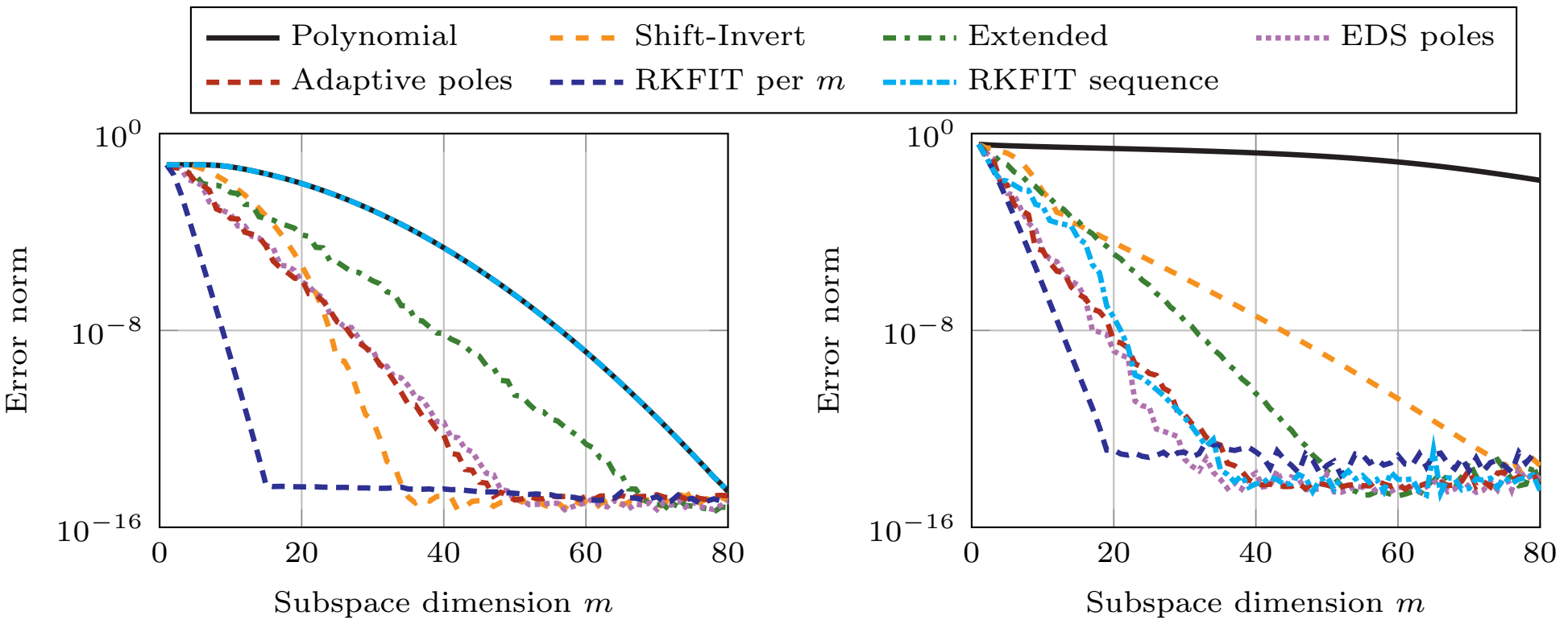

In \cref{fig:comparison_rational_krylov}, we compare different rational KSMs for $\exp(-tA)\vb$ and $A^{-1/2}\vb$. We choose $t = 2$, $A \in \spR^{1000 \times 1000}$ is a diagonal matrix with equispaced eigenvalues in $[10^{-2}, 10^2]$ and $\vb$ is the vector of all ones, normalized to have unit Euclidean norm.

We compare the convergence of extended, shift-and-invert, and rational KSMs with maximal subspace dimension $m_{\max} = 80$. For the latter, we employ equidistributed Zolotarev poles (EDS)~\cite{maro20}, adaptive residual-based poles as outlined in \cref{sec:fA_rational_krylov_poles_adaptive}, RKFIT poles~\cite{begu17} optimized for each value of $m$ separately, and a sequence of RKFIT poles fitted for $m_{\max} = 80$. We also show the convergence of the standard polynomial Arnoldi method for reference. In the shift-and-invert KSM, we use $\xi = - (m_{\max}-1)/(\sqrt{2}t)$ from~\cite{esho06} for the exponential function, while for the inverse square root, we use $\xi = -\sqrt{\lmin\lmax} = -1$.

All rational KSMs clearly improve upon polynomial Arnoldi, as they require a substantially smaller approximation space to reach the same accuracy. This is particularly true for the inverse square root function, where polynomial Krylov exhibits very slow convergence. For both functions, RKFIT poles optimized for each $m$ separately exhibit the fastest convergence. The nested sequences of (locally non-optimal) RKFIT poles fitted for $m_{\max} = 80$ exhibit a slower convergence. Adaptive poles and Zolotarev poles lead to approximately the same convergence rate for both considered functions. For the exponential, shift-and-invert Krylov converges faster than extended Krylov while the opposite behavior is observed for the inverse square root. Note that the comparison is by subspace dimension, not computational cost: distinct-pole methods require a new shifted solve each iteration, unlike shift-and-invert, and per-$m$ RKFIT is an idealized best case.

\subsection{Inner-outer solvers and inexact methods} \label{sec:fA_rational_krylov_inner_outer}

The computational bottleneck of any rational KSM is the solution of shifted linear systems $(I - A/\xi_j) \vx = \vb_j$ in each iteration. Since this requires a linear system solver, rational KSMs are sometimes referred to as \emph{inner-outer methods}. The upfront cost of computing LU or Cholesky matrix decompositions typically is amortized over a small number of linear system solves in comparison to an iterative Krylov solver such as CG, MINRES, or GMRES with effective preconditioner; see, e.g.,~\cite{best24}. A computational advantage of shift-and-invert methods (or rational KSMs with cyclically repeated poles) is that only a single (or a small number of) decompositions is required. However, memory restrictions may challenge the direct approach for sufficiently large problems, though the factorization can be stored in distributed form. The specific choice of preconditioner in the inner iteration of inner-outer iterative schemes has been extensively discussed for eigenvalue problems; see, e.g.,~\cite{frsp06,frsp07a}. In the context of matrix function approximation by rational KSMs, incomplete factorizations~\cite{bedu12,esho06} and algebraic multigrid~\cite{best24,esho06} have been employed.

The question of how to choose the error tolerance in the inner iteration has been discussed under the umbrella of \emph{inexact} iterations for eigenvalue problems~\cite{frsp06,frsp07a,xuxu22} and matrix equations~\cite{kufr20}. For matrix functions, this idea has not been explored in great detail. An often rather heuristic treatment has been discussed for shift-and-invert~\cite{gusc21,esho06,wfw15} and rational KSMs~\cite{gutt10,hano17a}. A rigorous treatment of inexact rational KSMs for general matrix functions has only been presented recently in~\cite{xuxu23}. Roughly speaking, for a rational Krylov method with $m$ outer iterations and tolerance $\mathrm{tol}>0$, the analysis suggests to choose the inner linear system tolerance in the $k$-th iteration as $\epsilon_k = \frac{\mathrm{tol}}{m\chi_k}$, where $\chi_k \geq \abs{\ve_k^H\!K_m^\inv f(H_m K_m^\inv) \norm{\vb}\ve_1}$ bounds the outer matrix function error. Hence, computational runtime reductions may be achieved by reducing the inner linear system tolerance as the iteration progresses without adversely affecting the convergence of the matrix function approximation. Finally, we mention that inexact polynomial KSMs with inexact matrix--vector products have also been analyzed in the literature; see, e.g.,~\cite{sisz03}.

\section{Quadratic and bilinear forms} \label{sec:bilinear_form}

As we have seen in \cref{sec:complex_networks,sec:fA_kernel,sec:errest_integration_quadrature}, many applications require the computation of quadratic forms
\[
    \vb^H\!f(A) \vb.
\]
Although this problem may appear to be a trivial application of the techniques described in the rest of this work for $\fAb$, quadratic forms are in fact a different problem, with three main distinguishing properties:
\begin{itemize}
  \item methods based on short recurrences, such as the Lanczos algorithm, can be used to approximate $\vb^H\!f(A) \vb$ with low memory requirements, since the basis vectors need not be stored;
  \item optimality properties, such as exactness for polynomials of higher degree and sharper error bounds, can hold for $\vb^H\!f(A) \vb$ to a greater extent than for $\fAb$;
  \item the behavior of algorithms in FPA can differ when they are applied to quadratic forms rather than to $\fAb$; see~\cite{stti11} for $f(x) = x^\inv$.
\end{itemize}
When $A$ is Hermitian, the Lanczos approximation of $\vb^H\!f(A) \vb$ corresponds to an $m$-point Gauss quadrature rule~\cite{gome09}. This classical result follows from two observations. First, the quadratic form is a Riemann--Stieltjes integral with respect to the spectral measure~\eqref{eq:spectral_measure}. Second, the Lanczos approximant $\ve_1^T\!f(H_m) \ve_1\norm{\vb}^2$ can be rewritten as a Gauss quadrature rule by spectral decomposition of the Jacobi matrix $H_m$. This construction yields the approximation
\begin{equation} \label{eq:fab:gq}
    \vb^H\!f(A) \vb = \int_{\lmin}^{\lmax} f(z)\, \d\alpha(z) \approx \sum_{j=1}^m \omega_j f(\theta_j) = \ve_1^T\!f(H_m) \ve_1\norm{\vb}^2,
\end{equation}
\begin{sloppypar*}
where $(\theta_j, \vq_j)$, $j = 1,\dots,m$, are the eigenpairs of $H_m$ and the weights are \mbox{$\omega_j = \norm{\vb}^2 \left(\ve_1^T\!\vq_j\right)^2$}. Note that nodes and weights need not be computed explicitly: by the equality on the right in~\eqref{eq:fab:gq}, the quadrature rule is obtained by computing the $(1,1)$ entry of $f(H_m)$. The Gauss quadrature rule has the maximal possible degree of exactness, namely $2m-1$. Therefore, the approximation of $\vb^H\!f(A) \vb$ is exact for every polynomial of degree at most $2m-1$, which doubles the degree of exactness of the Lanczos approximation~\eqref{eq:rayleigh_ritz_approximation} of $\fAb$, which is exact only for polynomials of degree at most $m-1$.\footnote{If the Lanczos method breaks down, the approximations~\eqref{eq:rayleigh_ritz_approximation} and~\eqref{eq:fab:gq} are exact. The same holds for the Arnoldi method.} The same principles can be used to define and compute other Gauss-type quadrature rules, such as the Gauss--Radau and Gauss--Lobatto rules. For certain classes of functions, these rules yield upper and lower bounds on $\vb^H\!f(A) \vb$ (see, e.g.,~\cite{bebo10}), and they can also be used to obtain error estimates (see \cref{sec:errest_integration_quadrature}).
\end{sloppypar*}

Error estimation for the quadratic form is related to, but distinct from, that for the vector $\fAb$ in \cref{sec:errest_integration_quadrature}: there, for Stieltjes functions, the quadrature remainder has a known sign, so Gauss and Gauss--Radau rules yield guaranteed upper and lower bounds; here, for a general function $f$, no such sign information is available, and reliable error estimation is a hard problem. The main difficulty is that rigorous bounds on the quadrature error involve quantities that are usually hard or impossible to evaluate in practice, such as the value of high-order derivatives of $f$ or information on the spectral measure. Moreover, as recalled in~\cite{rst15}, it is important to remark that the difference between two consecutive Gauss approximations is known not to be a reliable error estimate in general. The \emph{anti-Gauss} rule introduced by Laurie~\cite{laur96} can be used instead. It is an $(m+1)$-point quadrature rule whose error is equal in magnitude and opposite in sign to that of the $m$-point Gauss rule for all polynomials of degree up to $2m+1$. Consequently, if the coefficients of the expansion of $f$ in the associated orthogonal polynomials decay sufficiently fast, the difference between the anti-Gauss and the Gauss approximations provides an estimate of the Gauss error~\cite{crs99,gome09}. A generalization with $m+k$ nodes was proposed and tested in~\cite{prre15}. A further alternative is given by the \emph{generalized averaged Gauss} rules proposed by Spalevi\'c~\cite{spal07}; see also~\cref{sec:difference_of_iterates}. These rules are used to estimate the error of the approximation~\eqref{eq:fab:gq} and are extended to the non-Hermitian case in~\cite{rst15}.

The connection between the Lanczos algorithm and Gauss quadrature can be extended to non-Hermitian matrices through the non-Hermitian Lanczos method; see, e.g.,~\cite{gutk92,gutk94}. In this framework, the more general bilinear form $\vc^H\!f(A) \vb$, with $\vc^H\!\vb \neq 0$, is no longer a Riemann--Stieltjes integral, but it can be seen as a linear functional $\Lcal(f)$. The matrix $H_m$ is tridiagonal, but not Hermitian, and the Gauss quadrature approximation is generalized into the form
\begin{equation*}
    \Lcal(f) = \vc^H\!f(A) \vb \approx \sum_{j=1}^{q} \sum_{i=0}^{m_j-1} \omega_{i,j} f^{(i)}(\theta_j) = (\vc^H\!\vb) \ve_1^T\!f(H_m) \ve_1,
\end{equation*}
with $q$ the number of distinct Ritz values, $m_j$ the algebraic multiplicity of $\theta_j$, and $m = \sum_{j=1}^q m_j$; see~\cite{drau83,popr21,pps16,pps18}. This extension of Gauss quadrature is also optimal in terms of polynomial approximation (matching moments), since its degree of exactness is \emph{at least} $2m-1$. In particular, the look-ahead version of the non-Hermitian Lanczos method~\cite{fgn93} formally resolves the so-called \emph{serious breakdown} problem of the non-Hermitian Lanczos method, since such a breakdown corresponds to a quadrature formula with degree of exactness larger than $2m-1$~\cite{popr21}. Note that if $H_m$ is obtained by the Arnoldi method, the approximation is exact for polynomials of degree at most $m-1$.

Other Gauss-type rules for the non-Hermitian case are given in~\cite{aapr21,rst15}, and Arnoldi-based rules and error analysis can be found in~\cite{apr24,emr21}. Extrapolation methods can also be used for the approximation of bilinear forms~\cite{brre17,fimi16a,fmrt20}. Rational Gauss and Gauss-type rules are introduced in~\cite{apr22,prre14}, while~\cite{pps22} proposes an implementation of the rational Lanczos method for Hermitian matrices that does not require storing the entire vector basis. Extensions to the block case can be found in~\cite{fmrr13} (Gauss and anti-Gauss),~\cite{rrt16} (generalized averaged Gauss),~\cite{alre19} (generalized $(m+k)$-node anti-Gauss),~\cite{bej20} (by global Lanczos),~\cite{bejr22} (Gauss and anti-Gauss by extended Lanczos), and~\cite{zds25} (acceleration of block Gauss and Gauss--Radau).

\section{Structure-aware methods} \label{sec:structured}
In this section, we give a brief overview of structure-aware methods for matrix functions, which come in two flavors: sometimes, a certain structure or data-sparsity in $A$ can be exploited to yield more efficient algorithms, and sometimes a certain (physical) structure of the underlying problem needs to be preserved in approximations to yield meaningful results. We examine both types of approaches in this section.

\subsection{Data-sparse methods} \label{sec:data_sparse}
We begin by discussing data-sparse matrices, focusing on Kronecker products, hierarchical matrices, and Toeplitz matrices.

\subsubsection{Kronecker-product variants} \label{sec:kronecker}

For certain functions, such as the exponential, efficient algorithms exist when the matrix has Kronecker sum structure. An important example arises from the discretization of partial differential equations with separable coefficients on tensor-product grids. In two dimensions, such a matrix has the form $A = A_2 \otimes I + I \otimes A_1$, where $A_1$ and $A_2$ are smaller one-dimensional operators. The two terms commute, so the exponential factorizes as $\exp(A) = \exp(A_2) \otimes \exp(A_1)$. Writing $\vb = \mathrm{vec}(B)$, where $\mathrm{vec}$ stacks the columns of $B$ into a single vector, this gives
\begin{equation*}
    \exp(A)\vb = \mathrm{vec}\big(\exp(A_1)\, B\, \exp(A_2)^T\!\big).
\end{equation*}
In dimensions of $d>2$, $B$ becomes a tensor, and the exponential of each factor acts along its own direction. The action of a large exponential thus reduces to a few exponentials of the one-dimensional operators and dense matrix--matrix products. The $\mu$-mode integrator~\cite{cceoz22} builds on this observation and relies on level-3 BLAS operations, which run efficiently on CPUs and GPUs. When the operator lacks this structure, a constant-coefficient part in Kronecker form can be extracted and treated exactly~\cite{cceo23}.

\begin{sloppypar}
General matrix functions do not admit this factorization. One approach is to express them through integrals of exponentials and apply quadrature. For the \mbox{$\varphi$-functions} of exponential integrators, quadrature applied to the integral in~\eqref{eq:phi_functions} requires one factorized exponential per node, and the same nodes yield all $\varphi_j(A)\vb$ with $1 \leq j \leq p$~\cite{crmu23}; see also~\cite{mpc22}. For $A^{-\alpha}\vb$ with $0 < \alpha < 1$, an exponential sum $z^{-\alpha} \approx \sum_j \omega_j e^{-\beta_j z}$ reduces the computation to a sum of factorized exponentials. When the factors $A_i$ are HPD, this extends to any number of dimensions $d$, not just the two-dimensional case~\cite{caro23}.
\end{sloppypar}

When $B$ has low rank, e.g., $B = \vb_1 \vb_2^T$, KSMs can build a subspace for each factor and project onto their tensor product~\cite{besi16}. For the exponential, this separates into two independent one-dimensional Krylov approximations,
\begin{equation*}
    \exp(A)\vb = \mathrm{vec}\big((\exp(A_1)\vb_1)(\exp(A_2)\vb_2)^T\!\big),
\end{equation*}
each computed in the small factor spaces rather than in the full tensor-product space. For Laplace--Stieltjes functions and HPD factors $A_i$, an extra shift makes this tensor-product approach converge faster than a standard KSM applied to $A$~\cite{besi16}; the memory savings, however, hold generally. If $B$ has low tensor rank, the exponential-sum result admits an approximation whose tensor ranks grow at most linearly in the number of exponential terms~\cite{caro23}. These constructions require $A$ to be an exact Kronecker sum; more general sums $\sum_i M_i \otimes G_i$ do not separate this way and are harder to handle~\cite{besi16}.

\subsubsection{Hierarchical matrix approaches} \label{sec:hierarchical}

The idea of hierarchical methods is to construct a data-sparse approximation of a generally dense matrix $M$ by representing suitable matrix blocks in low-rank form within a hierarchical block structure~\cite{hack99}. This representation enables subsequent operations, such as matrix--vector products and linear system solves, to be performed with almost linear complexity in the dimension of $M$. By combining contour integral and hierarchical matrix approximations of the resolvents $M = (z I-A)^\inv$, the matrix exponential~\cite{ghk02}, the matrix sign function~\cite{ghk03}, and negative fractional powers and other matrix functions~\cite{ghk04,ghk03a} can be successfully approximated. Using low-rank update formulations together with rational KSMs, functions of hierarchically semiseparable matrices can be efficiently evaluated by a divide-and-conquer method~\cite{ckm22} and, in the Hermitian case, by a telescopic decomposition approach~\cite{ckr24}.

These developments focus on approximating the full matrix function $f(A)$, while the systematic use of hierarchical matrix techniques for directly evaluating its action on vectors remains largely unexplored.

\subsubsection{Toeplitz matrix approaches} \label{sec:toeplitz}

Toeplitz matrices have constant diagonals: the entries of $T \in \spC^{n \times n}$ satisfy $T_{ij} = a_{i-j}$, so $T$ is determined by its first column $(a_0, a_1, \dots, a_{n-1})^T$ and first row $(a_0, a_{-1}, \dots, a_{-(n-1)})$, requiring at most $2n-1$ scalars of storage.  Its inverse is also trivial to compute and can be expressed explicitly in terms of the first and last columns of $T$ via the Gohberg--Semencul formula~\cite{gose72}.  In practice, this means $T$ can be inverted in $\Ocal(n \log n)$ operations.  In~\cite{lps10} the authors take advantage of this formula for fast shift-and-invert KSMs (cf.~\cref{sec:fA_rational_krylov_SI}); in~\cite{wfw15}, the stability of this approach is explored, noting its potential instability for poorly conditioned problems.

\subsection{Structure-preserving methods} \label{sec:struct_preserve}

The literature has explored which functions $f$ preserve membership of $A$ in a Lie algebra; see, e.g.,~\cite[sect.~14.1]{high08} and~\cite{hmmt05}.  In this section we focus on KSMs for $\fAb$ where the properties of $A$ are preserved on its projection, and therefore in the approximate solution. Some structures, such as symmetry and skew-symmetry, are inherited automatically under orthogonal projection; others, such as the Hamiltonian structure, require explicit modifications to the recurrence.

One of the earliest works to consider structure preservation for $\fAb$ is by Lopez and Simoncini~\cite{losi06a}, who develop block KSMs for the exponential of skew-symmetric matrices, including further adaptations when $A$ is also Hamiltonian.  They build on earlier work for matrix exponentials but focus especially on the $\fAb$ problem, as $A$ is assumed to be large and they need to guarantee that $\exp(A)$ preserves the orthogonality of the matrix $\vB$ it is acting on.  The key observation is that an orthonormal Krylov basis already preserves skew-symmetry under projection: since $(V_m^H\!A V_m)^H = -V_m^H\!A V_m$ when $A$ is skew-symmetric, the compressed matrix is itself skew-symmetric, its exponential is orthogonal, and the block approximation inherits the isometry of $\exp(A)$ without any modification to the recurrence.  The Hamiltonian case is more delicate, as the Hamiltonian structure is preserved under symplectic rather than orthogonal congruence. Lopez and Simoncini therefore modify block Lanczos to build a $J$-orthogonal (symplectic) basis.

The following three papers are motivated by exponential integrators for structured dynamical systems (cf.~\cref{sec:exponential_integrators}).  Archid and Bentbib~\cite{arbe14} develop a structure-preserving block Arnoldi-type method for $\exp(A)\vB$ that extends these ideas to Hamiltonian and skew-Hamiltonian matrices, again enforcing that the projected matrix retain the structure of $A$.  The extended Krylov framework of \cref{sec:fA_rational_krylov_ext} has likewise been adapted to the Hamiltonian case~\cite{bfs22}, combining the superior convergence of extended Krylov subspaces with symplectic structure preservation.  Most recently, the same authors~\cite{bfs26} present a comparative study of structure-preserving KSMs for the exponential and related $\varphi$-functions of Hamiltonian matrices, quantifying the loss of structure through a computable metric and weighing the accuracy, efficiency, and structure preservation of the available variants. Closely related,~\cite{mmf25} discusses energy preserving Krylov methods for integrating Poisson systems involving a quadratic Hamiltonian. In particular, preserving energy requires rewriting the arising linear systems as problems involving the action of (rational) matrix functions.

\section{High-performance computing} \label{sec:hpc}

The computation of $\fAb$ takes on a different character in high-performance computing (HPC) environments, where the suitability of a method depends in part on how its operations map onto the available hardware. We first consider parallel implementations of the methods surveyed above, focusing on how the cost of communication and opportunities for concurrent work affect scalability. We then review uses of mixed precision and highlight open problems in selecting precisions systematically to achieve a prescribed accuracy.

\subsection{Parallel computing}

In order to be efficient on modern supercomputers, $\fAb$ solvers must be adapted to heterogeneous architectures that combine multi-core CPUs with GPUs and other accelerators. Most algorithms can be implemented by parallelizing two core sets of operations: sparse matrix--vector multiplication and basic vector operations such as inner products and axpy updates ($\vy \leftarrow \alpha\vx + \vy$).

On distributed-memory systems, matrices and vectors are partitioned across compute nodes, and computations involving distributed data generally require communication, typically via the Message Passing Interface (MPI); see~\cite{gps16} for a general treatment of parallel matrix computations. Within each node, local computations can exploit shared-memory parallelism (e.g., via OpenMP), while compute-intensive kernels are increasingly offloaded to GPUs. On such systems, data transfers between main memory and GPU memory can constitute a bottleneck and should therefore be minimized. At exascale, energy efficiency is also a key concern~\cite{abfg20}, and load-balancing strategies should account for both runtime and energy consumption.

A major challenge in scaling $\fAb$ methods to many processors is the cost of global synchronization. For example, Arnoldi with modified Gram--Schmidt requires an increasing number of inner products per iteration, each involving a global reduction to combine local contributions. As the number of nodes increases, the latency of these reductions can dominate runtime and limit scalability. Communication-avoiding variants of Arnoldi and Lanczos mitigate this cost by generating multiple basis vectors per communication step, replacing many small synchronization points with fewer, more efficient batched exchanges; see~\cite{hoem10} for an introduction.

Blanes~\cite{blan26} proposes computing matrix functions and their action on vectors in parallel by decomposing the computation into independent shifted linear systems; see also \cref{sec:rational_approximation}. Caliari et al.~\cite{ckor13} compare the performance of Leja interpolation, Taylor polynomial methods, and KSMs for computing the action of the matrix exponential. Recently, low-synchronization Gram--Schmidt variants have been used for exponential integration~\cite{tgt26} and for more general matrix functions in \texttt{ektoolbox}~\cite{lusc26}. These methods refactor Gram--Schmidt to require a constant number (typically one or two) of global reductions per iteration, as opposed to the growing number in modified Gram--Schmidt. Other promising methods for reducing communication include Hessenberg methods, which avoid inner products altogether at the cost of reduced numerical stability~\cite{bejs24,rato18}.

How well a method maps onto HPC hardware depends largely on its synchronization pattern. The a priori polynomial methods of \cref{sec:fA_fixed_apriori} avoid orthogonalization altogether, relying instead on static accuracy guarantees. Their steps remain sequential, however, so parallelism comes primarily from matrix--vector products, and adaptive variants with a posteriori stopping criteria (cf.~\cref{sec:leja_interp}) still require one global reduction per step. The rational approximations of \cref{sec:rational_approximation} offer additional parallelism through independent shifted linear system solves, but rely on efficient shifted solvers (cf.~\cref{rem:shifted_linear_systems}), which are themselves an active area of HPC research. Polynomial KSMs (cf.~\cref{sec:fA_polynomial_krylov}) are typically communication-bound due to orthogonalization, although low-synchronization orthogonalization and the algorithmic enhancements of \cref{sec:enhancements} can mitigate this bottleneck. Rational KSMs (cf.~\cref{sec:fA_rational_krylov}) incur the combined cost of shifted solves and orthogonalization, potentially limiting their scalability despite their fast convergence. Parallel variants that build several basis vectors simultaneously exist~\cite{begu17a}, while shift-and-invert and extended KSMs (cf.~\cref{sec:fA_rational_krylov_SI,sec:fA_rational_krylov_ext}) can reuse a single matrix factorization. Systematic performance benchmarks comparing these classes of $\fAb$ methods at scale, however, remain largely missing.

\subsection{Mixed-precision computing}

Modern computing hardware increasingly offers higher throughput for low-precision arithmetic. Mixed-precision algorithms exploit this by using low precision wherever possible and higher precision where needed in order to achieve a desired level of accuracy. This can potentially improve performance and energy efficiency over uniform-precision methods. Recent developments in mixed-precision numerical linear algebra are surveyed in~\cite{aabb26,hima22}.

The potential of mixed precision for $\fAb$ has been demonstrated in exponential time integration~\cite{brg23}, where a reformulation of the exponential Rosenbrock--Euler method allows the actions of matrix \mbox{$\varphi$-functions} to be computed safely in reduced precision. The authors also experimented with low precision in some matrix--vector products in an implementation of KIOPS~\cite{grt18}. Mixed-precision methods have been developed more systematically for full matrix functions $f(A)$, including the square root~\cite{gks26} and polynomial approximants to the exponential and cosine~\cite{liu25}. Since these methods form $f(A)$, they are not directly applicable to large-scale $\fAb$ (cf.~\cref{sec:intro}), but they could accelerate the small dense evaluations of $f(H)$ in KSMs.

Related developments include multiprecision algorithms for evaluating full matrix functions to arbitrary precision, such as the matrix logarithm~\cite{fahi18}, exponential~\cite{fahi19}, cosine~\cite{ahl22}, and more general analytic functions~\cite{hili21}. These algorithms could complement mixed-precision KSMs by allowing the precision of the evaluation of $f(H)$ to be chosen independently of that used to construct the Krylov basis.

Overall, the potential of mixed precision remains largely unexploited for large-scale $\fAb$ problems. Developing systematic precision-selection strategies informed by error analysis remains an open research area, together with HPC implementations.

\section{Software} \label{sec:software}

The catalog~\cite{hiho20} surveys software for approximating $f(A)$ and $\fAb$ in a wide variety of languages.\footnote{We emphasize that many methods for computing the action $\fAb$ reduce the original large-scale problem to the evaluation of $f(H)$, where $H$ is a dense matrix of modest dimension. Consequently, the performance and robustness of methods for the action depend in part on the availability of dense routines for this task.}  Below, we extend it by listing software that appeared after its publication. Unless otherwise noted, these packages are written in MATLAB; the exceptions are \texttt{GraphMatFun.jl} and \texttt{AdaptiveExp}, written in Julia, and \texttt{LeXInt}, which offers C++, CUDA, and Python implementations.

\paragraph{General matrix functions}
For full matrix functions, \texttt{funm\_nd}~\cite{hili21} implements a derivative-free multiprecision Schur--Parlett algorithm, and \texttt{GraphMatFun.jl}~\cite{jfr23} performs computational-graph-based optimization of polynomial and rational approximations with code generation. Randomized sketching approaches that compute the action include \texttt{sketched\_fAb}~\cite{gusc23}, \texttt{RandMatrixFunctions}~\cite{ckn24}, and \texttt{srFOM}~\cite{bugu24}, which further adds subspace recycling for sequences of matrix-function actions. The \texttt{ektoolbox}~\cite{lusc26} provides extended Krylov methods, including low-synchronization and block variants, aimed at stability analysis.

\paragraph{Matrix exponential}
For the full exponential, \texttt{AdaptiveExp}~\cite{bks25} is an adaptive scaling-and-squaring algorithm allowing a prescribed error tolerance. For actions, \texttt{expmvtay}~\cite{iaad22} is a Taylor-based scaling-and-recovering algorithm with parameter selection depending on the starting vector (cf.~\cref{sec:taylor}), \texttt{expmARPACK}~\cite{bokn20} uses adaptive Krylov RT restarting to select time steps and subspace dimensions (cf.~\cref{sec:restarting}), and \texttt{rk2expint}~\cite{best24} is a rational KSM whose subspace dimensions adapt via an a posteriori error estimate, developed for exponential Runge--Kutta integrators.

\paragraph{Matrix $\varphi$-functions}
A Pad\'e-based scaling-and-recovering algorithm for simultaneous evaluation of $\varphi$-functions of different indices is implemented in \texttt{phi\_funm}~\cite{alli26}. For actions, \texttt{phimv}~\cite{almo25a} is a Taylor-based scaling-and-recovering method using a power-based objective, \texttt{KIOPS}~\cite{grt18} uses a Krylov method with incomplete orthogonalization, \texttt{BAMPHI}~\cite{ccz23} uses Newton--Hermite interpolation at extended Ritz values, and \texttt{LeXInt}~\cite{det23,dme25} provides Leja interpolation with CPU and CUDA implementations.

\paragraph{Matrix logarithm}
\texttt{logm\_ex}~\cite{faia22} performs dual-inverse scaling and squaring, approximating the logarithm by solving a rational matrix equation, and \texttt{logmpcg}~\cite{jsi25} uses inverse scaling and squaring with polynomial approximants optimized through computational graphs for a given number of matrix multiplications.

\paragraph{Matrix trigonometric functions and wave kernels}
\texttt{cosm\_mp}~\cite{ahl22} is a scaling-and-recovering algorithm for the matrix cosine and hyperbolic cosine in arbitrary precision.

\section{Conclusions} \label{sec:conclusions}

Over the nearly two decades since Higham's monograph~\cite{high08}, the computation of $\fAb$ has matured from a single chapter into a field of its own. This survey has organized the work done in this area into a taxonomy---a~priori polynomial and rational approximations (\cref{sec:fA_fixed_apriori}), polynomial (\cref{sec:fA_polynomial_krylov}) and rational (\cref{sec:fA_rational_krylov}) Krylov subspace methods, bilinear forms and their connection to Gauss quadrature (\cref{sec:bilinear_form}), and structure-aware techniques (\cref{sec:structured})---intended to help practitioners choose a method and researchers position new ones.

Several other broad trends stand out. KSMs have become the workhorse for large, sparse problems, and much of the progress has made them robust and economical: limited-memory and restarted variants (\cref{sec:restarting}) that decouple cost from iteration count, rational Krylov methods with increasingly principled pole selection (\cref{sec:fA_rational_krylov_poles}), and refined stopping criteria and a~posteriori error estimates (\cref{sec:stopping_criteria}) that let the subspace dimension, time step, or scaling parameter adapt to a prescribed tolerance. More recently, randomized sketching (\cref{sec:sketching}) and low-synchronization orthogonalization (\cref{sec:hpc}) have emerged as effective ways to curb the orthogonalization cost that dominates long Krylov recurrences, and mixed-precision arithmetic (\cref{sec:hpc}) has begun to be exploited systematically. Alongside the algorithms, the software landscape has broadened considerably since the 2020 catalog~\cite{hiho20}, as the updated list in \cref{sec:software} attests, although many implementations remain prototypes rather than robust, large-scale solvers.

Despite all this progress, there is yet much exciting work to do; see also \cite{fgls24}:
\paragraph{Preconditioning and acceleration}
Unlike for linear systems, there is no mature theory of preconditioning for $\fAb$ (\cref{sec:preconditioning}), and the design of effective preconditioners remains largely open. Multigrid ideas for $\fAb$ are similarly nascent, with only isolated results so far~\cite{botc23}.
\paragraph{Robust error estimation}
Reliable, inexpensive, and provably accurate error estimates (\cref{sec:stopping_criteria}) are still lacking for many methods. Without them, practitioners cannot stop iterations with confidence, and adaptive strategies rest on heuristics that can be overly sensitive to rounding error.
\paragraph{Finite-precision analysis}
The rounding-error behavior of most $\fAb$ algorithms is poorly understood. A rigorous floating-point analysis, of the kind long available for linear-system solvers, would clarify when the computed action can be trusted, further guiding mixed-precision implementations.
\paragraph{HPC-ready solvers} The community still lacks standalone, robust, parallel solvers for $\fAb$ that a non-expert can deploy at scale. Closely related is the need for careful efficiency studies of methods built on shifted linear systems---comparing sparse direct solves, subspace recycling, and inner--outer or otherwise inexact strategies.
\paragraph{Guidance for method selection} The diversity cataloged here makes it hard for a user to know which method to reach for in a given setting. Evidence-based guidelines backed by community-approved benchmarks are still needed.
\paragraph{Coverage of further functions} Some function classes remain underserved. For inverse trigonometric and hyperbolic functions, for instance, only methods for the full matrix function $f(A)$ are available~\cite{aphi16}, with no counterpart for the action $\fAb$.

We expect the coming years to narrow these gaps, and we hope this survey provides both a map of the present landscape and a useful point of departure for the work that remains.

\section*{Acknowledgments}
The authors thank the Deutsche Forschungsgemeinschaft (DFG) for funding both ``The $f(A)b$ulous workshop on matrix functions and exponential integrators'' (DFG project 529315380, 2023), which launched this survey, and the ongoing $f(A)b$ulous Scientific Network for Matrix Functions and Exponential Integrators (DFG project 566049107), which has sustained this collaboration. They also thank SFB 1294 on Data Assimilation for supporting a recent meeting in Potsdam.

\section*{Declaration of generative AI and AI-assisted technologies in the manuscript preparation process}
During the preparation of this work, the authors used Copilot, Claude, and Codex for copyediting and language refinement. After using these tools, the authors reviewed and edited the content as needed and take full responsibility for the content of the published article.

\bibliographystyle{siamplain}
\bibliography{strings,references}
\end{document}